\documentclass[11pt,reqno]{amsart}
\usepackage[a4paper,left=1.5cm,right=1.5cm,top=2.5cm,bottom=2.5cm]{geometry}
\usepackage{amsmath,amssymb,amsthm,mathtools,bm}
\usepackage{BOONDOX-calo}
\DeclareMathAlphabet{\mathcal}{OMS}{cmsy}{m}{n}
\usepackage{enumitem}
\usepackage{xcolor}
\usepackage[colorlinks=true,%
  linkcolor=blue!55!black,%
  citecolor=blue!55!black,%
  urlcolor=blue!55!black]{hyperref}
\usepackage[backend=biber,style=numeric,sorting=nyt,%
  maxbibnames=99,giveninits=true,url=false,isbn=false]{biblatex}
\AtEveryBibitem{\clearlist{language}}

\makeatletter
\renewcommand{\subsection}{\@startsection{subsection}{2}{0pt}%
  {1.5ex plus .2ex}
  {1.5ex plus .2ex}
  {\normalfont\bfseries}}
\makeatother

\newtheorem{theorem}{Theorem}[section]
\newtheorem{proposition}[theorem]{Proposition}
\newtheorem{lemma}[theorem]{Lemma}
\newtheorem{corollary}[theorem]{Corollary}
\newtheorem{innertextassu}{Assumption}
\theoremstyle{definition}
\newtheorem{definition}[theorem]{Definition}
\theoremstyle{remark}
\newtheorem{remark}[theorem]{Remark}
\theoremstyle{plain}

\newenvironment{assump}[1]
  {\renewcommand\theinnertextassu{#1}\innertextassu}
  {\endinnertextassu}

\numberwithin{equation}{section}
\allowdisplaybreaks

\setlist[enumerate]{leftmargin=*}

\renewcommand{\leq}{\leqslant}
\renewcommand{\geq}{\geqslant}
\renewcommand{\le}{\leqslant}
\renewcommand{\ge}{\geqslant}

\newcommand{\T}{\mathbb T}
\newcommand{\N}{\mathbb N}
\newcommand{\R}{\mathbb R}
\newcommand{\E}{\mathbb E}

\newcommand{\cH}{\mathcal H}
\newcommand{\cI}{\mathcal I}

\newcommand{\dd}{\mathop{}\!\mathrm{d}}

\newcommand{\diver}{\operatorname{div}}
\newcommand{\esssup}{\operatorname*{ess\,sup}}
\newcommand{\Var}{\operatorname{Var}}
\newcommand{\Id}{\operatorname{Id}}
\newcommand{\supp}{\operatorname{supp}}

\def\shif{\mathbcal}
\def\cwn{\sigma}

\newcommand{\X}{\mathcal{X}}

\newcommand{\vect}[1]{\bm{#1}}

\DeclareMathOperator{\Proba}{\mathbb{P}}

\DeclareMathOperator{\Trace}{Tr}
\DeclareMathOperator{\Ent}{Ent}
\DeclareMathOperator{\diag}{diag}

\newcommand{\HS}{\textnormal{HS}}

\newcommand{\op}{\textnormal{op}}

\def\inte{\int_{\X}}
\def\inteN{\int_{\X^{N}}}

\def\xN{{\vect x}}

\title{Turnpike-type Chaoticity
for Mean Field Control Problems}
\author{Songbo Wang}
\address{CEREMADE, Université Paris Dauphine, Université PSL,
Paris, France}
\email{wang@ceremade.dauphine.fr}
\author{Wenbin Yan}
\address{CEREMADE, Université Paris Dauphine, Université PSL,
Paris, France}
\email{wenbin.yan@dauphine.eu}

\begin{document}

\begin{abstract}
We establish turnpike-type conditional chaoticity
for mean-field control (MFC) systems with common noise,
both on the torus and in the whole space.
Our assumptions allow mild flat semiconvexity of the running cost
and require a uniform logarithmic Sobolev inequality
for the reference mean-field flow.
We provide sufficient conditions for this inequality in both settings.
Our proof also requires no regularity of the mean-field value function.
The main challenge is to reconcile the forward stochastic Fokker--Planck
evolution of the distributions
with the backward Hamilton--Jacobi--Bellman (HJB) equation governing the
optimal feedbacks.
Our main contribution is to introduce a centered log-Laplace profile,
dual to relative entropy, as a norm-like functional for the backward system.
We establish a comparison principle that exploits dissipation
from both the Laplacian and the Hamiltonian, yielding dimension-free estimates.
The resulting turnpike-type estimate shows
that even strong correlations induced by the initial
and terminal conditions have an exponentially diminishing influence
on chaoticity away from the corresponding time endpoints,
up to a mean-field consistency error.
Under flat convexity,
this estimate recovers the usual uniform-in-time conditional propagation
of chaos (PoC) when the boundary data of the particle and mean-field systems
differ only at the microscopic scale.
\end{abstract}

\maketitle

\setcounter{tocdepth}{1}
\tableofcontents
\newpage

\section{Introduction}\label{sec:introduction}

Mean-field control (MFC) provides a natural mathematical framework for the
centralized control of large populations of weakly interacting agents. In its
probabilistic formulation, the state of a representative agent satisfies a controlled McKean–Vlasov stochastic differential equation,
whose coefficients depend on the law of the state, or on its
conditional law in the presence of common noise. The central planner minimizes a cost functional depending on both the control and the law of the state.
From the analytical viewpoint,
the dynamic programming principle leads formally
to a Hamilton--Jacobi--Bellman (HJB) equation on
the infinite-dimensional space of probability measures.
More precisely, in the presence of common noise of intensity~\(\cwn\),
with state space \(\mathcal X\) equal to either \(\mathbb T^d\)
or \(\mathbb R^d\), and on a horizon \(T>0\),
the value function of the MFC problem,
denoted by \(\mathcal U\colon [0,T]\times\mathcal{P}(\X) \to \R\),
formally solves the HJB equation
\begin{equation}\label{eq: HJB of MFC}
\begin{aligned}
&\partial_t\mathcal U_t(m)
+ ( 1 + \cwn ) \inte \Delta \delta_m\mathcal U_t(m, x) \,m(\dd x)
+ \cwn \iint_{\X^2} \Trace D_{mm}^2\mathcal U_t(m, x, y)\,
m^{\otimes 2}(\dd x, \dd y) \\
&\qquad- \frac{1}{2} \inte {\lvert D_m\mathcal U_t(m, x)\rvert^2} \,m(\dd x)
+ F(m) = 0, \qquad \mathcal U_T(m) = G(m),
\end{aligned}
\end{equation}
where \(F\) and \(G\) are the running and terminal cost functions,
respectively,
and \(\delta_m\), \(D_m\), and \(D_{mm}^2\) denote the flat, intrinsic,
and second-order intrinsic derivatives
as defined in~\cite{CDLLMasterEquation}.
Formally, the characteristics of \eqref{eq: HJB of MFC}
along the optimal flow are described by the first-order optimality system
\begin{equation}\label{eq:MFG}
\left\{
\begin{array}{cl}
(i) & \dd u_t = \bigl(-(1+\cwn)\Delta u_t
+ \frac{1}{2} \lvert\nabla u_t(\cdot)\rvert^2 -
\delta_m F(m_t, \cdot) - F(m_t) - 2\cwn \diver(v_t) \bigr)\dd t
+ \sqrt{2 \cwn} v_t\cdot \dd W_t, \\ [1ex]
(ii) & \dd m_t = \bigl((1+\cwn)\Delta m_t +\diver(m_t \nabla u_t ) \bigr)\dd t
-\sqrt{2 \cwn} \nabla m_t \cdot \dd W_t, \\ [1ex]
(iii) & m_0 = \bar m_0, \qquad u_T(x)
= \delta_m G(m_T, x) + G(m_T), \end{array}
\right.
\end{equation}
where \(W\) is the \(d\)-dimensional common Brownian motion
and \(\bar m_0\) is the initial distribution.
The optimal mean-field flow \(m_t\) satisfies the stochastic
Fokker--Planck equation~(ii) with velocity field \(-\nabla u_t\).
Formally, \(\nabla u_t\) coincides with \(D_m\mathcal U_t(m_t,\cdot)\).
The dual variable \(u_t\) satisfies the backward equation~(i),
where the \(\R^d\)-valued random field \(v_t\) is the integrand
of the stochastic integral with respect to the common Brownian motion \(W\).
This system can also be viewed as a potential mean-field game (MFG),
with running and terminal couplings \(\delta_mF(m,x)+F(m)\)
and \(\delta_mG(m,x)+G(m)\), respectively.

Mean-field control and related mean-field models have found applications in
economics and finance~\cite{ABLLMPDEModels},
crowd motion~\cite{LachapelleWolframMFG}, and, more recently,
the analysis of large-scale
machine-learning models~\cite{EHLMeanFieldOptimalControl}.
We also refer to Chapter~6 of Carmona and Delarue~\cite{CarmonaDelarueMFG1}
for a systematic treatment of the probabilistic formulation
of mean-field control in terms of controlled McKean--Vlasov
dynamics, together with historical remarks and a comprehensive bibliography.

At the microscopic level, the mean-field control problem is naturally
discretized as an \(N\)-particle stochastic control problem in which a
central planner controls \(N\) diffusions interacting
through their empirical measure.
Again by the dynamic programming principle,
with \(F^N\) and \(G^N\) respectively denoting the running
and terminal cost functions in the \(N\)-particle system,
the value function of the \(N\)-particle optimal control problem related
to the above MFC problem, denoted by \(u^N\),
is the solution of the following finite-dimensional HJB equation:
\begin{equation}\label{eq:particle-HJB}
\partial_t u^N_t(\xN)
+ \Delta u^N_t(\xN)
+ \cwn \sum_{i,j\in [N]} \Trace \nabla_{ij}^2 u^N_t(\xN)
- \frac{1}{2} \lvert \nabla u^N_t(\xN) \rvert^2
+ F^N(\xN) = 0, \qquad u^N_T(\xN) = G^N(\xN),
\end{equation}
where
\[
[N]=\{1,\dots,N\}, \qquad \xN=(x_1,\dots,x_N)\in\X^N, \qquad
    \mu_{\xN}=\frac1N\sum_{i=1}^N\delta_{x_i},
\]
and
\[
\nabla_i=\nabla_{x_i},\qquad
\nabla_{ij}^2=\nabla_{x_i}\nabla_{x_j},\qquad
\nabla^\top=(\nabla_1^\top,\dots,\nabla_N^\top),\qquad
\Delta=\sum_{i=1}^N\Delta_{x_i}.
\]
A typical choice of particle costs is
\(F^N(\xN)=NF(\mu_{\xN})\) and \(G^N(\xN)=NG(\mu_{\xN})\).
We keep \(F^N\) and \(G^N\) general
to accommodate non-mean-field perturbations
and terminal costs that strongly correlate the particles.
The conditional law \(m^N_t\) of the optimally controlled particles
given the common noise solves the stochastic Fokker--Planck equation
\begin{equation}\label{eq:particle-FP}
\dd m^N_t = \Bigl( \Delta m^N_t
+ \cwn \sum_{i,j\in [N]} \Trace \nabla_{ij}^2 m^N_t
+ \nabla \cdot ( m^N_t \nabla u^N_t )
\Bigr) \dd t
- \sqrt{2\cwn} \nabla^\top m^N_t \mathbf{1}^N_d \dd W_t,
\end{equation}
where
\[
\mathbf 1_d^N=(I_d,\dots,I_d)^\top\in\R^{Nd\times d}.
\]
From the perspectives of both economic modeling and statistical physics,
the mean-field description is justified by the convergence
of the \(N\)-particle system as \(N\to\infty\).
This convergence has two aspects.
The first is the convergence of the normalized value functions \(u^N/N\)
to the mean-field value function \(\mathcal U\).
The second is propagation of chaos (PoC)
for the optimally controlled particle laws \(m_t^N\)
toward a mean-field flow \(m_t\).
Compactness arguments give convergence without rates:
Budhiraja, Dupuis and Fischer~\cite{BDFLargeDeviation}
introduced a relaxed-control formulation that restores compactness,
and Lacker~\cite{LackerLimitTheory} extended it to general coefficients.
When \eqref{eq: HJB of MFC} admits a sufficiently regular solution,
for instance on short horizons or under flat or displacement convexity,
sharp \(1/N\) rates for the value functions
and the corresponding PoC for optimal paths were obtained
by Germain, Pham and Warin~\cite{GPWRateConvergence},
Cardaliaguet and Souganidis~\cite{CardaliaguetSouganidisRegularity},
and Cardaliaguet, Jackson, Mimikos-Stamatopoulos
and Souganidis~\cite{CJMSPSharpConvergence}.
Without such regularity,
Daudin, Delarue and Jackson~\cite{DDJOptimal}
obtained the rate \(1/\sqrt N\).
All these estimates hold for a fixed horizon,
with constants typically growing exponentially in \(T\)~\cite{CJMSPSharpConvergence,
CardaliaguetSouganidisRegularity}.
In many applications, however, the horizon is long,
or the quantity of interest is a stationary state or an ergodic criterion.
This raises the question
whether the limits \(N\to\infty\) and \(T\to\infty\) commute.

For mean-field control, the long-time behavior is well understood
at the mean-field level under convexity conditions.
In the spirit of the turnpike phenomenon
of Tr\'elat and Zuazua~\cite{TrelatZuazuaTurnpike},
Cardaliaguet and Porretta~\cite{CardaliaguetPorrettaLongTime}
and Cardaliaguet, Maillet and the second-named author~\cite{CMYLongTime}
showed on the torus that mean-field flows stay close
to the stationary solution of the ergodic problem
away from the initial and terminal times.
The second-named author extended this theory to the whole space
with common noise~\cite{YanLongTime}.
At the particle level, by contrast, results are scarce.
The only result known to the authors
concerns the linear-quadratic model with common
noise~\cite{BayraktarJianConvergence}.
The mean-field turnpike results concern only the limiting system
as \(N\to\infty\), while for finite \(N\), one still needs to control the correlations between particles uniformly in \(T\),
which the existing estimates for propagation of chaos fail to do
as their constants grow with \(T\).

For uncontrolled McKean--Vlasov diffusions,
such uniform-in-time estimates are available, to the best of our knowledge,
only under either flat or displacement
convexity~\cite{MalrieuLSI,DelarueTseUniformPOC,ulpoc},
and they suggest which quantity to use.
Under flat convexity~\cite{ulpoc}, chaoticity is measured through
the modulated free energy, which combines relative entropy
with the interaction energy, in the spirit of Serfaty~\cite{SerfatyME}
and Bresch, Jabin and
Wang~\cite{BJWAttractive,BJWMFE,BJWPKSCompteRendu}.
The dissipation of the free energy along the diffusion
is of Fisher information type.
A logarithmic Sobolev inequality then yields
exponential decay of the free energy.
Because relative entropy, Fisher information,
and the logarithmic Sobolev inequality tensorize
with constants independent of \(N\),
the resulting rate is dimension-free.
Under displacement convexity, by contrast,
chaoticity is measured in Wasserstein distance,
which the uniformly monotone drift contracts
through synchronous coupling.
Thus the dissipation comes from the Laplacian in the former case
and from the drift in the latter.
This Laplacian mechanism suggests measuring chaoticity in relative entropy
for mean-field control under flat convexity as well.
However, the optimal feedback \(-\nabla u_t^N\) is determined backward
from the terminal cost, so these forward arguments do not transfer
as they stand.

In this paper, we compare, over the whole interval \([0,T]\),
the conditional law \(m_t^N\) of the controlled particles
with the \(N\)-fold product \(m_t^{\otimes N}\)
of a flow \(m_t\) solving \eqref{eq:MFG}.
This product describes \(N\) particles that are independent
given the common noise, each distributed according to \(m_t\).
Measuring the discrepancy by the relative entropy
\(\cH(\nu\mid m):=\langle\nu,\log(\dd\nu/\dd m)\rangle\),
we show that, under suitable conditions on \(m_t\) and on the costs,
for all \(t\in[0,T]\),
\begin{equation}\label{eq:intro-turnpike}
    \E\cH(m_t^N\mid m_t^{\otimes N})
    \leq C\bigl(e^{-ct}\,\E\cH(m_0^N\mid m_0^{\otimes N})
        +e^{-c(T-t)}C_T+1\bigr),
\end{equation}
where \(c\), \(C>0\) are independent of \(N\), \(T\),
and the common-noise intensity \(\cwn\).
Here, \(C_T\geq0\), independent of \(t\), measures the mismatch
between the particle terminal cost \(G^N\)
and its mean-field counterpart at \(m_T\),
and the constant term accounts for the mean-field consistency error
of the running cost.
We call this two-sided relaxation \emph{turnpike-type chaoticity}:
the influence of each boundary mismatch decays exponentially
with the distance to the corresponding endpoint.
If both mismatches are of order one,
the relative entropy is uniformly bounded by \eqref{eq:intro-turnpike},
which implies uniform-in-time PoC.
If both are of order \(N\), the relative entropy per particle
is still small away from the initial and terminal times.
A terminal mismatch of this order may arise, for instance,
when the terminal cost induces strong correlations between particles.

To compare the two systems, we use the modulated free energy method.
Throughout the paper, \((u,m,v)\) is a reference solution
of \eqref{eq:MFG} satisfying the regularity and uniform bounds
required in the main result.
We compare the particle value function
with the lifted reference value function through the value discrepancy
\[
    U_t^N(\xN):=u_t^N(\xN)-\sum_{i=1}^N u_t(x_i),
\]
and measure the nonlinearity of the costs
by the modified Bregman remainders
\[
    B_K^N(\xN,m):=K^N(\xN)-NK(m)
        -N\langle\mu_{\xN}-m,\delta_mK(m,\cdot)\rangle,
    \qquad K\in\{F,G\}.
\]
In the canonical case \(K^N(\xN)=NK(\mu_{\xN})\),
\(B_K^N(\xN,m)\) is \(N\) times the Bregman divergence of \(K\)
between \(\mu_{\xN}\) and \(m\),
and is therefore nonnegative whenever \(K\) is flat convex.
By the terminal conditions in \eqref{eq:particle-HJB} and \eqref{eq:MFG},
\(U_T^N\) equals \(B_G^N(\cdot,m_T)\) up to an additive constant.
When \(\mathcal U_t\) is smooth at \(m_t\)
and \(\nabla u_t=D_m\mathcal U_t(m_t,\cdot)\),
\(U_t^N\) coincides, up to a spatial constant,
with the Bregman remainder of \(u_t^N\) with respect to \(N\mathcal U_t\),
\[
    u_t^N(\xN)-N\mathcal U_t(m_t)
    -N\bigl\langle\mu_{\xN}-m_t,\delta_m\mathcal U_t(m_t,\cdot)\bigr\rangle.
\]
Hence \(U_t^N\) is the value-function analogue of \(B_F^N\).
Since the comparison involves only the first-order system \eqref{eq:MFG},
and not the HJB equation \eqref{eq: HJB of MFC},
our results do not assume flat differentiability
of \(\mathcal U\),
nor do they require the reference flow to minimize the MFC cost.
Any solution of the first-order system
with the bounds required in the main result may serve as reference,
including one that is only a critical point of the MFC cost.
In fact, the turnpike-type chaoticity estimate holds in the Kuramoto model
even when \(\mathcal U_t\) fails to be flat differentiable at \(m_t\),
where regularity-based approaches break down.

To prove \eqref{eq:intro-turnpike},
we adapt the modulated free energy method to the control.
The particle feedback \(-\nabla u_t^N\) differs
from the reference feedback by \(-\nabla U_t^N\),
so we add to the relative entropy
the pairing between the law and value discrepancies
and consider, for probability measures \(\nu\) on \(\X^N\),
the modulated free energy
\begin{equation}\label{eq:intro-free-energy}
    \cH(\nu\mid m_t^{\otimes N})
    +\langle\nu-m_t^{\otimes N},U_t^N\rangle.
\end{equation}
At \(\nu=m_t^N\), this free energy satisfies
a dissipation identity of gradient-flow type.
Indeed, we combine the forward entropy evolution
with the backward equation for \(U^N\).
The common-noise terms cancel in expectation,
and we obtain formally
\begin{equation}\label{eq:intro-modulated-free-energy}
\begin{aligned}
    \frac{\dd}{\dd t}\E\Bigl[\cH(m_t^N\mid m_t^{\otimes N})
        +\langle m_t^N-m_t^{\otimes N},U_t^N\rangle\Bigr]
    ={}&-\frac12\E\biggl\langle m_t^N,
            \biggl\lvert\nabla\log\frac{\dd m_t^N}{\dd m_t^{\otimes N}}
                +\nabla U_t^N\biggr\rvert^{2}\biggr\rangle\\
       &-\frac12\E\cI(m_t^N\mid m_t^{\otimes N})
        -\E\langle m_t^N-m_t^{\otimes N},B_F^N(\cdot,m_t)\rangle\\
       &-\frac12\E\langle m_t^{\otimes N},\lvert\nabla U_t^N\rvert^2\rangle.
\end{aligned}
\end{equation}
Here, \(\cI(\nu\mid m):=
\langle\nu,\lvert\nabla\log(\dd\nu/\dd m)\rvert^2\rangle\)
denotes the relative Fisher information.
The term involving the remainder of the running cost
is absorbed by the Fisher information up to an error of order one,
provided that \(\langle m_t^{\otimes N},B_F^N(\cdot,m_t)\rangle\)
is bounded above by a constant of order one
and that, for every probability measure \(\nu\) on \(\X^N\),
\(-\langle\nu,B_F^N(\cdot,m_t)\rangle\) is bounded above,
up to an additive constant,
by a fixed multiple strictly smaller than \(1/2\)
of \(\cI(\nu\mid m_t^{\otimes N})\).
The backward determination of the feedback noted above enters
through the pairing \(\langle m_t^N-m_t^{\otimes N},U_t^N\rangle\):
since \(U_t^N\) is determined backward from \(t=T\),
this pairing has no definite sign.
Hence \eqref{eq:intro-modulated-free-energy} alone
does not close a forward Gronwall argument.

Nor is the control-theoretic argument of our companion
paper~\cite{tcmfs}, which covers mean-field control without common noise,
available here, since it relies on a time-reversal symmetry
that common noise breaks.
The pairing must therefore be controlled by backward estimates on \(U_t^N\),
propagated from the terminal time.
For the backward equation, however,
no functional yielding dissipation estimates
uniform in both \(N\) and \(T\) for general interactions
seems to be available.
For forward--backward systems,
a natural approach is to measure the forward and backward components
in dual quantities,
so that stability transfers between them through their pairing.
The long-time analysis of mean-field games
relies on this structure,
with the \(L^2\) duality on the torus~\cite{CMYLongTime}
and the weighted supremum and total variation norms
on the whole space~\cite{YanLongTime}.
This structure is particularly useful with common noise,
because the backward equation then carries
an additive martingale part,
which vanishes in expectation
once paired with the forward component~\cite{YanLongTime}.
However, these \(L^2\) and weighted supremum norms
do not tensorize across \(N\) particles
with constants independent of \(N\),
so they do not yield uniform estimates
for the finite-dimensional HJB equation \eqref{eq:particle-HJB}.

Under displacement convexity, this structure is also quantitative,
with Lipschitz bounds on the backward side
and Wasserstein distances on the forward side.
For mean-field control, the monotone drift is not given
but determined backward.
The backward Hamilton--Jacobi equation
propagates the displacement convexity of the costs to the value function,
so the optimal drift is uniformly monotone.
The forward Wasserstein contraction of the uncontrolled case then applies
both to the mean-field flow and to the particle system.
Differentiating the same equation in space through a Bernstein-type argument
contracts the Lipschitz seminorm backward in time.
Since the pairing of a Lipschitz function
with the difference of two probability measures
is bounded by its Lipschitz seminorm times their Wasserstein distance,
the forward and backward estimates can be combined
over arbitrary horizons.
The Riccati analysis of the linear-quadratic model
in~\cite{BayraktarJianConvergence}
can be read in this way.
This route needs a monotone drift,
which flat convexity does not provide;
on the torus, for instance, no nonconstant potential is globally convex.
Our estimate \eqref{eq:intro-turnpike} is in relative entropy,
so we look for backward estimates in terms of its dual.
Relative entropy is not a norm,
but by the Donsker--Varadhan variational formula
its convex dual is the logarithmic Laplace transform.

This duality enters through the minimum of the modulated free energy
\eqref{eq:intro-free-energy} over \(\nu\):
\begin{equation}\label{eq:intro-free-energy-minimum}
    \inf_{\nu}\bigl\{\cH(\nu\mid m_t^{\otimes N})
        +\langle\nu-m_t^{\otimes N},U_t^N\rangle\bigr\}
    =-\log\langle m_t^{\otimes N},e^{-U_t^N}\rangle
        -\langle m_t^{\otimes N},U_t^N\rangle.
\end{equation}
Here, the infimum is taken over probability measures \(\nu\) on \(\X^N\)
with \(\cH(\nu\mid m_t^{\otimes N})<\infty\),
and it is attained at the measure with density
\(e^{-U_t^N}/\langle m_t^{\otimes N},e^{-U_t^N}\rangle\)
with respect to \(m_t^{\otimes N}\).
The right-hand side of \eqref{eq:intro-free-energy-minimum}
is the logarithmic Laplace transform of \(-U_t^N\),
centered at the mean of \(U_t^N\).
For a probability measure \(m\) and a function \(u\)
with \(\langle m,\lvert u\rvert\rangle<\infty\),
we therefore define the log-Laplace functional and its centered versions by
\[
    \varLambda(u;m):=\log\langle m,e^u\rangle,\qquad
    \varLambda^\pm(u;m):=\varLambda(\pm u;m)\mp\langle m,u\rangle
    =\sup_{\nu}\bigl\{\pm\langle\nu-m,u\rangle-\cH(\nu\mid m)\bigr\}.
\]
We call \(\varLambda^+\) and \(\varLambda^-\) the positive
and negative centered log-Laplace profiles, respectively.
Both profiles are nonnegative and, like the Lipschitz seminorm,
invariant under the addition of a constant to \(u\).
They measure the upper and lower exponential fluctuations
of \(u\) around its \(m\)-mean.
In this notation, the minimum in \eqref{eq:intro-free-energy-minimum}
equals \(-\varLambda^-(U_t^N;m_t^{\otimes N})\).
Replacing \(U_t^N\) by \(-\vartheta U_t^N\) with \(\vartheta>0\)
in \eqref{eq:intro-free-energy-minimum}
gives the minimum \(-\varLambda^+(\vartheta U_t^N;m_t^{\otimes N})\),
attained at the measure with density proportional to \(e^{\vartheta U_t^N}\).
Evaluating both minimization problems at \(\nu=m_t^N\)
bounds the pairing in \eqref{eq:intro-modulated-free-energy}
from both sides:
for every \(\vartheta>0\),
\[
    -\cH(m_t^N\mid m_t^{\otimes N})
        -\varLambda^-(U_t^N;m_t^{\otimes N})
    \leq\langle m_t^N-m_t^{\otimes N},U_t^N\rangle
    \leq\frac1\vartheta
        \bigl[\cH(m_t^N\mid m_t^{\otimes N})
            +\varLambda^+(\vartheta U_t^N;m_t^{\otimes N})\bigr].
\]
Combined with \eqref{eq:intro-modulated-free-energy}
and the forward entropy dissipation,
this two-sided bound reduces the problem to controlling
\(\varLambda^-(U_t^N;m_t^{\otimes N})\)
and \(\varLambda^+(\vartheta U_t^N;m_t^{\otimes N})\)
along the backward dynamics.
In this sense, the centered profiles are the backward counterparts
of the forward relative entropy.

The main contribution of this paper is to establish
dissipation of the centered profiles
along the backward particle dynamics, uniformly in \(N\) and \(T\).
In contrast with the forward relative entropy,
this dissipation is carried by the backward Hamilton--Jacobi equation
and propagates from the terminal time alone.
Under suitable conditions on the reference flow and the particle costs,
we show that, for all \(t\in[0,T]\),
\begin{equation}\label{eq:intro-negative-profile}
    \E\varLambda^-(U_t^N;m_t^{\otimes N})
    \leq e^{-c(T-t)}\,\E\varLambda^-(U_T^N;m_T^{\otimes N})+C,
\end{equation}
where \(c\), \(C>0\) are again independent of \(N\) and \(T\).
Here, the conditions are a uniform logarithmic Sobolev inequality for \(m_t\),
a semiconvexity bound for \(u_t\),
a spatial semiconcavity bound for the particle costs \(F^N\) and \(G^N\),
and the bound on the remainder \(B_F^N(\cdot,m_t)\)
in terms of the Fisher information noted above.
They accommodate running costs that are flat convex,
flat semiconvex with a small flat concave part,
or displacement convex.
Using the control \eqref{eq:intro-negative-profile}
of the negative profile,
we then obtain, for \(\vartheta>0\) small enough
and for all \(t\in[0,T]\),
\[
\begin{aligned}
    \E\varLambda^+(\vartheta U_t^N;m_t^{\otimes N})
    &\leq Ce^{-c(T-t)}\,\E\bigl[\varLambda^+(\vartheta U_T^N;m_T^{\otimes N})
        +\varLambda^-(U_T^N;m_T^{\otimes N})\bigr]+C,\\
    \E\cH(m_t^N\mid m_t^{\otimes N})
    &\leq Ce^{-ct}\,\E\cH(m_0^N\mid m_0^{\otimes N})
        +Ce^{-c(T-t)}\,\E\bigl[\varLambda^+(\vartheta U_T^N;m_T^{\otimes N})
        +\varLambda^-(U_T^N;m_T^{\otimes N})\bigr]+C.
\end{aligned}
\]
The second estimate is \eqref{eq:intro-turnpike} with
\(C_T=\E\bigl[\varLambda^+(\vartheta B_G^N(\cdot,m_T);m_T^{\otimes N})
+\varLambda^-(B_G^N(\cdot,m_T);m_T^{\otimes N})\bigr]\),
since both profiles are invariant under the addition of a constant.

\subsubsection*{Organization of the Paper}
The paper is organized as follows.
Section~\ref{sec:main-results} states the assumptions,
the main result, and its applications to flat convex costs
and to the Kuramoto model.
Section~\ref{sec:method} presents the method formally
on the comparison of a mean-field value function
with a reference solution of the mean-field system.
Section~\ref{sec:notation} introduces the notation
and gives sufficient conditions for the assumptions.
Section~\ref{sec:preliminaries} establishes the regularity estimates,
the evolution of the log-Laplace functional,
and the functional inequalities needed in the proofs.
Section~\ref{sec:turnpike} derives the backward profile
and forward entropy estimates and combines them to prove the main results.
Appendix~\ref{app:gronwall} proves the two-sided Gronwall lemma,
and Appendix~\ref{appendix:b} contains the technical proofs
deferred from Sections~\ref{sec:notation}
and~\ref{sec:preliminaries}.

\subsubsection*{AI use}
After developing the main ideas of their earlier work on mean-field
Schr\"odinger problems~\cite{tcmfs}, the authors began studying mean-field
control with common noise and identified the log-Laplace quantity as a
natural functional for the backward equation. In August 2026, through
discussions with ChatGPT (OpenAI), they obtained uniform-in-time
propagation of chaos when the terminal discrepancy is \(O(1)\).
The AI-proposed argument did not handle larger terminal discrepancies.
In September 2026, without AI assistance, the authors found a method
for handling general terminal discrepancies. This is the method
presented in this paper.

The authors directed AI to generate an initial draft, which they then
substantially revised. Finally, they used AI to assist with correctness
checks and language polishing. They reviewed the manuscript in its
entirety and take full responsibility for all mathematical content.

\subsubsection*{Funding}
Both authors acknowledge funding provided
by the European Research Council (ERC)
under the European Union's Horizon Europe research and innovation programme
(ELISA project, grant agreement No.~101054746).
This funding supported W.\,Y.'s visit to Nice at the invitation of S.\,W.
Views and opinions expressed are, however, those of the authors only
and do not necessarily reflect those of the European Union
or the European Research Council Executive Agency.
Neither the European Union nor the granting authority can be held
responsible for them.

S.\,W. also acknowledges funding provided by the French State and administered
by the French National Research Agency (ANR) under the France 2030 programme
(reference ANR-23-IACL-0008).

\section{Main Results}\label{sec:main-results}

We now state precisely the turnpike-type chaoticity estimate
announced in the introduction,
the assumptions it requires, and two of its applications.
The objects are those of the introduction:
the particle value function \(u^N\) and the particle flow \(m^N\)
solving \eqref{eq:particle-HJB}--\eqref{eq:particle-FP},
the reference solution \((u,m,v)\) of \eqref{eq:MFG},
the value discrepancy \(U_t^N\),
and the centered log-Laplace profiles \(\varLambda^\pm\).

\subsection{Assumptions}\label{subsec:assumptions}
Throughout the paper, the cost functions
$F,G\colon\mathcal P_2(\X)\to\R$ are continuous and flat differentiable,
and their flat derivatives $\delta_mF$ and $\delta_mG$ admit versions
that are jointly continuous on $\mathcal P_2(\X)\times\X$
and, when $\X=\R^d$, satisfy
\begin{equation}\label{eq:flat-derivative-growth}
    \lvert\delta_mK(m,x)\rvert
    \leq C\bigl(1+\langle m,\lvert\cdot\rvert^2\rangle+\lvert x\rvert^2\bigr),
    \qquad K\in\{F,G\},
\end{equation}
for some constant $C<\infty$.
These conditions give a meaning to \eqref{eq:MFG}
and to the modified Bregman remainders defined below,
and make these remainders continuous along the reference flow.

We impose three assumptions concerning the mean-field flow
(Assumption~\ref{ass:reference}),
the regularity of the $N$-particle cost functions
(Assumption~\ref{ass:regularity_on_NC}),
and the growth and energy bounds
for the modified Bregman remainders (Assumption~\ref{ass:energy-bound}).
The first parts provide the regularity and integrability needed
for the finite-horizon arguments.
The second parts give bounds with constants independent of $N$ and $T$.
The subscripts $0$ or $F$ indicate this uniformity for parameters such
as $\rho_0$ and $\Delta_F^\pm$.
In Section~\ref{sec:examples},
Lemmas~\ref{prop:reference-torus}
and~\ref{prop:reference-whole-space} give sufficient conditions
for Assumption~\ref{ass:reference} on $\T^d$ and $\R^d$, respectively.
Lemma~\ref{prop:flat-convex-verification} gives sufficient conditions
for Assumptions~\ref{ass:regularity_on_NC} and~\ref{ass:energy-bound}
under flat convexity and regularity.

\begin{assump}{MF}\label{ass:reference}
We impose the following conditions on the mean-field flow:
\begin{enumerate}
    \item Let $(u,m,v)$ solve \eqref{eq:MFG} in the sense
    of~\cite[Definition~5.1]{YanLongTime}, or its periodic counterpart when
    $\X=\T^d$:
    the forward equation is satisfied weakly and the backward equation strongly
    in the senses defined in~\cite{CMYLongTime}.
    In particular, the solution has the finite-horizon local regularity
    and integrability of that definition,
    $u\in C([0,T];C^1_{\mathrm{loc}})$ almost surely
    and $m\in C([0,T];\mathcal P_2(\X))$ almost surely.
    Assume that $\E\langle m_0,w_2\rangle<\infty$ and that,
    for each finite horizon $T>0$,
    \[
        \esssup_{\omega}\sup_{t\in[0,T]}
        \bigl(\lVert(\nabla^2u_t)_+\rVert_{L^\infty(\X)}
        +\lvert\nabla u_t(0)\rvert\bigr)<\infty,
    \]
    where the Hessian $\nabla^2u_t$ is understood in the distributional sense.
    \item Moreover, there exist deterministic constants $\rho_0>0$
    and $C_0^-\geq0$, independent of $N$ and $T$, such that,
    almost surely, for every $t\in[0,T]$,
    \begin{equation}
    \label{eq:reference-logarithmic Sobolev inequality-semiconvexity}
        2\rho_0\cH(\nu\mid m_t)\leq\cI(\nu\mid m_t)
        \quad\text{for every }\nu\in\mathcal P_2(\X),\qquad
        -C_0^-I_d\leq\nabla^2u_t.
    \end{equation}
\end{enumerate}
\end{assump}

\begin{assump}{NC}\label{ass:regularity_on_NC}
We impose the following regularity conditions
on the $N$-particle cost functions.
\begin{enumerate}
    \item For each $K\in\{F,G\}$ and $N\geq1$,
    we have $K^N\in C^2(\X^N)$ and $\inf_{\xN\in\X^N}K^N(\xN)>-\infty$.
    \item Moreover, there exists a deterministic constant $C_0^+\geq0$,
    independent of $N$ and $T$, such that for every $N\geq1$ and $\xN\in\X^N$,
    \begin{equation}\label{eq:particle-cost-semiconcavity}
        \nabla^2F^N(\xN)\leq (C_0^+)^2I_{dN},
        \qquad \nabla^2G^N(\xN)\leq C_0^+I_{dN}.
    \end{equation}
\end{enumerate}
\end{assump}

We define the modified Bregman remainders associated
with the cost functions \(F\) and \(G\) by
\[
    B_K^N(\xN,m):=K^N(\xN)-NK(m)
    -N\bigl\langle\mu_{\xN}-m,\delta_mK(m,\cdot)\bigr\rangle,
    \qquad K\in\{F,G\}.
\]

\begin{assump}{EB}\label{ass:energy-bound}
The modified Bregman remainders satisfy the following growth and energy bounds.
\begin{enumerate}
    \item For each $K\in\{F,G\}$, each $N\geq1$, and each finite horizon $T>0$,
    there exist $p_K=p_K(N,T)\in[0,2)$
    and a deterministic constant $C_{N,T}<\infty$ such that,
    almost surely, for every $(t,\xN)\in[0,T]\times\X^N$,
    \begin{equation}\label{eq:remainder_negative}
        -C_{N,T}(1+\lvert\xN\rvert^2)^{p_K/2}
        \leq B_K^N(\xN,m_t)
        \leq C_{N,T}(1+\lvert\xN\rvert^2).
    \end{equation}
    \item Moreover, there exist deterministic constants $\eta_0\in(0,1]$
    and $M_0,\Delta_F^-,\Delta_F^+\geq0$, independent of $N$ and $T$,
    such that the bounds below hold almost surely for every $N\geq1$,
    $t\in[0,T]$, and $\nu\in\mathcal P_2(\X^N)$.
    \begin{equation}\label{eq:energy-bound}
        -\frac{1-\eta_0}{2}\cI(\nu\mid m_t^{\otimes N})-\Delta_F^-
        \leq\bigl\langle\nu,B_F^N(\cdot,m_t)\bigr\rangle
        \leq M_0\cH(\nu\mid m_t^{\otimes N})+\Delta_F^+.
    \end{equation}
\end{enumerate}
\end{assump}

\subsection{Main Result}

\begin{theorem}[Turnpike-type Chaoticity]\label{thm:main}
Suppose that Assumptions~\ref{ass:reference}, \ref{ass:regularity_on_NC},
and~\ref{ass:energy-bound} hold.
Let $(u^N,m^N)$ be the solution
of \eqref{eq:particle-HJB}--\eqref{eq:particle-FP},
and let $(u,m,v)$ be the reference solution
in Assumption~\ref{ass:reference}.
Suppose that $\E[\cH(m_0^N\mid m_0^{\otimes N})]<\infty$,
and fix $\vartheta>0$ satisfying
\begin{equation}\label{eq:main-profile-parameter}
    (C_0^-+C_0^+)\vartheta<\rho_0,\qquad M_0\vartheta<\rho_0.
\end{equation}
Then there exist constants $C\ge1$ and $\kappa>0$, depending only on $C_0^-$,
$C_0^+$, $\eta_0$, $\rho_0$, $M_0$, and $\vartheta$, such that,
for every $t\in[0,T]$,
\begin{equation}\label{eq:main-result}
\begin{aligned}
    &\E\bigl[\cH(m_t^N\mid m_t^{\otimes N})+\varLambda^+(\vartheta U_t^N;
    m_t^{\otimes N})+\varLambda^-(U_t^N; m_t^{\otimes N})\bigr]
    \leq C e^{-\kappa t}\E\bigl[\cH(m_0^N\mid m_0^{\otimes N})\bigr]\\
    &\qquad+C e^{-\kappa(T-t)}\E\bigl[\varLambda^+(\vartheta B_G^N(\cdot,m_T);
    m_T^{\otimes N})+\varLambda^-(B_G^N(\cdot,m_T); m_T^{\otimes N})\bigr]
    +C(\Delta_F^-+\Delta_F^+).
\end{aligned}
\end{equation}
In particular, $C$ and $\kappa$ are independent of $N$, the time horizon,
and the common-noise intensity.
\end{theorem}

The entropy term in \eqref{eq:main-result} measures the discrepancy between the
conditional particle law and the reference product law,
while the centered profiles measure the spatial fluctuations
of the backward value-function discrepancy.
The three terms on the right-hand side correspond, respectively,
to the initial-law mismatch, the terminal-cost mismatch,
and the mean-field consistency error in the running cost.
The contributions of the initial and terminal mismatches
decay exponentially in \(t\) and \(T-t\), respectively,
hence the term ``turnpike-type'' chaoticity.
If \(m_0^N=m_0^{\otimes N}\) and the cost functions are
flat convex and sufficiently regular,
we recover uniform-in-time propagation of chaos.

The estimate \eqref{eq:main-result} is not normalized by \(N\).
When its right-hand side is of order one,
the conditional particle law stays at bounded relative entropy
from the product law, uniformly in \(N\) and \(t\).
When the terminal mismatch is of order \(N\),
the estimate still controls the relative entropy per particle
away from the terminal time.
The two corollaries below illustrate these two cases.
Theorem~\ref{thm:main} is proved in Section~\ref{subsec:main-proofs}.

Although this paper focuses on quadratic Hamiltonians,
the log-Laplace approach also applies to sufficiently smooth,
strongly convex Hamiltonians and more general nondegenerate diffusions.

\subsection{Applications: Flat Convexity and the Kuramoto Model}

We present two corollaries as applications of our main result.
The first establishes uniform-in-time propagation of chaos
under flat convexity.
The second uses the Kuramoto model to show
that our method yields a turnpike-type chaoticity estimate even
when the mean-field value function fails to be flat differentiable
at the stationary distribution, as claimed in the introduction.
In this example, both costs are flat concave,
with a small interaction strength in the running cost and a large one
in the terminal cost.
For the first corollary, we formalize the required structural condition
on the cost functions as follows.

\begin{assump}{FC}\label{ass:flat-convex-regularity}
We say that $K\colon\mathcal P_2(\X)\to\R$
satisfies Assumption~\ref{ass:flat-convex-regularity} if it is bounded
from below, twice continuously flat differentiable,
and flat convex, in the sense that
\begin{equation}\label{eq:flat-convexity}
    K(\nu)-K(m)-\bigl\langle\nu-m,\delta_mK(m,\cdot)\bigr\rangle\geq0,
    \qquad m,\nu\in\mathcal P_2(\X).
\end{equation}
We further require that $\delta_{mm}^2K$, $D_xD_mK$,
and $D_{mm}^2K$ admit jointly continuous versions satisfying
\begin{equation}\label{eq:bounded-cost-derivatives}
    \sup_{m\in\mathcal P_2(\X),\,x\in\X}{\lvert D_xD_mK(m,x)\rvert}
    +\sup_{m\in\mathcal P_2(\X),\,x,y\in\X}
    \bigl(\lvert\delta_{mm}^2K(m,x,y)\rvert+\lvert D_{mm}^2K(m,x,y)\rvert\bigr)
    <\infty.
\end{equation}
\end{assump}

\begin{corollary}[Uniform-in-time propagation
of chaos]\label{cor:uniform-propagation-of-chaos}
Suppose that Assumption~\ref{ass:reference} holds and that
\[
    F^N(\xN)=NF(\mu_{\xN}),\qquad G^N(\xN)=NG(\mu_{\xN}),
    \qquad m_0^N=m_0^{\otimes N}.
\]
Assume, in addition, that $F$
and $G$ satisfy Assumption~\ref{ass:flat-convex-regularity}.
Then there exists a constant $C$, depending only on $\rho_0$, $C_0^-$, $d$,
$F$ and $G$, hence independent of $N$ and $T$, such that
\begin{equation}\label{eq:uniform-empirical-convergence}
    \sup_{t\in[0,T]}\E\biggl[ \inteN \mathbf d_2(\mu_{\xN},m_t)^2
    m_t^N (\dd\xN) \biggr]
    \leq C
    \begin{cases}
        N^{-1/2}, & d<4,\\
        N^{-1/2}\log(1+N), & d=4,\\
        N^{-2/d}, & d>4,
    \end{cases}
\end{equation}
where $\mathbf{d}_2$ denotes the 2-Wasserstein distance on $\mathcal{P}_2(\X)$.
\end{corollary}

Under the assumptions of Corollary~\ref{cor:uniform-propagation-of-chaos},
the terminal profiles are bounded uniformly in \(N\) and \(T\),
so Theorem~\ref{thm:main} bounds
\(\E[\cH(m_t^N\mid m_t^{\otimes N})]\) uniformly in \(N\) and \(t\).
By Talagrand's inequality for \(m_t^{\otimes N}\),
this bound contributes only an error of order \(1/N\)
to the left-hand side of \eqref{eq:uniform-empirical-convergence}.
The rates in \eqref{eq:uniform-empirical-convergence},
and their dependence on \(d\),
therefore come from the empirical measure of \(N\) independent samples
of \(m_t\)~\cite{FournierGuillinConvergenceWasserstein}.

We consider mean-field control with the cosine interaction
of the Kuramoto model~\cite{BertiniGiacominPakdamanKuramoto}
on $\X=\R/(2\pi\mathbb Z)$ with $\sigma=0$.
We use the uniform law $\bar m(\dd x)=\dd x/(2\pi)$
as the stationary reference measure.
The running and terminal costs are
\[
    F(m)=-\frac{\kappa_F}{2}\iint_{\X^2}\cos(x-y)\,m(\dd x)m(\dd y),
    \qquad
    G(m)=-\frac{\kappa_G}{2}\iint_{\X^2}\cos(x-y)\,m(\dd x)m(\dd y),
\]
where $0<\kappa_F<1$ and $\kappa_G>4$.
In the particle problem, we take $F^N(\xN)=NF(\mu_{\xN})$,
$G^N(\xN)=NG(\mu_{\xN})$, and $m_0^N=\bar m^{\otimes N}$.

\begin{corollary}[The Kuramoto model]\label{cor:kuramoto}
There exist constants $C,\kappa>0$ depending only on $\kappa_F$ and $\kappa_G$,
independent of $N$ and $T$, such that for every $t\in[0,T]$,
\begin{equation}\label{eq:kuramoto-entropy}
    \frac{1}{N}\cH(m_t^N\mid \bar m^{\otimes N})
    \leq C\biggl(e^{-\kappa(T-t)}+\frac{1}{N}\biggr),
\end{equation}
while the mean-field value function $\mathcal U_t$ fails
to be flat differentiable at $\bar m$ whenever $\kappa_G(1-e^{-2(T-t)})>4$.
\end{corollary}

Here, the terminal mismatch is of order \(N\):
the remainder \(B_G^N(\cdot,\bar m)\) takes values
in \([-\kappa_GN/2,0]\),
so the terminal profiles in \eqref{eq:main-result}
are bounded by a multiple of \(N\).
Theorem~\ref{thm:main} then bounds
\(\cH(m_t^N\mid\bar m^{\otimes N})\)
by \(CNe^{-\kappa(T-t)}+C\),
and dividing by \(N\) gives \eqref{eq:kuramoto-entropy}.
Both corollaries are proved in Section~\ref{subsec:main-proofs}.

\section{The Method on a Mean-Field Comparison}\label{sec:method}

Before the proofs, we run the argument behind Theorem~\ref{thm:main}
on a simpler problem:
the comparison of a mean-field value function with a reference solution
of the mean-field system.
As in other modulated methods,
this comparison is a stability estimate for the limit system
and is simpler than the comparison of the particle system
with the mean-field system in Theorem~\ref{thm:main},
since both objects live on \(\mathcal P(\mathcal X)\).
The proof of Theorem~\ref{thm:main}
in Section~\ref{subsec:main-proofs} follows the same steps on \(\mathcal X^N\).
There, the constants must be independent of \(N\),
and the mismatch between \(F^N\) and \(NF\)
produces the mean-field consistency error in Theorem~\ref{thm:main}.

We work without common noise.
As in Theorem~\ref{thm:main},
the reference \((u,m)\) is a solution of \eqref{eq:MFG} with \(\cwn=0\),
sufficiently regular, with suitable growth at infinity,
and satisfying the bounds recalled below.
In place of the particle value function \(u^N/N\),
we take a solution \(\mathcal U'\) of \eqref{eq: HJB of MFC}
with the same running cost \(F\)
and a possibly different terminal condition,
and we denote by \(m_t'\) its optimal flow,
whose initial distribution may differ from \(m_0\).
All calculations below are formal:
we assume that \(\mathcal U'\) is flat differentiable
and that all quantities are sufficiently regular and integrable.

Our starting point is a mean-field interpretation
of the centered log-Laplace profiles.
If we formally approximate \(u_t^N(\boldsymbol{x})/N\)
by \(\mathcal U_t'(\mu_{\boldsymbol{x}})\), the Laplace principle suggests that
\[
    \lim_{N\to\infty}\frac1N
    \varLambda^\pm(U_t^N; m_t^{\otimes N})
    =
    \sup_{\nu\in\mathcal P_2(\mathcal X)}
    \bigl\{\pm\mathcal V_t(\nu)-\mathcal H(\nu\mid m_t)\bigr\},
\]
where
\[
    \mathcal V_t(\nu)
    :=\mathcal U_t'(\nu)-\mathcal U_t'(m_t)
    -\langle\nu-m_t,u_t\rangle.
\]
In particular, \(\mathcal V_t(m_t)=0\),
and when \(u_t=\delta_m\mathcal U_t'(m_t,\cdot)\) up to a constant,
this functional is the Bregman remainder of \(\mathcal U_t'\) at \(m_t\).
This correspondence motivates us to study,
for \(\theta\neq0\), the modulated free energy
and its associated mean-field log-Laplace profile:
\[
    \mathcal G_{\theta,t}(\nu)
    :=\mathcal H(\nu\mid m_t)-\theta\mathcal V_t(\nu),
    \qquad
    \Lambda_{\theta,t}:=-\inf_\nu\mathcal G_{\theta,t}(\nu).
\]
We write \(\Lambda_t^-:=\Lambda_{-1,t}\),
\(\Lambda_{\theta,t}^+:=\Lambda_{\theta,t}\) for \(\theta>0\),
and \(\mathcal G_t^-:=\mathcal G_{-1,t}\).
These profiles are nonnegative because \(\mathcal G_{\theta,t}(m_t)=0\).
For the parameter values used below,
we assume that \(\Lambda_{\theta,t}\) is finite
and that the infimum is attained
at a sufficiently regular measure \(\widehat m_{\theta,t}\);
we write \(\widehat m_t^-:=\widehat m_{-1,t}\).

\subsection{The modulated Hamilton--Jacobi equation}

The main observation is that adding entropy
to the value functional reveals the dissipative structure of the HJB equation.
Identifying measures with their densities, set
\[
    \mathcal H(m):=\int_{\mathcal X}m\log m,
    \qquad
    \mathcal I(m):=\int_{\mathcal X}{\lvert\nabla\log m\rvert^2}\dd m,
    \qquad
    \mathcal S_t':=\mathcal H+\mathcal U_t',
    \qquad
    \mathcal E:=\frac12 \mathcal I+F.
\]
Here, \(\langle\cdot,\cdot\rangle_m\) and \(\lVert\cdot\rVert_m\)
denote the inner product and norm of \(L^2(m)\).
For a functional \(\mathcal J\), we write \(\mathcal J(\nu\mid m)\)
for its Bregman remainder
\(\mathcal J(\nu)-\mathcal J(m)
-\langle\nu-m,\delta_m\mathcal J(m,\cdot)\rangle\);
for \(\mathcal H\) and \(\mathcal I\),
these are the relative entropy and the relative Fisher information.
Since \(D_m\mathcal H(m)=\nabla\log m\),
completing the square in \eqref{eq: HJB of MFC} gives
\[
    \partial_t\mathcal S_t'(\nu)
    -\frac12\lVert D_m\mathcal S_t'(\nu)\rVert_\nu^2
    +\mathcal E(\nu)=0,
    \qquad
    \partial_t m_t'
    =\diver\bigl(m_t'D_m\mathcal S_t'(m_t')\bigr).
\]
The reference solution has the same structure.
With \(\varphi_t:=\log m_t+u_t\),
the two equations of \eqref{eq:MFG} become
\begin{equation}\label{eq:mf-reference}
    \partial_t m_t=\diver(m_t\nabla\varphi_t),
    \qquad
    \partial_t\varphi_t
    =\frac12\lvert\nabla\varphi_t\rvert^2
    -\delta_m\mathcal E(m_t,\cdot)-F(m_t),
\end{equation}
where we used
\(\delta_m\mathcal I(m,\cdot)=-\lvert\nabla\log m\rvert^2-2\Delta\log m\).
Thus \(\varphi_t\) plays for \((u,m)\) the role
that \(\delta_m\mathcal S_t'\) plays for \(\mathcal U'\),
and only these two equations for the reference enter below.

For this formal argument, we use the uniform bounds
from Assumption~\ref{ass:reference} and the mean-field counterpart
of the energy bounds from Assumption~\ref{ass:energy-bound}:
for every \(\nu\) and \(t\),
\[
\begin{aligned}
    &\mathcal I(\nu\mid m_t)
    \ge 2\rho_0\mathcal H(\nu\mid m_t),
    \qquad \nabla^2u_t
    \ge-C_0^-\Id,\\[0.5ex]
    &-\frac{1-\eta_0}{2}\mathcal I(\nu\mid m_t) \le F(\nu\mid m_t)
    \le M_0\mathcal H(\nu\mid m_t).
\end{aligned}
\]
The first inequality is the logarithmic Sobolev inequality for \(m_t\).
The lower bound on \(F(\nu\mid m_t)\)
allows a negative running-cost remainder,
provided that it is dominated by a strict fraction of the Fisher information;
with \(\eta:=\eta_0/2\), it gives the coercivity
\(\mathcal E(\nu\mid m_t)\ge\eta\,\mathcal I(\nu\mid m_t)\).
We also assume that \(\mathcal U_t'\) is
\(C_0^+\)-semiconcave along Wasserstein geodesics,
with \(C_0^+\) independent of the horizon.
In Theorem~\ref{thm:main}, the corresponding bound
\(\nabla^2u_t^N\leq C_0^+I_{dN}\) is not assumed:
Lemma~\ref{lem:uniform-semiconcavity} shows that
the particle HJB equation \eqref{eq:particle-HJB}
propagates it backward in time from the bounds on \(F^N\) and \(G^N\)
in Assumption~\ref{ass:regularity_on_NC}.
In this formal computation, we assume its mean-field counterpart directly.
By the lower bound on \(\nabla^2u_t\),
\(\nu\mapsto-\langle\nu,u_t\rangle\) is \(C_0^-\)-semiconcave, so
\(\mathcal V_t\) is \(C_0\)-semiconcave with \(C_0:=C_0^++C_0^-\).
Finally, the logarithmic Sobolev inequality
implies Talagrand's transport inequality~\cite{OttoVillani},
so that
\begin{equation}\label{eq:mf-transport}
    \mathbf d_2(\nu,m_t)^2
    \le2\rho_0^{-1}\mathcal H(\nu\mid m_t)
    \le\rho_0^{-2}\mathcal I(\nu\mid m_t).
\end{equation}

Since \(\mathcal G_t^-(\nu)
=\mathcal S_t'(\nu)-\mathcal S_t'(m_t)
-\langle\nu-m_t,\varphi_t\rangle\),
differentiating along the reference flow,
using the equation for \(\mathcal S'\) and \eqref{eq:mf-reference},
and completing the square in the terms evaluated at \(m_t\) yields
\begin{equation}\label{eq:mf-modulated-HJ}
    \partial_t\mathcal G_t^-(\nu)
    -\bigl\langle\nabla\varphi_t,
        D_m\mathcal G_t^-(\nu)\bigr\rangle_\nu
    -\frac12\lVert D_m\mathcal G_t^-(\nu)\rVert_\nu^2
    +\mathcal E(\nu\mid m_t)+\mathcal K_t=0,
\end{equation}
where
\(\mathcal K_t:=\lVert D_m\mathcal V_t(m_t)\rVert_{m_t}^2/2\ge0\)
comes from \(D_m\mathcal G_t^-(m_t)=D_m\mathcal V_t(m_t)\).
At \(\widehat m_{\theta,t}\), stationarity gives
\(\theta D_m\mathcal V_t(\widehat m_{\theta,t})
=\nabla\log(\dd\widehat m_{\theta,t}/\dd m_t)\),
and the envelope identity gives
\(\dd\Lambda_{\theta,t}/\dd t
=-\partial_t\mathcal G_{\theta,t}(\widehat m_{\theta,t})\).
Writing
\(\mathcal G_{\theta,t}
=-\theta\mathcal G_t^-+(1+\theta)\mathcal H(\cdot\mid m_t)\),
and using \eqref{eq:mf-modulated-HJ} together with
\(\partial_t\mathcal H(\nu\mid m_t)
=\langle\nabla\varphi_t,\nabla\log(\dd\nu/\dd m_t)\rangle_\nu\),
the stationarity condition converts the quadratic gradient terms
into Fisher information:
\begin{equation}\label{eq:mf-profile-flow}
    \frac{\dd}{\dd t}\Lambda_{\theta,t}
    =
    \biggl(1+\frac1{2\theta}\biggr)
    \mathcal I(\widehat m_{\theta,t}\mid m_t)
    -\theta F(\widehat m_{\theta,t}\mid m_t)
    -\theta\mathcal K_t.
\end{equation}

\subsection{Dissipation of the negative profile}

Taking \(\theta=-1\) in \eqref{eq:mf-profile-flow},
the first two terms combine into the effective potential,
and coercivity gives
\begin{equation}\label{eq:mf-negative-dissipation}
    \frac{\dd}{\dd t}\Lambda_t^-
    =
    \mathcal E(\widehat m_t^-\mid m_t)+\mathcal K_t
    \ge
    \eta\mathcal I(\widehat m_t^-\mid m_t)+\mathcal K_t.
\end{equation}
To close this inequality,
we bound \(\Lambda_t^-\) by the Fisher information at \(\widehat m_t^-\).
Stationarity gives
\(D_m\mathcal V_t(\widehat m_t^-)=-\nabla\log(\dd\widehat m_t^-/\dd m_t)\),
whose squared \(L^2(\widehat m_t^-)\)-norm is
\(\mathcal I(\widehat m_t^-\mid m_t)\).
Since \(\mathcal V_t(m_t)=0\),
semiconcavity along the geodesic from \(\widehat m_t^-\) to \(m_t\)
and the Cauchy--Schwarz inequality give the first inequality in
\begin{equation}\label{eq:mf-negative-bound}
\begin{aligned}
    \Lambda_t^-
    &=-\mathcal H(\widehat m_t^-\mid m_t)
      -\mathcal V_t(\widehat m_t^-)\\
    &\le-\mathcal H(\widehat m_t^-\mid m_t)
      +\sqrt{\mathcal I(\widehat m_t^-\mid m_t)}\,
       \mathbf d_2(\widehat m_t^-,m_t)
      +\frac{C_0}{2}\mathbf d_2(\widehat m_t^-,m_t)^2\\
    &\le\frac{1}{2\rho_0}\mathcal I(\widehat m_t^-\mid m_t)
      +\frac{C_0}{2}\mathbf d_2(\widehat m_t^-,m_t)^2
    \le\frac{\rho_0+C_0}{2\rho_0^2}
       \mathcal I(\widehat m_t^-\mid m_t).
\end{aligned}
\end{equation}
The second inequality follows from Young's inequality
\(\sqrt{\mathcal I(\widehat m_t^-\mid m_t)}\,\mathbf d_2(\widehat m_t^-,m_t)
\le\mathcal I(\widehat m_t^-\mid m_t)/(2\rho_0)
+\rho_0\mathbf d_2(\widehat m_t^-,m_t)^2/2\)
and \(\rho_0\mathbf d_2(\widehat m_t^-,m_t)^2/2
\le\mathcal H(\widehat m_t^-\mid m_t)\);
the third follows again from \eqref{eq:mf-transport}.
Set
\(\lambda^-:=2\eta\rho_0^2/(\rho_0+C_0)\).
Combining \eqref{eq:mf-negative-dissipation}
with \eqref{eq:mf-negative-bound},
then integrating backward from \(T\) and using \(\mathcal K_t\ge0\), we obtain
\begin{equation}\label{eq:mf-negative-gronwall}
    \frac{\dd}{\dd t}\Lambda_t^-
    \ge\mathcal K_t+\lambda^-\Lambda_t^-,
    \qquad
    \Lambda_t^-\le e^{-\lambda^-(T-t)}\Lambda_T^-.
\end{equation}

\subsection{Dissipation of the positive profile}

Fix \(0<\theta\le1/2\), independent of \(T\),
such that \(\theta C_0<\rho_0\)
and \(a_\theta:=\rho_0(2+\theta^{-1})-\theta M_0>0\).
By \eqref{eq:mf-profile-flow},
the logarithmic Sobolev inequality for \(m_t\)
and the upper bound on \(F(\cdot\mid m_t)\) give
\begin{equation}\label{eq:mf-positive-dissipation}
    \frac{\dd}{\dd t}\Lambda_{\theta,t}^+
    \ge a_\theta\mathcal H(\widehat m_{\theta,t}\mid m_t)
    -\theta\mathcal K_t.
\end{equation}
To bound \(\Lambda_{\theta,t}^+\), note that \(\mathcal V_t(m_t)=0\)
and \(\lVert D_m\mathcal V_t(m_t)\rVert_{m_t}^2=2\mathcal K_t\).
Semiconcavity along the geodesic from \(m_t\) to \(\widehat m_{\theta,t}\)
and the Cauchy--Schwarz inequality therefore give the first inequality in
\begin{equation}\label{eq:mf-positive-bound}
\begin{aligned}
    \Lambda_{\theta,t}^+
    &=\theta\mathcal V_t(\widehat m_{\theta,t})
      -\mathcal H(\widehat m_{\theta,t}\mid m_t)\\
    &\le\theta\sqrt{2\mathcal K_t}\,\mathbf d_2(\widehat m_{\theta,t},m_t)
      +\frac{\theta C_0}{2}\mathbf d_2(\widehat m_{\theta,t},m_t)^2
      -\mathcal H(\widehat m_{\theta,t}\mid m_t)\\
    &\le-\biggl(1-\frac{\theta C_0}{\rho_0}\biggr)
      \mathcal H(\widehat m_{\theta,t}\mid m_t)
      +2\theta\sqrt{\frac{\mathcal K_t}{\rho_0}
      \mathcal H(\widehat m_{\theta,t}\mid m_t)}\\
    &\le\biggl(1+\frac{\theta C_0}{\rho_0}\biggr)
      \mathcal H(\widehat m_{\theta,t}\mid m_t)
      +\frac{\theta^2}{2\rho_0}\mathcal K_t.
\end{aligned}
\end{equation}
The second inequality follows from \eqref{eq:mf-transport},
and the third from Young's inequality
\(2\theta\sqrt{\mathcal K_t\mathcal H(\widehat m_{\theta,t}\mid m_t)/\rho_0}
\le2\mathcal H(\widehat m_{\theta,t}\mid m_t)
+\theta^2\mathcal K_t/(2\rho_0)\).
Set
\(\lambda_\theta^+:=\min\{\lambda^-,a_\theta/(1+\theta C_0/\rho_0)\}>0\).
Since \(\lambda_\theta^+(1+\theta C_0/\rho_0)\le a_\theta\),
combining \eqref{eq:mf-positive-dissipation}
with \eqref{eq:mf-positive-bound} gives
\[
    \frac{\dd}{\dd t}\Lambda_{\theta,t}^+
    \ge\lambda_\theta^+\Lambda_{\theta,t}^+
    -\biggl(\theta+\frac{\lambda_\theta^+\theta^2}{2\rho_0}\biggr)
    \mathcal K_t
    \ge\lambda_\theta^+\Lambda_{\theta,t}^+-2\theta\mathcal K_t,
\]
where the second inequality uses
\(\lambda_\theta^+\le a_\theta\le\rho_0(2+\theta^{-1})\)
and \(\theta\le1/2\).
The term \(-2\theta\mathcal K_t\) is compensated by the negative profile:
set \(L_t:=\Lambda_{\theta,t}^++2\theta\Lambda_t^-\).
Adding \(2\theta\) times \eqref{eq:mf-negative-gronwall}
and using \(\lambda_\theta^+\le\lambda^-\) gives
\(\dd L_t/\dd t\ge\lambda_\theta^+L_t\).
In particular, \(L_t\) is nondecreasing, and
\begin{equation}\label{eq:mf-joint-decay}
    L_t\le e^{-\lambda_\theta^+(T-t)}L_T.
\end{equation}

\subsection{A turnpike estimate for the relative entropy}

Along the flow \(m_t'\), set \(h_t:=\mathcal H(m_t'\mid m_t)\) and
\(A_t:=\mathcal G_t^-(m_t')+\sqrt\eta\,h_t\).
Differentiating along \(m_t'\) with \eqref{eq:mf-modulated-HJ}
and completing the square give the identity below;
coercivity and the logarithmic Sobolev inequality then give the bounds:
\begin{equation}\label{eq:mf-forward}
\begin{aligned}
    \frac{\dd}{\dd t}A_t
    &=-\frac12\biggl\lVert D_m\mathcal G_t^-(m_t')
    +\sqrt\eta\,\nabla\log\frac{\dd m_t'}{\dd m_t}\biggr\rVert_{m_t'}^2
    +\frac\eta2\mathcal I(m_t'\mid m_t)
    -\mathcal E(m_t'\mid m_t)-\mathcal K_t\\
    &\le-\frac\eta2\mathcal I(m_t'\mid m_t)-\mathcal K_t
    \le-\eta\rho_0h_t-\mathcal K_t.
\end{aligned}
\end{equation}
To compare \(A_t\) with \(h_t\),
we use the definitions of the profiles:
\(\mathcal G_t^-(m_t')\ge-\Lambda_t^-\)
and \(\theta\mathcal V_t(m_t')-h_t\le\Lambda_{\theta,t}^+\).
Since \(A_t=(1+\sqrt\eta)h_t+\mathcal V_t(m_t')\), this gives
\begin{equation}\label{eq:mf-sandwich}
    \sqrt\eta\,h_t-\Lambda_t^-
    \le A_t
    \le(1+\sqrt\eta+\theta^{-1})h_t+\theta^{-1}\Lambda_{\theta,t}^+.
\end{equation}
Set
\(\gamma_\theta:=\eta\rho_0/(1+\sqrt\eta+\theta^{-1})\).
By the upper bound in \eqref{eq:mf-sandwich},
\(-\eta\rho_0h_t\le-\gamma_\theta A_t+\gamma_\theta\theta^{-1}
\Lambda_{\theta,t}^+\),
so \eqref{eq:mf-forward} and variation of constants bound \(A_t\)
by \(e^{-\gamma_\theta t}A_0\) plus
\(\theta^{-1}\int_0^t\gamma_\theta e^{-\gamma_\theta(t-s)}
\Lambda_{\theta,s}^+\dd s\).
We bound \(A_0\) by \eqref{eq:mf-sandwich} at \(t=0\)
and use \(\Lambda_{\theta,s}^+\le L_s\le L_t\) for \(s\le t\).
Since \(e^{-\gamma_\theta t}
+\int_0^t\gamma_\theta e^{-\gamma_\theta(t-s)}\dd s=1\), we obtain
\(A_t\le(1+\sqrt\eta+\theta^{-1})e^{-\gamma_\theta t}h_0+\theta^{-1}L_t\).
Finally, by the lower bound in \eqref{eq:mf-sandwich},
\(\sqrt\eta\,h_t\le A_t+\Lambda_t^-\).
Inserting \eqref{eq:mf-joint-decay} for \(L_t\)
and \eqref{eq:mf-negative-gronwall} for \(\Lambda_t^-\),
and using \(\lambda_\theta^+\le\lambda^-\), we conclude
\[
    h_t
    \le\biggl(1+\frac{1+\theta^{-1}}{\sqrt\eta}\biggr)
    e^{-\gamma_\theta t}h_0
    +\frac{\theta^{-1}\Lambda_{\theta,T}^++3\Lambda_T^-}{\sqrt\eta}\,
    e^{-\lambda_\theta^+(T-t)}.
\]
This is the mean-field form of the turnpike estimate in Theorem~\ref{thm:main}:
the initial discrepancy is damped forward in time,
while the terminal discrepancy, measured by the profiles at \(t=T\),
is damped backward in time.

\section{Notation and Verification of the Assumptions}\label{sec:notation}

We now make precise the framework and assumptions used
in Theorem~\ref{thm:main}.
After fixing the notation, we state the required properties
of the reference solution and the particle costs,
and give sufficient conditions for their validity.

\subsection{Probability Space}\label{subsec:probability-space}
Let $d\ge1$.
Throughout the paper, we fix a probability space $(\Omega,\mathcal{F},\Proba)$,
with the symbol $\E$ denoting the expectation under this probability measure,
supporting a canonical two-sided Brownian motion $W_t$, defined as follows:
\begin{itemize}
    \item[(i)] $\Omega = C_0(\mathbb{R}, \mathbb{R}^d)$,
    the space of all continuous functions
    $\omega : \mathbb{R} \to \mathbb{R}^d$ such
    that $\omega(0) = 0 \in \mathbb{R}^d$.
    We endow $\Omega$ with the compact-open topology,
    which is given by the complete metric
    \[
    d(\omega, \hat{\omega}) := \sum_{n=1}^{\infty} \frac{1}{2^n}
    \frac{\lVert \omega - \hat{\omega} \rVert_n}
    {1 + \lVert \omega - \hat{\omega} \rVert_n},
    \quad \lVert \omega - \hat{\omega} \rVert_n
    := \sup_{\lvert t\rvert \leq n} {\lVert \omega(t)
    - \hat{\omega}(t) \rVert}.
    \]
    \item[(ii)] $\mathcal{F} = \mathcal{B}(\Omega)$,
    the Borel $\sigma$-algebra on $(\Omega, d)$.
    \item[(iii)] The Wiener measure $\Proba$ on $(\Omega, \mathcal{F})$ such
    that the $d$ processes $(W^1_t), \dots, (W^d_t)$ defined by
    \[
    (W^1_t(\omega), \dots, W^d_t(\omega))^\top := \omega(t) \quad \text{for}
    \quad \omega \in \Omega
    \]
    are independent one-dimensional Brownian motions,
    i.e., for all $x \in \mathbb{R}^d$ and $t\neq 0$,
    \[
    \Proba \bigl( \bigl\{ \omega \in \Omega : \omega_1(t) \leq x_1, \dots,
    \omega_d(t) \leq x_d \bigr\} \bigr)
    = \frac{1}{(2\pi \lvert t\rvert)^{d/2}} \int_{-\infty}^{x_1} \dots
    \int_{-\infty}^{x_d} e^{-\lVert y\rVert^2/(2\lvert t\rvert)}
    \dd y_1 \dots \dd y_d.
    \]
    \item[(iv)] The sub-$\sigma$-algebra $\mathcal{F}_{s,t}$ is the completion
    of the $\sigma$-algebra generated by $\omega(u) - \omega(v)$
    for $s \leq v \leq u \leq t$.
    We write $\mathcal{F}_t$ for the smallest $\sigma$-algebra containing all
    $\mathcal{F}_{s,t}$ for $s\leq t$.
    By Blumenthal's zero-one law, $\mathcal{F}_{t,t}$ is trivial,
    whereas $\mathcal{F}_t$ contains the history up to $t$.

    \item[(v)] The family of shifts $(\theta_t)_{t\in \R}$,
    where for each $t\in \R$, $\theta_t\colon\Omega\to \Omega$ is defined by
    \[
    \theta_t(\omega)(\cdot)= \omega(t+\cdot)-\omega(t),\qquad
    \omega\in\Omega,
    \]
    is measure preserving and ergodic by~\cite{KiferErgodic}.
\end{itemize}
The martingale representation theorem in~\cite[Lemma~2.1]{CMYLongTime} applies
to this filtration and is used
to solve backward stochastic partial differential equations.

\subsection{Functional Spaces and Operators}\label{subsec:functional-spaces}

Throughout this paper, the state space, denoted by $\X$,
is either the $d$-dimensional Euclidean space $\R^d$
or the $d$-dimensional flat torus $\T^d$, where $d\geq 1$.
We denote by $\mathcal P_k(\X)$, or simply $\mathcal P_k$,
the space of Borel probability measures on $\X$ with finite $k$-th moment,
endowed with the $k$-th order Wasserstein distance $\mathbf d_k$;
see~\cite{VillaniOptimalTransport}.
Note that when $\X = \T^d$, all moments are finite
and $\mathcal P_k(\T^d)$ coincides with the space
of all Borel probability measures on $\T^d$.
We also define $\Pi(\widehat m, m)$ as the set
of all transport plans (or couplings) between two probability measures
$\widehat m, m \in \mathcal P(\X)$, i.e.,
the set of all Borel probability measures on $\X \times \X$ whose first
and second marginals are $\widehat m$ and $m$, respectively.

\subsubsection*{Local function spaces and stochastic processes}

For a generic dimension $n \geq 1$ (e.g.,
$n=d$ for the single particle state space or $n=dN$ for the product space),
when the state space is $\R^n$, we denote by $C_c^\infty(\R^n)$,
or simply by $C_c^\infty$, the space of smooth compactly supported functions,
endowed with its standard test-function topology; see~\cite{YosidaFunctional}.
For $p\in[1,\infty]$ and $m\in\N$, we set
\[
W^{m,p}_{\mathrm{loc}}(\R^n)
:=
\bigl\{
f\in L^p_{\mathrm{loc}}(\R^n):
\partial^\alpha f\in L^p_{\mathrm{loc}}(\R^n)
\text{ for every }\lvert\alpha\rvert\leq m
\bigr\}.
\]
When $p<\infty$, this is a Polish space when endowed with the quasi-norm
\[
\lVert f\rVert_{W^{m,p}_{\mathrm{loc}}}
:=
\sum_{j=1}^\infty
\bigl(\lVert f\rVert_{W^{m,p}(B_j)}\wedge2^{-j}\bigr),
\]
where $B_j$ denotes the ball of radius $j$ centered at the origin
and $\lVert\cdot\rVert_{W^{m,p}(B_j)}$ is the Sobolev norm,
see for instance~\cite{YosidaFunctional}.
When $m=0$, we simply write $L^p_{\mathrm{loc}}$.
In what follows, $X_{\mathrm{loc}}$ denotes either $L^p_{\mathrm{loc}}$
or $W^{m,p}_{\mathrm{loc}}$ over the respective domain.
When the state space is $\T^n$,
$C_c^\infty(\T^n)$ coincides with $C^\infty(\T^n)$,
and the local spaces above reduce
to the corresponding Sobolev spaces $W^{m,p}(\T^n)$.

\begin{definition}\label{def: progressively measurable function}
A function $f\colon[0,T]\times\X\times\Omega\to\R^k$ is called
$\mathbb F$-progressively measurable if, for every $t\in[0,T]$,
its restriction to $[0,t]\times\X\times\Omega$ is measurable with respect
to $\mathcal B([0,t])\otimes\mathcal B(\X)\otimes\mathcal F_t$.
\end{definition}

For $q\in[1,\infty]$, we write $u\in L^q(\Omega\times[0,T];X_{\mathrm{loc}})$
if $u$ is progressively measurable with values in $X_{\mathrm{loc}}$ and,
for every $R>0$, its restriction to $B_R$ belongs
to $L^q(\Omega\times[0,T];X(B_R))$.
More explicitly, when $q<\infty$, this means
\[
\E\int_0^T{\lVert u_t\rVert_{X(B_R)}^q}\dd t<\infty,
\qquad R>0,
\]
while, when $q=\infty$, this means
\[
\esssup_{(\omega,t)\in\Omega\times[0,T]}
{\lVert u_t(\omega)\rVert_{X(B_R)}}<\infty,
\qquad R>0.
\]
Similarly, we write $u\in L^q(\Omega;C([0,T];X_{\mathrm{loc}}))$ if,
for almost every $\omega$, the map $t\mapsto u_t(\omega)$ is continuous
from $[0,T]$ into $X_{\mathrm{loc}}$, and, for every $R>0$,
\[
\E\Bigl[ \sup_{t\in[0,T]}{\lVert u_t\rVert_{X(B_R)}^q} \Bigr]<\infty
\]
when $q<\infty$, with the essential-supremum modification when $q=\infty$.

\subsubsection*{Mollifiers, truncations, and functionals}

When working on $\R^n$, let $\rho\in C_c^\infty(\R^n)$ be nonnegative,
with $\supp\rho\subset B_1$ and $\int_{\R^n}\rho(x)\dd x=1$.
For $\varepsilon>0$, define the standard mollifier
by $\rho_\varepsilon(x):=\varepsilon^{-n}\rho(x/\varepsilon)$.
We also fix $\chi\in C_c^\infty(\R^n)$ such that $0\leq\chi\leq1$,
$\chi\equiv1$ on $B_1$, and $\chi\equiv0$ on $\R^n\setminus B_2$.
For $R>0$, set $\chi_R(x):=\chi(x/R)$.
When working on the torus $\T^n$,
the spatial truncation $\chi_R$ is not needed,
and the mollification is understood via periodic extension.
For $p\geq0$, the weights used on both $\X$ and $\X^N$ are
\[
    w_p(\xN):=\begin{cases}(1+\lvert\xN\rvert^2)^{p/2},&\X=\R^d,\\
    1,&\X=\T^d.\end{cases}
\]

Every integral against a measure is written as a duality pairing:
\[
\langle\mu,\phi\rangle=\int_{\X^N} \phi\dd\mu.
\]

For two probability measures $\nu, \mu \in \mathcal{P}(\X^N)$,
if $\nu$ is absolutely continuous with respect to $\mu$ ($\nu \ll \mu$),
we define the relative entropy $\cH(\nu\mid\mu)$
and the relative Fisher information $\cI(\nu\mid\mu)$ as
\[
\cH(\nu\mid\mu):=\biggl\langle\nu,\log\frac{\dd\nu}{\dd\mu}\biggr\rangle,
\qquad
\cI(\nu\mid\mu):=\biggl\langle\nu,
\biggl\lvert\nabla\log\frac{\dd\nu}{\dd\mu}\biggr\rvert^{\!2}\biggr\rangle.
\]
If $\nu$ is not absolutely continuous with respect to $\mu$,
we extend these definitions by setting $\cH(\nu\mid\mu) := +\infty$
and $\cI(\nu\mid\mu) := +\infty$.
We also denote the variance of a test function $\phi$ under $\nu$ by
\[
\Var_\nu(\phi):=\langle\nu,\lvert\phi\rvert^2\rangle
-\lvert\langle\nu,\phi\rangle\rvert^2.
\]

We also define the following logarithm Laplace transform
$\varLambda \colon C(\X^N) \times \mathcal{P}(\X^N) \to \R$ as
\begin{equation}\label{eq:logarithm Laplace operator}
\varLambda (u; m) := \log \langle m, \exp ( u ) \rangle,
\end{equation}
and the centered positive/negative logarithm Laplace transforms
$\varLambda^{+}, \varLambda^{-} \colon C(\X^N) \times \mathcal{P}(\X^N)
\to \R$ as
\begin{equation}\label{eq:positive centered logarithm Laplace operator}
\varLambda^{+} (u; m) := \varLambda
( u - \langle m, u \rangle; m), \qquad
\varLambda^{-} (u; m) := \varLambda ( \langle m, u \rangle - u; m).
\end{equation}

For $q\in\N$, a matrix $A\in\R^{q\times q}$, and a vector $h\in\R^q$,
we use the notation
\[
    A[h,h]
    :=
    h^\top A h
    =
    \sum_{i,j=1}^q A_{ij}h_i h_j.
\]

\subsection{Verification of the Assumptions}\label{sec:examples}

We first give sufficient conditions for Assumption~\ref{ass:reference}
on the torus and in the whole space.
We then verify Assumptions~\ref{ass:regularity_on_NC}
and~\ref{ass:energy-bound} under the flat convexity and regularity conditions
of Assumption~\ref{ass:flat-convex-regularity}.

\begin{lemma}\label{prop:reference-torus}
Let $\X=\T^d$, suppose that $F$
and $G$ satisfy Assumption~\ref{ass:flat-convex-regularity},
and let $(u,m,v)$ solve \eqref{eq:MFG} in the solution class specified
in Assumption~\ref{ass:reference}.
Suppose also that $m_0$ has a density satisfying $C_*^{-1}\leq m_0\leq C_*$
almost surely, for a deterministic $C_*\geq1$.
Then Assumption~\ref{ass:reference} holds
with $\rho_0$ and $C_0^-$ depending only on $d$, $C_*$,
and the derivative bounds of $F$ and $G$.
\end{lemma}

\begin{proof}
The uniform bounds on $\nabla u$ and $\nabla^2u$ follow from~\cite[Lemma~3.11,
Lemma~3.8]{CMYLongTime}, using the terminal derivative bounds near $T$.
These estimates apply to \eqref{eq:MFG}
because spatial differentiation removes the terms $F(m_t)$ and $G(m_T)$.
They give the finite-horizon bounds on $u$ and the uniform lower Hessian bound
in Assumption~\ref{ass:reference}.
The moment condition is automatic, since $w_2\equiv1$ on $\T^d$.

The upper and positive lower density bounds for $m_t$ when $t\geq1$ follow
from~\cite[Lemma~3.11]{CMYLongTime}.
The assumed bounds on $m_0$ and the maximum principle
for the shifted forward equation give these bounds
on the initial unit interval.
The bounded perturbation principle applied to normalized Lebesgue measure
on $\T^d$ then gives the uniform logarithmic Sobolev inequality.
The constants $\rho_0$ and $C_0^-$ have the stated dependence.
\end{proof}

\begin{lemma}\label{prop:reference-whole-space}
Let $\X=\R^d$, and suppose that the coupling functions
\(\delta_mF(m,x)\) and \(\delta_mG(m,x)\)
satisfy assumptions \textnormal{(Hfg-1)--(Hfg-5)}
of~\cite[Section~2.3]{YanLongTime}, together with condition~\textnormal{(4.48)}
of~\cite[Theorem~4.6]{YanLongTime}, uniformly in $m\in\mathcal P_2(\R^d)$.
Let $(u,m,v)$ solve \eqref{eq:MFG} on $[0,T]$ in the sense
of~\cite[Definition~5.1]{YanLongTime}, with initial measure $m_0$.
Assume that there exists a deterministic constant
$\rho_*>0$ such that, almost surely,
\begin{equation}\label{eq:whole-space-initial-LSI}
    2\rho_*\cH(\nu\mid m_0)
    \leq\cI(\nu\mid m_0),
    \qquad \nu\in\mathcal P_2(\R^d),
\end{equation}
and
\begin{equation}\label{eq:whole-space-initial-moment}
    \E\langle m_0,w_2\rangle<\infty.
\end{equation}
Then there exist deterministic constants $\rho_0>0$ and $C_0^-\geq0$,
depending only on $d$, $\cwn$, $\rho_*$,
and the constants in the assumptions \textnormal{(Hfg-1)--(Hfg-5)}
of~\cite[Section~2.3]{YanLongTime},
such that Assumption~\ref{ass:reference} holds.
\end{lemma}
\begin{proof}
See Appendix~\ref{appendix:b1}.
\end{proof}

We now verify the conditions on the particle costs
and their modified Bregman remainders
under Assumption~\ref{ass:flat-convex-regularity}.

\begin{lemma}\label{prop:flat-convex-verification}
Suppose that $F$ and $G$ satisfy Assumption~\ref{ass:flat-convex-regularity},
and set $K^N(\xN)=NK(\mu_{\xN})$ for $K\in\{F,G\}$.
For each $K$, choose $L_K>0$ such that
\[
    \sup_{m\in\mathcal P_2(\X),\,x\in\X}{\lvert D_xD_mK(m,x)\rvert}
    +\sup_{m\in\mathcal P_2(\X),\,x,y\in\X}{\lvert D_{mm}^2K(m,x,y)\rvert}
    \leq L_K.
\]
Then Assumption~\ref{ass:regularity_on_NC} holds
with $C_0^+=\max\{L_G,\sqrt{L_F}\}$.
For any reference flow,
the growth condition \eqref{eq:remainder_negative} holds with $p_K(N,T)=0$.
If the reference measures $m_t$ satisfy the
$\rho_0$-logarithmic Sobolev inequality uniformly in time and almost surely,
then the energy bounds \eqref{eq:energy-bound} hold with
\[
    \eta_0=1,\qquad \Delta_F^-=0,\qquad
    M_0=\frac{4L_F}{\rho_0},\qquad
    \Delta_F^+=4\lVert\delta_{mm}^2F\rVert_\infty.
\]
\end{lemma}

\begin{proof}
    See Appendix~\ref{appendix:b11}.
\end{proof}

\section{Preliminary Lemmas}\label{sec:preliminaries}

This section prepares the analytical tools used in Section~\ref{sec:turnpike}.
We establish the regularity and growth estimates
for the particle value function, derive the logarithm Laplace flow,
and prove the crossed entropy--Fisher inequalities
that convert its dissipation into control of the centered profiles.

\subsection{Regularity and Growth
of the $N$-Particle Value Function}\label{subsec:particle-regularity}

We first give some estimates of the value function
of the $N$-particle system for later use.
Lemma~\ref{lem:uniform-semiconcavity} provides the semiconcavity bound,
uniform in $N$ and the horizon, used in the profile estimates.
Lemma~\ref{lem.growth_speed} gives the finite-horizon growth bounds needed
to justify the calculations on the whole space.
Lemma~\ref{lem:reference-moments} gives the corresponding moment bounds
for the reference flow.

\begin{lemma}\label{lem:uniform-semiconcavity}
Suppose that \(F^N\) and \(G^N\) satisfy
Assumption~\ref{ass:regularity_on_NC}, and let \(u^N\) be the solution of
\eqref{eq:particle-HJB}. Then
\begin{equation}\label{eq:uniform-semiconcavity}
    \nabla^2 u_t^N\leq C_0^+ I_{dN},
    \qquad t\in[0,T].
\end{equation}
\end{lemma}

\begin{proof}
Fix a unit vector \(h\in\R^{dN}\) and set
\[
    z_t(\xN)
    :=
    \nabla^2u_t^N(\xN)[h,h].
\]
Differentiating the particle HJB equation twice in the direction \(h\),
as in~\cite[Lemma~3.11]{CMYLongTime}, gives
\begin{equation}\label{eq:directional-Hessian-particle}
\begin{aligned}
    \partial_tz_t
    ={}&
    -\Delta z_t
    -\sigma \sum_{i,j\in[N]}\Trace\nabla_{ij}^2 z_t
    +\nabla u_t^N\cdot\nabla z_t
    +\bigl\lvert\nabla^2u_t^N h\bigr\rvert^2
    -\nabla^2F^N[h,h].
\end{aligned}
\end{equation}
By \eqref{eq:particle-cost-semiconcavity}, \(z_T\leq C_0^+\),
and Cauchy--Schwarz gives
\[
    \lvert\nabla^2u_t^N h\rvert^2-\nabla^2F^N[h,h]\geq z_t^2-(C_0^+)^2.
\]
On \(\T^{dN}\), the constant \(C_0^+\) is an upper barrier for \(z_t\)
by the backward maximum-principle argument of~\cite[Lemma~3.11]{CMYLongTime}.
The common-noise term has a constant nonnegative diffusion matrix,
so the comparison applies for every \(\sigma\geq0\).
On \(\R^{dN}\), the same comparison follows by applying the maximum principle
with a coercive spatial penalization and
then letting the penalization parameter tend to zero,
as in~\cite[Remark~4.7]{YanLongTime}.
Since \(h\) is arbitrary, this proves \eqref{eq:uniform-semiconcavity}.
\end{proof}

\begin{lemma}\label{lem.growth_speed}
Suppose that $F^N$ and $G^N$ satisfy Assumption~\ref{ass:regularity_on_NC},
and let $u^N$ be the solution of \eqref{eq:particle-HJB}.
Then there exists a deterministic constant $C_{N,T}<\infty$, depending on $N$,
$T$, $\sigma$, and the costs, such that
\begin{equation}\label{eq:value-function-growth}
    -C_{N,T}\leq u_t^N(\xN)\leq C_{N,T}w_2(\xN),
    \qquad (t,\xN)\in[0,T]\times\X^N.
\end{equation}
Moreover,
\begin{equation}\label{eq:value-function-gradient-growth}
    \lvert\nabla u_t^N(\xN)\rvert\leq C_{N,T}w_1(\xN),
    \qquad (t,\xN)\in[0,T]\times\X^N.
\end{equation}
\end{lemma}

\begin{proof}
See Appendix~\ref{appendix:b2}.
\end{proof}

Combined with Assumption~\ref{ass:reference},
Lemma~\ref{lem.growth_speed} shows that the feedbacks of the particle system
and of the lifted reference system have at most linear growth.
Here and below, $u_t^{\oplus N}(\xN):=\sum_{i=1}^Nu_t(x_i)$
denotes the additive lift of the reference value function.

\begin{corollary}\label{cor:feedback-growth}
Suppose that Assumptions~\ref{ass:reference}
and~\ref{ass:regularity_on_NC} hold,
and let $u^N$ be the solution of \eqref{eq:particle-HJB}.
Then there exists a deterministic constant $C_{N,T}<\infty$
such that the following bounds hold,
the second one almost surely for every $(t,\xN)\in[0,T]\times\X^N$:
\begin{equation}\label{eq:feedback-growth}
\begin{gathered}
    \esssup_{\omega}\sup_{t\in[0,T]}
    \bigl(\lvert\nabla u_t^{\oplus N}(0)\rvert+\lVert\nabla^2u_t^{\oplus
    N}\rVert_{L^\infty(\X^N)}\bigr)<\infty,\\
    \lvert\nabla u_t^{\oplus N}(\xN)\rvert+\lvert\nabla u_t^N(\xN)\rvert
    \leq C_{N,T}w_1(\xN).
\end{gathered}
\end{equation}
\end{corollary}

\begin{proof}
On each fixed finite horizon,
Assumption~\ref{ass:reference} bounds $\lvert\nabla u_t(0)\rvert$
and the positive part
of $\nabla^2u_t$ in essential supremum,
while $C_0^-$ controls the negative part of the Hessian.
The Hessian of $u_t^{\oplus N}$ is block diagonal
with blocks $\nabla^2u_t(x_i)$,
and $\lvert\nabla u_t^{\oplus N}(0)\rvert=\sqrt N\lvert\nabla u_t(0)\rvert$.
This gives the first bound.
Applying the mean-value theorem to the lifted reference gradient
and Lemma~\ref{lem.growth_speed} to the particle gradient
gives the second bound.
On the torus, the mean-value estimate is along a shortest segment
from the origin in the periodic lift.
\end{proof}

The moment condition in Assumption~\ref{ass:reference} concerns
only the initial measure.
The following lemma propagates it along the reference flow
and shows that the logarithmic Sobolev inequality turns second moments
into exponential moments.

\begin{lemma}\label{lem:reference-moments}
Suppose that Assumption~\ref{ass:reference} holds. Then
\begin{equation}\label{eq:reference-second-moment}
    \E\Bigl[\sup_{t\in[0,T]}{\langle m_t,w_2\rangle}\Bigr]<\infty.
\end{equation}
Moreover, let $n\geq1$, and let $\nu\in\mathcal P_2(\X^n)$ satisfy
$2\rho_0\cH(\mu\mid\nu)\leq\cI(\mu\mid\nu)$
for every $\mu\in\mathcal P_2(\X^n)$.
Then, for every $0<q<\rho_0/2$,
\begin{equation}\label{eq:LSI-exponential-moment}
    \log\langle\nu,e^{qw_2}\rangle
    \leq\frac{q\rho_0}{\rho_0-2q}\langle\nu,w_2\rangle.
\end{equation}
\end{lemma}

\begin{proof}
On the torus, $w_2\equiv1$, and both assertions are trivial.
Let $\X=\R^d$.
By Assumption~\ref{ass:reference}, the gradient of $u_t$ at the origin
and the Hessian of $u_t$ are bounded on the fixed horizon,
so there is a deterministic $L_T$ such that,
almost surely, $\lvert\nabla u_t(x)\rvert\leq L_T(1+\lvert x\rvert)$
for every $(t,x)\in[0,T]\times\R^d$.
Set $\Xi_t:=\sqrt{2\sigma}(W_t-W_0)$ and
$\langle\tilde m_t,\varphi\rangle:=\langle m_t,\varphi(\cdot-\Xi_t)\rangle$.
The It\^o--Wentzell formula for distribution-valued
processes~\cite[Theorem~1.1]{KrylovItoWentzell} gives, almost surely,
\[
    \partial_t\tilde m_t
    =\Delta\tilde m_t+\nabla\cdot\bigl(\tilde m_t b_t\bigr),
    \qquad b_t(x):=\nabla u_t(x+\Xi_t),
\]
in the distributional sense, with $\tilde m_0=m_0$.
Since $\lvert b_t(x)\rvert\leq L_T(1+\lvert x\rvert+\lvert\Xi_t\rvert)$, we have
\[
    \Delta w_2-b_t\cdot\nabla w_2\leq C_T\bigl(w_2+\lvert\Xi_t\rvert^2\bigr).
\]
We test the equation against bounded, increasing, concave truncations
of $w_2$, apply Gronwall's inequality,
and then let the truncation level tend to infinity.
This gives
\[
    \sup_{t\in[0,T]}{\langle\tilde m_t,w_2\rangle}
    \leq C_T\Bigl(\langle m_0,w_2\rangle
    +\sup_{t\in[0,T]}{\lvert\Xi_t\rvert^2}\Bigr).
\]
Since $\langle m_t,w_2\rangle=\langle\tilde m_t,w_2(\cdot+\Xi_t)\rangle
\leq2\langle\tilde m_t,w_2\rangle+2\lvert\Xi_t\rvert^2$,
taking expectations and using Doob's inequality
$\E\sup_{t\in[0,T]}{\lvert\Xi_t\rvert^2}\leq8\sigma dT$
proves \eqref{eq:reference-second-moment}.

For \eqref{eq:LSI-exponential-moment}, let $\mu\in\mathcal P(\X^n)$
be compactly supported with $\cH(\mu\mid\nu)<\infty$,
and let $\pi$ be an optimal coupling for $\mathbf d_2(\mu,\nu)$,
with first marginal $\mu$.
Since $w_2(x)-w_2(y)=2y\cdot(x-y)+\lvert x-y\rvert^2$,
the Cauchy--Schwarz inequality gives
\[
    \langle\mu-\nu,w_2\rangle
    \leq2\langle\nu,w_2\rangle^{1/2}\mathbf d_2(\mu,\nu)
    +\mathbf d_2(\mu,\nu)^2.
\]
By the Otto--Villani theorem~\cite{OttoVillani},
$\mathbf d_2(\mu,\nu)^2\leq2\cH(\mu\mid\nu)/\rho_0$.
Hence
\[
    q\langle\mu,w_2\rangle-\cH(\mu\mid\nu)
    \leq q\langle\nu,w_2\rangle
    +2q\langle\nu,w_2\rangle^{1/2}\mathbf d_2(\mu,\nu)
    -\frac{\rho_0-2q}{2}\mathbf d_2(\mu,\nu)^2
    \leq\frac{q\rho_0}{\rho_0-2q}\langle\nu,w_2\rangle.
\]
The Gibbs variational formula for the function $qw_2$,
which is bounded from below,
expresses $\log\langle\nu,e^{qw_2}\rangle$ as the supremum
of the left-hand side over such $\mu$:
the normalized restrictions of $e^{qw_2}\nu$ to increasing balls
approximate the exponential integral by monotone convergence.
This proves \eqref{eq:LSI-exponential-moment}.
\end{proof}

\subsection{Flows of the Logarithm Laplace
Transform}\label{subsec:log-laplace-flow}

We next study $\varLambda(z_t; \nu_t)$,
defined in \eqref{eq:logarithm Laplace operator},
along a general forward--backward system with common noise.
The resulting flow formula will be applied to the positive
and negative profiles of $U^N$ in Section~\ref{sec:turnpike}.
We consider a probability flow \(\nu\) solving,
in the weak sense of~\cite[Definition~3.1]{YanLongTime},
\begin{equation}\label{eq:forward_equation}
\begin{aligned}
\dd\nu_t
&=
\biggl[
    \Delta \nu_t+\nabla \cdot (\nu_tV_t)
    +\frac12\sum_{i=1}^{d}(S_t^i\cdot\nabla)^2\nu_t
\biggr]\dd t
-\sum_{i=1}^{d}S_t^i\cdot\nabla \nu_t\dd W_t^i,
\end{aligned}
\end{equation}
where \(V_t\colon\X^N\to\R^{Nd}\) is a progressively measurable drift
and \(S_t^1\), \(\dots\), \(S_t^d\) are progressively measurable
processes satisfying
\begin{equation}\label{es:S_and_V}
\esssup \, \sup_{t \in [0,T]}
\bigl( \lvert V_t(0)\rvert + \lVert\nabla V_t\rVert_{L^\infty} \bigr)
< + \infty, \qquad
S^i \in L^\infty(\Omega \times [0,T]; \R^{dN}).
\end{equation}
We also consider a pair \((z, \zeta)\) solving,
in the weak sense of~\cite[Definition~3.5]{YanLongTime},
\begin{equation}\label{eq:backward_equation}
\begin{aligned}
\dd z_t
&=
\biggl[
    -\Delta z_t+V_t\cdot\nabla z_t+A_t
    -\frac12\sum_{i=1}^{d}(S_t^i\cdot\nabla)^2z_t
    -\sum_{i=1}^{d}S_t^i\cdot\nabla\zeta_t^i
\biggr]\dd t
+\sum_{i=1}^{d}\zeta_t^i\dd W_t^i ,\qquad z_T = g,
\end{aligned}
\end{equation}
where \(A_t\) is a progressively measurable source term satisfying
\begin{equation}\label{es:A}
A \in L^1 (\Omega \times [0,T]; L^1_{\mathrm{loc}}(\X^N)).
\end{equation}

At a formal level, if \(\nu\), \(z\), and \(\zeta\) were sufficiently
smooth and integrable, Itô's formula and stochastic integration by
parts would give
\[
\begin{aligned}
\dd\varLambda(z_t; \nu_t)
={}&
\bigl\langle
    \widehat \nu_t,
    A_t+\lvert\nabla z_t\rvert^2
\bigr\rangle \dd t +
\frac12
\Var_{\widehat \nu_t}(\zeta_t+S_t\cdot\nabla z_t)
\dd t
+
\bigl\langle\widehat \nu_t,\zeta_t+S_t\cdot\nabla z_t\bigr\rangle\cdot \dd W_t,
\end{aligned}
\]
where
\[
    \widehat \nu_t(\dd x):=
    \frac{e^{z_t(x)}}{\langle \nu_t,e^{z_t}\rangle}\,\nu_t(\dd x).
\]
In the absence of a sufficiently smooth solution of the
equation \eqref{eq: HJB of MFC}, however,
the martingale integrand \(\zeta\) does not possess
enough spatial regularity to justify this computation directly. In
particular, the terms involving \(\zeta\) need not be well defined under
the tilted measure. Lemma~\ref{lem:log-laplace-flow} therefore
provides a weak formulation of this identity: the flow of the
logarithmic Laplace transform is decomposed into the explicit drift
term involving \(A+\lvert\nabla z\rvert^2\),
a predictable nondecreasing process,
and a martingale, without requiring an explicit identification of the
last two terms.

\begin{lemma}
\label{lem:log-laplace-flow}
Let \(S=(S^1,\dots,S^d)\colon[0,T]\times\Omega\to(\R^{dN})^d\)
and \(V\colon[0,T]\times\X^N\times\Omega\to\R^{dN}\) be progressively measurable
and satisfy condition \eqref{es:S_and_V}.
Let \(A\colon[0,T]\times\X^N\times\Omega\to\R\) be progressively measurable
and satisfy condition \eqref{es:A}.
Assume that the probability flow \(\nu\) is a weak solution
of \eqref{eq:forward_equation} in the sense
of~\cite[Definition~3.1]{YanLongTime},
and that \((z,\zeta)\), with \(\zeta=(\zeta^1,\dots,\zeta^d)\),
is a weak solution of \eqref{eq:backward_equation} in the sense
of~\cite[Definition~3.5]{YanLongTime}.
Assume moreover that the following conditions hold.

\begin{enumerate}
\item Almost surely,
\[
    z\in C\bigl([0,T];C^1_{\mathrm{loc}}(\X^N)\bigr),\quad
    V\in C\bigl([0,T]\times\X^N;\R^{dN}\bigr),\quad
    A\in C\bigl([0,T]\times\X^N\bigr),\quad
    \zeta\in L^2\bigl(0,T;L^2_{\mathrm{loc}}(\X^N;\R^d)\bigr).
\]

\item There exist deterministic constants \(p\geq1\), \(\alpha\geq0\),
and \(C<\infty\) such that
\[
    \esssup_{\omega\in\Omega}
    \sup_{(t,x)\in[0,T]\times\X^N}
    \biggl(
        \bigl[(z_t(x))_+-\alpha w_p(x)\bigr]_+
        +\frac{\lvert V_t(x)\rvert^2+\lvert A_t(x)\rvert
            +\lvert\nabla z_t(x)\rvert^2}{w_p(x)}
    \biggr)
    \leq C,
\]
and, for some \(q>\alpha\), almost surely,
\[
    \sup_{t\in[0,T]}{\bigl\langle\nu_t,e^{qw_p}\bigr\rangle}<\infty.
\]

\item Setting
\(\widehat \nu_t(\dd x)
:=e^{z_t(x)}\nu_t(\dd x)/\langle \nu_t,e^{z_t}\rangle\),
we have
\begin{equation}\label{eq:log-laplace-integrability}
    \E\Bigl[\sup_{t\in[0,T]}
    {\bigl\lvert\log\bigl\langle\nu_t,e^{z_t}\bigr\rangle\bigr\rvert}
    \Bigr]<\infty,
\end{equation}
and
\begin{equation}\label{eq:tilted-moment-log-laplace}
    \E\biggl[\int_0^T{\bigl\langle\widehat
    \nu_t,w_p\bigr\rangle}\dd t\biggr]<\infty.
\end{equation}
\end{enumerate}

Then the logarithmic Laplace profile
\(\varLambda(z_t; \nu_t)=\log\langle \nu_t,e^{z_t}\rangle\)
admits the following decomposition:
there exist a continuous uniformly integrable martingale \(M\)
and a continuous predictable nondecreasing process \(K\),
both starting from zero, with \(\E[K_T]<\infty\), such that, almost surely,
for every \(t\in[0,T]\),
\begin{equation}\label{eq:log-laplace-flow}
    \varLambda(z_t; \nu_t)
    =
    \varLambda(z_0; \nu_0 )
    +\int_0^t
        {\bigl\langle\widehat \nu_s,
        A_s+\lvert\nabla z_s\rvert^2\bigr\rangle} \dd s
    +K_t+M_t.
\end{equation}
\end{lemma}

\begin{proof}
    See Appendix~\ref{appendix:b21}.
\end{proof}

Recall that \(u_t^{\oplus N}(\xN)=\sum_{i=1}^N u_t(x_i)\),
and let \(v_t^{\langle N\rangle}(\xN)\) denote the column vector obtained
by stacking \(v_t(x_1),\dots,v_t(x_N)\).
Define \(U^N\) and \(V^N\) by
\begin{equation}\label{eq:WZ-definition}
    U_t^N:=u_t^N-u_t^{\oplus N},\qquad V_t^N:=-v_t^{\langle N\rangle}.
\end{equation}
Subtracting the lifted reference equation in \eqref{eq:MFG}
from \eqref{eq:particle-HJB}, we obtain
\begin{equation}\label{eq:W-equation}
\left\{
\begin{aligned}
\dd U_t^N(\xN)
={}&\Biggl(
-\Delta U_t^N(\xN)
-\sigma\sum_{i,j\in[N]}\Trace\nabla_{ij}^2U_t^N(\xN)
+ \nabla u_t^{\oplus N} \cdot \nabla U_t^N(\xN)
+ \frac{1}{2} \lvert\nabla U_t^N\rvert^2\\
&\hspace{22mm}
-B_F^N(\xN,m_t)+c_t^F
-2\cwn \nabla\cdot V_t^N(\xN)
\Biggr)\dd t
+\sqrt{2\sigma}\,(V_t^N(\xN))^\top\cdot\mathbf 1_d^N\cdot\dd W_t,\\
U_T^N(\xN)={}&B_G^N(\xN,m_T)-c^G.
\end{aligned}
\right.
\end{equation}
Here \(c_t^F:=N\langle m_t,\delta_mF(m_t,\cdot)\rangle\)
and \(c^G:=N\langle m_T,\delta_mG(m_T,\cdot)\rangle\)
do not depend on \(\xN\),
and they vanish when \(\delta_mF\) and \(\delta_mG\)
are normalized to have zero \(m\)-mean.
In general, set
\[
    a_t:=\E\biggl[c^G+\int_t^Tc_s^F\dd s\biggm|\mathcal F_t\biggr],
\]
which is well defined since \(c^F\) and \(c^G\) are integrable
by \eqref{eq:flat-derivative-growth} and Lemma~\ref{lem:reference-moments}.
By martingale representation,
\(U^N+a\) solves \eqref{eq:W-equation}
with \(c^F\) and \(c^G\) replaced by zero,
after \(V^N\) is changed by a vector independent of \(\xN\).
This change leaves \(\nabla U^N\), \(\nabla\cdot V^N\),
the centered profiles \(\varLambda^\pm(\cdot\,;m_t^{\otimes N})\) of \(U^N\),
and every pairing of \(U^N\) with a difference of probability measures
unchanged.
Since only these quantities enter the results below,
we replace \(U^N\) by \(U^N+a\) without changing the notation,
and assume \(c^F=c^G=0\) from now on.

The following lemma provides the regularity needed
to justify the evolution equations for the negative
and positive centered log-Laplace profiles of \(U^N\).

\begin{lemma}\label{lem:particle-profile-flow-justification}
Suppose that Assumptions~\ref{ass:reference}
and~\ref{ass:regularity_on_NC} hold and
that the growth condition \eqref{eq:remainder_negative}
of Assumption~\ref{ass:energy-bound} is satisfied.
Let \(U^N,V^N\) be defined by \eqref{eq:WZ-definition}.
Fix \(N\geq1\), set \(\nu_t:=m_t^{\otimes N}\),
and let either \(\vartheta=-1\), or \(\vartheta>0\) satisfy
\[
    \vartheta(C_0^-+C_0^+)<\rho_0.
\]
Then the following assertions hold.
\begin{enumerate}[label=(\roman*),leftmargin=*]
\item Almost surely, for every \(t\in[0,T]\), the probability measure
\[
    \widehat\nu_t^\vartheta(\dd\xN)
    :=
    \frac{e^{\vartheta U_t^N(\xN)}}{\langle\nu_t,e^{\vartheta U_t^N}\rangle}
    \nu_t(\dd\xN)
\]
is well defined and belongs to \(\mathcal P_2(\X^N)\).
When \(\vartheta=-1\), we denote this measure by \(\widehat\nu_t^-\).
Moreover,
\begin{equation}\label{eq:particle-profile-finite-horizon-integrability}
    \E\Bigl[\sup_{t\in[0,T]}
    \bigl(
        \bigl\lvert\log\langle\nu_t,e^{\vartheta U_t^N}\rangle\bigr\rvert
        +\bigl\lvert\langle\nu_t,U_t^N\rangle\bigr\rvert
        +\langle\widehat\nu_t^\vartheta,w_2\rangle
    \bigr)\Bigr]<\infty.
\end{equation}
Both relative entropies and both relative Fisher informations between \(\nu_t\)
and \(\widehat\nu_t^\vartheta\) are finite almost surely.

\item Set
\[
    z_t:=\vartheta U_t^N,\qquad
    \zeta_t^i:=\vartheta\sqrt{2\sigma}
    \bigl[(V_t^N)^\top\mathbf1_d^N\bigr]_i,
    \qquad i=1,\dots,d.
\]
Then \(\nu\) and \((z,\zeta)\) satisfy all the hypotheses
of Lemma~\ref{lem:log-laplace-flow}, with
\[
\begin{aligned}
    V_t&=\nabla u_t^{\oplus N},
    & S^i&=\sqrt{2\sigma}(e_i,\dots,e_i),\\
    A_t&=\vartheta\biggl(\frac12\lvert\nabla U_t^N\rvert^2
        -B_F^N(\cdot,m_t)\biggr),
    & z_T&=\vartheta B_G^N(\cdot,m_T).
\end{aligned}
\]

\item There exists a continuous uniformly integrable martingale \(M\),
starting from zero, such that, almost surely, for every \(t\in[0,T]\),
\begin{equation}\label{eq:particle-profile-mean-pairing}
    \langle\nu_t,U_t^N\rangle
    =
    \langle\nu_0,U_0^N\rangle
    +\int_0^t
        {\biggl\langle\nu_s,\frac12\lvert\nabla
        U_s^N\rvert^2-B_F^N(\cdot,m_s)\biggr\rangle}\dd s
    +M_t.
\end{equation}

\item There exist \(p\in[0,2)\) and a deterministic constant
\(C_{N,T}<\infty\) such that, almost surely,
for every \(t\in[0,T]\),
\begin{equation}\label{eq:particle-profile-common-growth}
    -C_{N,T}w_p\leq U_t^N\leq C_{N,T}w_2,\qquad
    \lvert\nabla U_t^N\rvert^2\leq C_{N,T}w_2.
\end{equation}
Moreover, for every \(0<q<\rho_0/2\),
\begin{equation}\label{eq:particle-profile-reference-moments}
\begin{aligned}
    \E\Bigl[\sup_{t\in[0,T]}\log\langle\nu_t,e^{qw_2}\rangle\Bigr]
    &\leq\frac{q\rho_0}{\rho_0-2q}
        \E\Bigl[\sup_{t\in[0,T]}{\langle\nu_t,w_2\rangle}\Bigr]<\infty,\\
    \E\Bigl[\sup_{t\in[0,T]}{\langle\nu_t,w_2\rangle}\Bigr]
    &\leq N\E\Bigl[\sup_{t\in[0,T]}{\langle m_t,w_2\rangle}\Bigr]<\infty.
\end{aligned}
\end{equation}
\end{enumerate}
\end{lemma}

\begin{proof}
    See Appendix~\ref{appendix:b22}.
\end{proof}

\begin{remark}
\label{rem:entropy-fisher-log-laplace-flow}
By the definition of \(\widehat \nu_t\), if \(\langle \nu_t,z_t\rangle=0\)
for every \(t\in[0,T]\), then
\[
    \varLambda(z_t; \nu_t)=\cH(\nu_t\mid\widehat \nu_t).
\]
Moreover,
\[
    \cI(\widehat \nu_t\mid \nu_t)
    =
    \bigl\langle\widehat \nu_t,\lvert\nabla z_t\rvert^2\bigr\rangle.
\]
Consequently, under this normalization and at the formal level,
\eqref{eq:log-laplace-flow} takes the form
\[
\begin{aligned}
\dd\cH(\nu_t\mid\widehat \nu_t)
&=
\biggl(
    \bigl\langle\widehat \nu_t,A_t\bigr\rangle
    +\cI(\widehat \nu_t\mid \nu_t)
    +\frac12\Var_{\widehat \nu_t}
        \bigl(\zeta_t+S_t\cdot\nabla z_t\bigr)
\biggr)\dd t
+
\bigl\langle
    \widehat \nu_t,
    \zeta_t+S_t\cdot\nabla z_t
\bigr\rangle\cdot \dd W_t.
\end{aligned}
\]
\end{remark}

However, in our setting, a logarithmic Sobolev inequality is available only
for \(\nu_t\), and not for \(\widehat \nu_t\).
Such an inequality controls \(\cH(\widehat \nu_t\mid \nu_t)\)
by \(\cI(\widehat \nu_t\mid \nu_t)\),
whereas the representation above involves the reverse entropy
\(\cH(\nu_t\mid\widehat \nu_t)\).
It therefore does not directly yield the desired dissipation estimate.
To bridge this mismatch, we need crossed entropy--Fisher inequalities relating
\(\cH(\nu_t\mid\widehat \nu_t)\)
to \(\cI(\widehat \nu_t\mid \nu_t)\) and vice versa.

\subsection{Crossed Entropy--Fisher Inequalities}\label{subsec:entropy-fisher}

\begin{lemma}
\label{lem:symmetrized-HWI-type-estimate}
Let \(\nu\in\mathcal P_2(\X^N)\), and let
\(z\in C(\X^N)\) be \(C_0\)-semiconvex, in the sense that
\begin{equation}\label{eq:u-semiconvexity}
    \nabla^2z\geq-C_0 \cdot I_{dN}
\end{equation}
in the distributional sense.
Assume that $z$ is differentiable $\nu$-almost everywhere,
\[
    \bigl\langle \nu,e^z\bigr\rangle=1,
    \qquad
    \widehat \nu(\dd x):=e^{z(x)} \nu(\dd x)\in\mathcal P_2(\X^N),
\]
and that the entropies and Fisher information below are finite. Then
\begin{equation}\label{eq:symmetric-symmetrized-HWI-type-estimate}
\begin{aligned}
    \cH(\widehat \nu\mid \nu)
    +\cH(\nu\mid\widehat \nu)
    \leq{}&
    \sqrt{\cI(\widehat \nu\mid \nu)}\,
    \mathbf d_2(\widehat \nu, \nu)
    +\frac{C_0}{2}\mathbf d_2(\widehat \nu, \nu)^2.
\end{aligned}
\end{equation}
If, in addition, \(\nu\) satisfies the $\rho_0$-logarithmic Sobolev inequality,
then
\begin{equation}\label{eq:reverse-entropy-Fisher}
    \cH(\nu\mid\widehat \nu)
    \leq
    \biggl(\frac1{\rho_0}
    +\frac{C_0}{2\rho_0^2}\biggr)\,\cI(\widehat \nu\mid \nu).
\end{equation}
\end{lemma}

\begin{proof}
By the definition of relative entropy, we have
\begin{align}
    \cH(\widehat \nu\mid \nu)
    +\cH(\nu\mid\widehat \nu)
    &=
    \langle\widehat \nu,z\rangle-\langle \nu,z\rangle.
    \label{eq:symmetric-entropy-identity}
\end{align}

Let \(\pi\in\Pi(\widehat \nu,\nu)\) be an optimal coupling for
\(\mathbf d_2(\widehat \nu,\nu)\). The \(C_0\)-semiconvexity of \(z\) gives
\begin{equation}\label{eq:semiconvex-first-order}
    z(x)-z(y)
    \leq
    \nabla z(x)\cdot(x-y)
    +\frac{C_0}{2}\lvert x-y\rvert^2.
\end{equation}
On the torus, \(x-y\) in this formula denotes the negative
of the initial velocity of a minimizing geodesic from \(x\)
to \(y\) parametrized on \([0,1]\).
Integrating \eqref{eq:semiconvex-first-order} with respect to \(\pi\)
and using \eqref{eq:symmetric-entropy-identity}, we obtain
\begin{align*}
    \cH(\widehat \nu\mid \nu)+\cH(\nu\mid\widehat \nu)
    &\leq
    \int_{\X^N\times\X^N}
        \nabla z(x)\cdot(x-y)\,\pi(\dd x,\dd y)
      +\frac{C_0}{2}\mathbf d_2(\widehat \nu,\nu)^2  \\
    &\leq
    \biggl(
        \int_{\X^N}{\lvert\nabla z\rvert^2}\dd\widehat \nu
    \biggr)^{\!1/2}
    \mathbf d_2(\widehat \nu,\nu)
    +\frac{C_0}{2}\mathbf d_2(\widehat \nu,\nu)^2\\
    &= \sqrt{ \cI(\widehat \nu\mid \nu) }\, \mathbf d_2(\widehat \nu,\nu)
    +\frac{C_0}{2}\mathbf d_2(\widehat \nu,\nu)^2,
\end{align*}
which proves \eqref{eq:symmetric-symmetrized-HWI-type-estimate}.
Assume now that \(\nu\) satisfies $\rho_0$-logarithmic Sobolev inequality.
By the Otto--Villani theorem~\cite{OttoVillani},
the $\rho_0$-logarithmic Sobolev inequality
of $\nu$ implies Talagrand's transport inequality
\[
    \mathbf d_2(\mu,\nu)^2
    \leq
    \frac{2}{\rho_0}\cH(\mu \mid \nu),
    \qquad \mu\in \mathcal{P}_2(\X^N).
\]
Applying this inequality with \(\mu=\widehat \nu\), we obtain
\begin{equation}\label{eq:W2-by-Fisher}
    \mathbf d_2(\widehat \nu, \nu )^2
    \leq
    \frac{2}{\rho_0}\cH(\widehat \nu \mid \nu)
    \leq
    \frac{1}{\rho_0^2}\cI(\widehat \nu \mid \nu).
\end{equation}
Substituting \eqref{eq:W2-by-Fisher} into
\eqref{eq:symmetric-symmetrized-HWI-type-estimate}, we find
\[
\begin{aligned}
     \cH(\nu \mid \widehat \nu) \le \cH(\widehat \nu \mid \nu)
     +\cH(\nu \mid \widehat \nu)
    &\leq
    \frac1{\rho_0}\cI(\widehat \nu\mid \nu)
    +\frac{C_0}{2\rho_0^2}\cI(\widehat \nu \mid \nu) = \biggl(\frac1{\rho_0}
    +\frac{C_0}{2\rho_0^2}\biggr) \cI(\widehat \nu \mid \nu).
\end{aligned}
\]
\end{proof}

\begin{lemma}\label{lem:semiconcave-log-laplace}
Let $\nu\in\mathcal P_2(\X^N)$ satisfy the
$\rho_0$-logarithmic Sobolev inequality,
and let $z\in C(\X^N)$ be $C_0$-semiconcave, with $C_0\geq0$.
Assume that $z$ is differentiable $\nu$-almost everywhere and that
\[
    \langle\nu,\lvert\nabla z\rvert^2\rangle<\infty.
\]
Then, for every $\vartheta>0$ such that $\vartheta C_0<\rho_0$,
we have $0<\langle\nu,e^{\vartheta z}\rangle<\infty$,
and the tilted probability measure
\[
    \widehat\nu^\vartheta(\dd x):=
    \frac{e^{\vartheta z(x)}}{\langle\nu,e^{\vartheta z}\rangle}\nu(\dd x)
\]
belongs to $\mathcal P_2(\X^N)$ and satisfies
\begin{equation}\label{eq:semiconcave-positive-profile-bound}
    \cH(\widehat\nu^\vartheta\mid\nu)
    \leq\frac{2\rho_0}{(\rho_0-\vartheta C_0)^2}
    \cI(\nu\mid\widehat\nu^\vartheta).
\end{equation}
In particular, we have
\begin{equation}\label{eq:semiconcave-tilted-moment}
    \langle\widehat\nu^\vartheta,w_2\rangle
    \leq2\langle\nu,w_2\rangle
    +\frac{8}{(\rho_0-\vartheta C_0)^2}
    \cI(\nu\mid\widehat\nu^\vartheta).
\end{equation}
Moreover, $z\in L^1(\nu)$ and
\begin{equation}\label{eq:semiconcave-variational-bound}
    0\leq\varLambda^+(\vartheta z; \nu)
    \leq\frac{\vartheta^2}{2(\rho_0-\vartheta C_0)}
    \langle\nu,\lvert\nabla z\rvert^2\rangle.
\end{equation}
\end{lemma}

\begin{proof}
We give the proof for $\X=\R^d$.
On the torus, exponential integrability follows from compactness,
and the transport estimates below hold along minimizing geodesics.

\textbf{Step~1.}
The Gaussian concentration implied by the logarithmic Sobolev inequality gives
\[
    \biggl\langle\nu,\exp\biggl(\frac{\rho_0+\vartheta
    C_0}{4}\lvert x\rvert^2\biggr)\biggr\rangle<\infty,
\]
since $(\rho_0+\vartheta C_0)/4<\rho_0/2$.
On the other hand, semiconcavity gives
\[
    \limsup_{\lvert x\rvert\to\infty}\frac{\vartheta z(x)}{\lvert x\rvert^2}
    \leq\frac{\vartheta C_0}{2}
    <\frac{\rho_0+\vartheta C_0}{4}.
\]
Consequently,
\[
    0<\langle\nu,e^{\vartheta z}\rangle<\infty,
    \qquad
    \langle\nu,\lvert x\rvert^2e^{\vartheta z}\rangle<\infty,
\]
so $\widehat\nu^\vartheta\in\mathcal P_2(\R^{dN})$.
The positive part of $z$ is integrable by the exponential-moment bound.
Moreover, semiconcavity gives, $\nu$-almost everywhere,
\[
    z(x)\geq z(0)+\nabla z(x)\cdot x-\frac{C_0}{2}\lvert x\rvert^2.
\]
Since $\nu\in\mathcal P_2$
and $\langle\nu,\lvert\nabla z\rvert^2\rangle<\infty$,
the right-hand side belongs to $L^1(\nu)$ by the Cauchy--Schwarz inequality.
Thus the negative part of $z$ is also integrable, and $z\in L^1(\nu)$.

\textbf{Step~2.}
Choose $\vartheta'>\vartheta$ such that $\vartheta'C_0<\rho_0$.
The same argument gives $\langle\nu,e^{\vartheta'z}\rangle<\infty$.
Since $\lvert r\rvert e^{\vartheta r}
\leq C_{\vartheta,\vartheta'}(1+e^{\vartheta'r})$,
it follows that $z\in L^1(\widehat\nu^\vartheta)$.
Together with $z\in L^1(\nu)$,
this shows that both relative entropies are finite.
Since $\widehat\nu^\vartheta\in\mathcal P_2$, Talagrand's inequality gives
\[
    \mathbf d_2(\widehat\nu^\vartheta,\nu)^2
    \leq\frac{2}{\rho_0}\cH(\widehat\nu^\vartheta\mid\nu)<\infty.
\]
We now apply \eqref{eq:symmetric-symmetrized-HWI-type-estimate},
exchanging the roles of the two measures.
This is possible because
\[
    \log\frac{\dd\nu}{\dd\widehat\nu^\vartheta}
    =-\vartheta z+\log\langle\nu,e^{\vartheta z}\rangle
\]
is $\vartheta C_0$-semiconvex and
\[
    \cI(\nu\mid\widehat\nu^\vartheta)
    =\vartheta^2\langle\nu,\lvert\nabla z\rvert^2\rangle<\infty.
\]
Estimate \eqref{eq:symmetric-symmetrized-HWI-type-estimate}
gives the first inequality below,
and Talagrand's inequality gives the second:
\[
\begin{aligned}
    \cH(\widehat\nu^\vartheta\mid\nu)+\cH(\nu\mid\widehat\nu^\vartheta)
    &\leq\sqrt{\cI(\nu\mid\widehat\nu^\vartheta)}\,
    \mathbf d_2(\widehat\nu^\vartheta,\nu)
    +\frac{\vartheta C_0}{2}\mathbf d_2(\widehat\nu^\vartheta,\nu)^2\\
    &\leq\sqrt{\frac{2}{\rho_0}\cI(\nu\mid\widehat\nu^\vartheta)
    \cH(\widehat\nu^\vartheta\mid\nu)}
    +\frac{\vartheta C_0}{\rho_0}\cH(\widehat\nu^\vartheta\mid\nu).
\end{aligned}
\]
Discarding the nonnegative term $\cH(\nu\mid\widehat\nu^\vartheta)$
and rearranging proves \eqref{eq:semiconcave-positive-profile-bound}.
Finally, the triangle inequality and an optimal coupling give
\[
    \langle\widehat\nu^\vartheta,w_2\rangle
    \leq2\langle\nu,w_2\rangle+2\mathbf d_2(\widehat\nu^\vartheta,\nu)^2
    \leq2\langle\nu,w_2\rangle+\frac4{\rho_0}\cH(\widehat\nu^\vartheta\mid\nu).
\]
Combining this with \eqref{eq:semiconcave-positive-profile-bound} proves
\eqref{eq:semiconcave-tilted-moment}.

\textbf{Step~3.}
The lower bound in \eqref{eq:semiconcave-variational-bound}
is Jensen's inequality.
For the upper bound, let $\mu\in\mathcal P(\X^N)$ be compactly supported
with $\cH(\mu\mid\nu)<\infty$,
and let $\pi$ be an optimal coupling for $\mathbf d_2(\mu,\nu)$,
with first marginal $\mu$.
Semiconcavity gives, for $\nu$-almost every $y$ and every $x$,
\[
    z(x)-z(y)\leq\nabla z(y)\cdot(x-y)+\frac{C_0}{2}\lvert x-y\rvert^2.
\]
We integrate this inequality against $\pi$,
apply the Cauchy--Schwarz inequality,
and use Talagrand's inequality
$\mathbf d_2(\mu,\nu)^2\leq2\cH(\mu\mid\nu)/\rho_0$.
This gives
\[
\begin{aligned}
    \vartheta\langle\mu-\nu,z\rangle-\cH(\mu\mid\nu)
    &\leq\vartheta\langle\nu,\lvert\nabla z\rvert^2\rangle^{1/2}\,
        \mathbf d_2(\mu,\nu)
    -\frac{\rho_0-\vartheta C_0}{2}\mathbf d_2(\mu,\nu)^2\\
    &\leq\frac{\vartheta^2}{2(\rho_0-\vartheta C_0)}
        \langle\nu,\lvert\nabla z\rvert^2\rangle,
\end{aligned}
\]
where the last step maximizes the quadratic function
of $\mathbf d_2(\mu,\nu)$.
By the Gibbs variational formula,
$\varLambda^+(\vartheta z; \nu)$ is the supremum of the left-hand side
over all $\mu$ with $\cH(\mu\mid\nu)<\infty$.
Restricting to compactly supported $\mu$ does not change the supremum:
the normalized restrictions of $e^{\vartheta z}\nu$ to increasing balls
approximate the finite integral $\langle\nu,e^{\vartheta z}\rangle$.
This proves \eqref{eq:semiconcave-variational-bound}.
\end{proof}

\begin{lemma}\label{lem:profile-entropy-identity}
Under the assumptions of Lemma~\ref{lem:semiconcave-log-laplace}, the map
$\vartheta\mapsto\varLambda^+(\vartheta z; \nu)$ is continuously differentiable
on $\{\vartheta>0:\vartheta C_0<\rho_0\}$, and
\[
    \partial_\vartheta\varLambda^+(\vartheta z; \nu)
    =\langle\widehat\nu^\vartheta-\nu,z\rangle.
\]
Moreover,
\begin{equation}\label{eq:centered-profile-entropy-identity}
    \vartheta\partial_\vartheta\varLambda^+(\vartheta z; \nu)
    -\varLambda^+(\vartheta z; \nu)
    =\cH(\widehat\nu^\vartheta\mid\nu).
\end{equation}
\end{lemma}

\begin{proof}
By Lemma~\ref{lem:semiconcave-log-laplace},
we have $z\in L^1(\nu)$, so the centered profile is well defined.
Fix $\vartheta>0$ with $\vartheta C_0<\rho_0$,
and choose $\varepsilon>0$ such that $\vartheta-\varepsilon>0$
and $(\vartheta+2\varepsilon)C_0<\rho_0$.
By Lemma~\ref{lem:semiconcave-log-laplace},
$\langle\nu,e^{(\vartheta+2\varepsilon)z}\rangle<\infty$.
The elementary estimate
\[
    \sup_{\lvert h\rvert\leq\varepsilon}{\lvert z\rvert}e^{(\vartheta+h)z}
    \leq C_{\vartheta,\varepsilon}\bigl(1+e^{(\vartheta+2\varepsilon)z}\bigr)
\]
therefore provides an integrable bound for differentiation
under the integral sign.
Consequently, using
$\varLambda^+(\vartheta z; \nu)
=\log\langle\nu,e^{\vartheta z}\rangle-\vartheta\langle\nu,z\rangle$,
we obtain
\[
    \partial_\vartheta\varLambda^+(\vartheta z; \nu)
    =\frac{\langle\nu,ze^{\vartheta
    z}\rangle}{\langle\nu,e^{\vartheta z}\rangle}
    -\langle\nu,z\rangle
    =\langle\widehat\nu^\vartheta-\nu,z\rangle.
\]
The same domination proves continuity of this derivative.
Finally, by the definition of $\widehat\nu^\vartheta$,
\[
\begin{aligned}
    \cH(\widehat\nu^\vartheta\mid\nu)
    &=\vartheta\langle\widehat\nu^\vartheta,z\rangle
    -\log\langle\nu,e^{\vartheta z}\rangle
    =\vartheta\langle\widehat\nu^\vartheta-\nu,z\rangle
    -\varLambda^+(\vartheta z; \nu)
    =\vartheta\partial_\vartheta\varLambda^+(\vartheta z; \nu)
    -\varLambda^+(\vartheta z; \nu).
\end{aligned}
\]
This proves \eqref{eq:centered-profile-entropy-identity}.
\end{proof}

\section{Turnpike-type Propagation of Chaos
of Mean Field Control System}\label{sec:turnpike}

In this section, we follow the argument of Section~\ref{sec:method}
for the particle system.
We first estimate the negative profile and the time integral
of the gradient error under the reference law.
We then estimate the positive profile and combine the two bounds.
Finally, we use the forward entropy estimate
and the forward--backward coupling identity to prove the turnpike estimate.
For \(\vartheta\geq0\), set
\begin{equation}\label{eq:profiles}
    \Lambda_t^{N,+}(\vartheta)
    :=\varLambda^+(\vartheta U_t^N; m_t^{\otimes N}),
    \qquad
    \Lambda_t^{N,-}
    :=\varLambda^-(U_t^N; m_t^{\otimes N}).
\end{equation}
Both profiles are nonnegative, and
\(\Lambda_t^{N,+}(0)=\partial_\vartheta\Lambda_t^{N,+}(0)=0\).
Lemma~\ref{lem:particle-profile-flow-justification} gives the regularity
and integrability needed to apply the flow formula
and subtract the mean in both cases.

\subsection{Centered Negative Logarithm Laplace
Profile}\label{subsec:negative-profile}

We first estimate the negative profile and the time integral
of the gradient error under \(m_t^{\otimes N}\).
We will use the latter to estimate the positive profile.

\begin{proposition}\label{prop:negative-linear-dissipation}
Assume that Assumptions~\ref{ass:reference}, \ref{ass:regularity_on_NC},
and~\ref{ass:energy-bound} hold, and set
\begin{equation}\label{eq:negative-dissipation-rate}
    \kappa_-:=
    \frac{\eta_0\rho_0^2}
        {2\rho_0+C_0^-+C_0^+}.
\end{equation}
Then there exists a continuous uniformly integrable martingale \(M^{N,-}\),
with \(M_0^{N,-}=0\), such that
\begin{equation}\label{eq:negative-linear-dissipation}
    -\dd\Lambda_t^{N,-}
    +\biggl(\kappa_-\Lambda_t^{N,-}
        +\frac12\langle m_t^{\otimes N},\lvert\nabla U_t^N\rvert^2\rangle
    \biggr)\dd t
    \leq(\Delta_F^-+\Delta_F^+)\dd t-\dd M_t^{N,-}.
\end{equation}
In particular, for every \(0\leq s\leq t\leq T\),
\begin{equation}\label{eq:negative-profile-contraction}
\begin{aligned}
    &\Lambda_s^{N,-}+\E\biggl[
        \int_s^t e^{-\kappa_-(r-s)}
        \frac12\langle m_r^{\otimes N},\lvert\nabla U_r^N\rvert^2\rangle\dd r
        \biggm|\mathcal F_s\biggr]\\
    &\qquad\leq e^{-\kappa_-(t-s)}
        \E[\Lambda_t^{N,-}\mid\mathcal F_s]
        +\frac{\Delta_F^-+\Delta_F^+}{\kappa_-}
            \bigl(1-e^{-\kappa_-(t-s)}\bigr).
\end{aligned}
\end{equation}
\end{proposition}

\begin{proof}
Set \(\nu_t:=m_t^{\otimes N}\) and
\[
    \widehat\nu_t^-:=
    \frac{e^{-U_t^N}}{\langle\nu_t,e^{-U_t^N}\rangle}\nu_t.
\]
By Lemma~\ref{lem:particle-profile-flow-justification},
we can apply Lemma~\ref{lem:log-laplace-flow} to \(z=-U^N\).
Adding the mean identity \eqref{eq:particle-profile-mean-pairing}
to the resulting log-Laplace flow, we obtain
\begin{equation}\label{eq:negative-profile-flow}
\begin{aligned}
    \dd\Lambda_t^{N,-}
    ={}&\biggl[
        \frac12\cI(\widehat\nu_t^-\mid\nu_t)
        +\frac12\cI(\nu_t\mid\widehat\nu_t^-)
        +\langle\widehat\nu_t^--\nu_t,B_F^N(\cdot,m_t)\rangle
    \biggr]\dd t
    +\dd K_t^{N,-}+\dd M_t^{N,-}.
\end{aligned}
\end{equation}
Here \(K^{N,-}\) is continuous, predictable and nondecreasing,
with zero initial value and integrable terminal value,
and \(M^{N,-}\) is a continuous uniformly integrable martingale.
We have used the identities
\[
    \cI(\widehat\nu_t^-\mid\nu_t)
    =\langle\widehat\nu_t^-,\lvert\nabla U_t^N\rvert^2\rangle,
    \qquad
    \cI(\nu_t\mid\widehat\nu_t^-)
    =\langle\nu_t,\lvert\nabla U_t^N\rvert^2\rangle.
\]
The lower bound in \eqref{eq:energy-bound} gives
\[
    \frac12\cI(\widehat\nu_t^-\mid\nu_t)
    +\langle\widehat\nu_t^-,B_F^N(\cdot,m_t)\rangle
    \geq\frac{\eta_0}{2}\cI(\widehat\nu_t^-\mid\nu_t)-\Delta_F^-.
\]
The upper bound in \eqref{eq:energy-bound}, applied to \(\nu=\nu_t\),
gives \(\langle\nu_t,B_F^N(\cdot,m_t)\rangle\leq\Delta_F^+\).
Combining the two bounds and dropping \(\dd K_t^{N,-}\), we obtain
\begin{equation}\label{eq:negative-Fisher-dissipation}
    -\dd\Lambda_t^{N,-}
    +\biggl(
        \frac{\eta_0}{2}\cI(\widehat\nu_t^-\mid\nu_t)
        +\frac12\cI(\nu_t\mid\widehat\nu_t^-)
    \biggr)\dd t
    \leq(\Delta_F^-+\Delta_F^+)\dd t-\dd M_t^{N,-}.
\end{equation}

We next estimate the negative profile using the first Fisher-information term.
By Assumption~\ref{ass:reference}
and Lemma~\ref{lem:uniform-semiconcavity}, we have
\[
    \nabla^2\log\frac{\dd\widehat\nu_t^-}{\dd\nu_t}
    =\nabla^2u_t^{\oplus N}-\nabla^2u_t^N
    \geq-(C_0^-+C_0^+)I_{dN}.
\]
The finiteness conditions required
in Lemma~\ref{lem:symmetrized-HWI-type-estimate} hold
by Lemma~\ref{lem:particle-profile-flow-justification}.
Since \(\nu_t\) satisfies the reference LSI by tensorization and
\[
    \Lambda_t^{N,-}=\cH(\nu_t\mid\widehat\nu_t^-),
\]
we can apply the crossed estimate \eqref{eq:reverse-entropy-Fisher} to obtain
\[
    \Lambda_t^{N,-}
    \leq
    \biggl(\frac1{\rho_0}
        +\frac{C_0^-+C_0^+}{2\rho_0^2}\biggr)
    \cI(\widehat\nu_t^-\mid\nu_t).
\]
Since
\((\eta_0/2)
\bigl(1/\rho_0+(C_0^-+C_0^+)/(2\rho_0^2)\bigr)^{-1}=\kappa_-\),
this bound gives
\((\eta_0/2)\cI(\widehat\nu_t^-\mid\nu_t)\geq\kappa_-\Lambda_t^{N,-}\).
Inserting it into \eqref{eq:negative-Fisher-dissipation}
and using
\(\cI(\nu_t\mid\widehat\nu_t^-)
=\langle\nu_t,\lvert\nabla U_t^N\rvert^2\rangle\),
we obtain \eqref{eq:negative-linear-dissipation}.
For \(s\leq t\), we multiply by the integrating factor and integrate to obtain
\[
\begin{aligned}
    e^{-\kappa_-s}\Lambda_s^{N,-}
    &+\int_s^t e^{-\kappa_-r}
        \frac12\langle\nu_r,\lvert\nabla U_r^N\rvert^2\rangle\dd r
    \leq e^{-\kappa_-t}\Lambda_t^{N,-}
        +(\Delta_F^-+\Delta_F^+)\int_s^t e^{-\kappa_-r}\dd r
        -\int_s^t e^{-\kappa_-r}\dd M_r^{N,-}.
\end{aligned}
\]
The last integral is a uniformly integrable martingale increment,
since the deterministic integrand is bounded and continuously differentiable.
Taking conditional expectations given \(\mathcal F_s\) and multiplying
by \(e^{\kappa_-s}\) proves \eqref{eq:negative-profile-contraction}.
\end{proof}

\subsection{Centered Positive Logarithm Laplace
Profile}\label{subsec:positive-profile-entropy}

We first derive the equation for the positive profile by subtracting the mean.
We then estimate its Fisher-information term and combine the resulting bound
with the negative-profile estimate.

\begin{proposition}\label{prop:positive-profile-flow}
Assume that Assumptions~\ref{ass:reference}, \ref{ass:regularity_on_NC},
and~\ref{ass:energy-bound} hold.
Fix \(\vartheta>0\) such that
\begin{equation}\label{eq:positive-profile-parameter}
    \vartheta(C_0^-+C_0^+)<\rho_0,
\end{equation}
and set
\[
    \widehat m_t^{N,\vartheta}(\dd\xN):=
    \frac{e^{\vartheta U_t^N(\xN)}}
        {\langle m_t^{\otimes N},e^{\vartheta U_t^N}\rangle}
    m_t^{\otimes N}(\dd\xN).
\]
Then \(\widehat m_t^{N,\vartheta}\) is well defined and belongs
to \(\mathcal P_2(\X^N)\) almost surely.
The positive profile is continuous and
\[
    \E\Bigl[\sup_{t\in[0,T]}
        \bigl(\Lambda_t^{N,+}(\vartheta)
            +\langle\widehat m_t^{N,\vartheta},w_2\rangle\bigr)\Bigr]<\infty.
\]
There exist a continuous uniformly integrable martingale \(M^{N,+}(\vartheta)\)
and a continuous predictable nondecreasing process \(K^{N,+}(\vartheta)\),
both starting from zero, with \(\E[K_T^{N,+}(\vartheta)]<\infty\), such that
\begin{equation}\label{eq:positive-profile-flow}
\begin{aligned}
    \dd\Lambda_t^{N,+}(\vartheta)
    ={}&\biggl[
        \frac{1+2\vartheta}{2\vartheta}
            \cI(\widehat m_t^{N,\vartheta}\mid m_t^{\otimes N})
        -\frac1{2\vartheta}
            \cI(m_t^{\otimes N}\mid\widehat m_t^{N,\vartheta})\\
    &\qquad
        -\vartheta\langle\widehat m_t^{N,\vartheta}-m_t^{\otimes N},
            B_F^N(\cdot,m_t)\rangle
    \biggr]\dd t
    +\dd K_t^{N,+}(\vartheta)+\dd M_t^{N,+}(\vartheta).
\end{aligned}
\end{equation}
\end{proposition}

\begin{proof}
Set \(\nu_t:=m_t^{\otimes N}\).
By Lemma~\ref{lem:particle-profile-flow-justification},
the tilted measure is well defined
and satisfies the stated integrability bounds.
We can also apply Lemma~\ref{lem:log-laplace-flow} with \(z=\vartheta U^N\).
Since
\[
    A_t+\lvert\nabla z_t\rvert^2
    =\vartheta\biggl(\vartheta+\frac12\biggr)\lvert\nabla U_t^N\rvert^2
        -\vartheta B_F^N(\cdot,m_t),
\]
we obtain
\[
    \dd\log\langle\nu_t,e^{\vartheta U_t^N}\rangle
    =
    \biggl\langle\widehat m_t^{N,\vartheta},
        \vartheta\biggl(\vartheta+\frac12\biggr)\lvert\nabla U_t^N\rvert^2
        -\vartheta B_F^N(\cdot,m_t)\biggr\rangle\dd t
    +\dd K_t^{N,+}(\vartheta)+\dd M_t^0.
\]
We then subtract \(\vartheta\) times \eqref{eq:particle-profile-mean-pairing}
to obtain the equation for the centered profile.
Finally, we have
\[
    \cI(\widehat m_t^{N,\vartheta}\mid\nu_t)
    =\vartheta^2
    \langle\widehat m_t^{N,\vartheta},\lvert\nabla U_t^N\rvert^2\rangle,
    \qquad
    \cI(\nu_t\mid\widehat m_t^{N,\vartheta})
    =\vartheta^2\langle\nu_t,\lvert\nabla U_t^N\rvert^2\rangle.
\]
Substituting these identities gives \eqref{eq:positive-profile-flow}.
The martingale is \(M^0\) minus \(\vartheta\)
times the uniformly integrable martingale
in \eqref{eq:particle-profile-mean-pairing}.
The continuity assertions follow from the flow decompositions above.
\end{proof}

\begin{proposition}\label{prop:backward-profile-estimates}
Assume the hypotheses of Proposition~\ref{prop:negative-linear-dissipation},
and fix \(\vartheta>0\) satisfying \eqref{eq:main-profile-parameter}.
There exists \(C\geq1\), depending only on \(\rho_0,\kappa_-,M_0,\vartheta\),
such that, for every \(0\leq s\leq t\leq T\),
\begin{equation}\label{eq:main-positive-estimate}
\begin{aligned}
    \E[\Lambda_s^{N,+}(\vartheta)]
    \leq{}&C e^{-\kappa_-(t-s)}\E[\Lambda_t^{N,+}(\vartheta)]
    +C\int_s^t e^{-\kappa_-(r-s)}
        \frac12\E\langle m_r^{\otimes N},\lvert\nabla U_r^N\rvert^2\rangle\dd r
        +C(\Delta_F^-+\Delta_F^+).
\end{aligned}
\end{equation}
Consequently, for every \(t\in[0,T]\),
\begin{equation}\label{eq:joint-backward-profile-decay}
    \E[\Lambda_t^{N,+}(\vartheta)+\Lambda_t^{N,-}]
    \leq
    C e^{-\kappa_-(T-t)}
        \E[\Lambda_T^{N,+}(\vartheta)+\Lambda_T^{N,-}]
    +C(\Delta_F^-+\Delta_F^+).
\end{equation}
\end{proposition}

\begin{proof}
Fix \(0<\eta\leq\vartheta\).
The lower bound in \eqref{eq:energy-bound}
at the reference law gives
\[
    \langle m_t^{\otimes N},B_F^N(\cdot,m_t)\rangle\geq-\Delta_F^-.
\]
Subtracting this reference average
from the upper bound for the average under \(\widehat m_t^{N,\eta}\) gives
\[
    \langle\widehat m_t^{N,\eta}-m_t^{\otimes N},B_F^N(\cdot,m_t)\rangle
    \leq M_0\cH(\widehat m_t^{N,\eta}\mid m_t^{\otimes N})
        +\Delta_F^-+\Delta_F^+.
\]
After dividing \eqref{eq:positive-profile-flow} by \(\eta\),
we estimate the resulting Fisher-information and entropy terms by
\[
\begin{aligned}
    \frac{1+2\eta}{2\eta^2}
        \cI(\widehat m_t^{N,\eta}\mid m_t^{\otimes N})
        -M_0\cH(\widehat m_t^{N,\eta}\mid m_t^{\otimes N})
    &\geq
        \frac{\rho_0(1+2\eta)-M_0\eta^2}{\eta^2}
            \cH(\widehat m_t^{N,\eta}\mid m_t^{\otimes N})\\
    &\geq
        \frac{\rho_0(1+\eta)}{\eta^2}
            \cH(\widehat m_t^{N,\eta}\mid m_t^{\otimes N}),
\end{aligned}
\]
where we have used the reference LSI and \(M_0\eta\leq M_0\vartheta<\rho_0\).
Moreover, by Lemma~\ref{lem:profile-entropy-identity}, we have
\[
    \partial_\eta\biggl(\frac{\Lambda_t^{N,+}(\eta)}{\eta}\biggr)
    =\frac1{\eta^2}\cH(\widehat m_t^{N,\eta}\mid m_t^{\otimes N}).
\]

On compact parameter intervals contained in the admissible range,
convexity and the integrable bounds
of Lemma~\ref{lem:particle-profile-flow-justification},
applied at nearby admissible parameters,
allow us to differentiate under the expectation.
When we take expectations in the flow formula,
the martingale increment has zero expectation
and the finite-variation increment is nonnegative.
Using the preceding bounds in the flow formula gives
\begin{equation}\label{eq:main-positive-transport}
\begin{aligned}
    -\partial_t\biggl(\frac{\E[\Lambda_t^{N,+}(\eta)]}{\eta}\biggr)
    +\rho_0(1+\eta)
        \partial_\eta\biggl(\frac{\E[\Lambda_t^{N,+}(\eta)]}{\eta}\biggr)
    \leq
    \frac12\E\langle m_t^{\otimes N},\lvert\nabla U_t^N\rvert^2\rangle
        +\Delta_F^-+\Delta_F^+
\end{aligned}
\end{equation}
in the distributional sense.
Starting from \((s,\vartheta)\), set
\[
    \eta_r:=(1+\vartheta)e^{-\rho_0(r-s)}-1,
    \qquad
    \tau_\vartheta:=\frac{\log(1+\vartheta)}{\rho_0}.
\]
Then \(\dot\eta_r=-\rho_0(1+\eta_r)\) and \(\eta_{s+\tau_\vartheta}=0\).
We make the characteristic change of variables
in the distributional inequality on compact subsets with \(\eta>0\),
and obtain
\[
    \frac{\dd}{\dd r}
        \biggl(\frac{\E[\Lambda_r^{N,+}(\eta_r)]}{\eta_r}\biggr)
    \geq
    -\frac12\E\langle m_r^{\otimes N},\lvert\nabla U_r^N\rvert^2\rangle
        -(\Delta_F^-+\Delta_F^+)
\]
on \([s,s+\tau_\vartheta)\cap[0,T]\), again in the distributional sense.
This one-dimensional distributional inequality
has a continuous representative,
so we may integrate it and evaluate it at the endpoints.
Hence, for \(s<t<s+\tau_\vartheta\),
\[
\begin{aligned}
    \frac{\E[\Lambda_s^{N,+}(\vartheta)]}{\vartheta}
    \leq{}&
        \frac{\E[\Lambda_t^{N,+}(\eta_t)]}{\eta_t}
    +\int_s^t
        \biggl(
            \frac12\E\langle m_r^{\otimes N},\lvert\nabla U_r^N\rvert^2\rangle
            +\Delta_F^-+\Delta_F^+
        \biggr)\dd r.
\end{aligned}
\]

We next pass to \(\eta=0\).
By Assumption~\ref{ass:reference}
and Lemma~\ref{lem:uniform-semiconcavity},
\(U_r^N\) is \((C_0^-+C_0^+)\)-semiconcave,
so \eqref{eq:semiconcave-variational-bound}
with \(z=U_r^N\) gives, after taking expectations,
\[
    0\leq\frac{\E[\Lambda_r^{N,+}(\eta)]}{\eta}
    \leq
    \frac{\eta}
        {2[\rho_0-\eta(C_0^-+C_0^+)]}
        \E\langle m_r^{\otimes N},\lvert\nabla U_r^N\rvert^2\rangle.
\]
The expectation on the right-hand side is uniformly bounded
on the fixed interval by \eqref{eq:particle-profile-common-growth}
and \eqref{eq:particle-profile-reference-moments}.
Hence the middle term converges to zero uniformly in \(r\)
as \(\eta\downarrow0\).
Moreover, \(\eta\mapsto\Lambda_r^{N,+}(\eta)/\eta\) is nondecreasing
by the profile--entropy identity.
We can therefore integrate up to \(t\wedge(s+\tau_\vartheta)\) to obtain
\[
\begin{aligned}
    \E[\Lambda_s^{N,+}(\vartheta)]
    \leq{}&
        \mathbf1_{\{t-s<\tau_\vartheta\}}
            \E[\Lambda_t^{N,+}(\vartheta)]
    +\vartheta\int_s^{t\wedge(s+\tau_\vartheta)}
        \frac12\E\langle m_r^{\otimes N},\lvert\nabla U_r^N\rvert^2\rangle\dd r
        +\vartheta\tau_\vartheta(\Delta_F^-+\Delta_F^+).
\end{aligned}
\]
Finally,
\[
    \mathbf1_{\{t-s<\tau_\vartheta\}}
    \leq e^{\kappa_-\tau_\vartheta}e^{-\kappa_-(t-s)},
\]
and, on the truncated integration interval,
\[
    1\leq e^{\kappa_-\tau_\vartheta}e^{-\kappa_-(r-s)}.
\]
Combining these bounds gives \eqref{eq:main-positive-estimate}.

The integral on the right-hand side
of \eqref{eq:main-positive-estimate} is bounded
by the negative-profile estimate \eqref{eq:negative-profile-contraction}.
Taking expectations in the latter and multiplying by the constant
in \eqref{eq:main-positive-estimate}, we eliminate this integral.
We then set the right endpoint equal to \(T\).
Since both profiles are nonnegative,
we obtain \eqref{eq:joint-backward-profile-decay}.
\end{proof}

\subsection{Forward Entropy and Forward--Backward
Coupling}\label{subsec:forward-entropy-coupling}

We now estimate the forward law.
Both laws are driven by the same common noise,
which we remove by a common spatial translation.
Since relative entropy and Fisher information are invariant
under this translation, we can apply the corresponding entropy estimate
for deterministic Fokker--Planck equations.

\begin{proposition}\label{prop:relative-entropy-flow}
Assume that Assumptions~\ref{ass:reference}
and~\ref{ass:regularity_on_NC} hold.
Let \(m^N\) and \(m^{\otimes N}\)
be continuous probability-valued weak solutions of \eqref{eq:particle-FP} and
of the \(N\)-fold product lift of the forward equation in \eqref{eq:MFG},
respectively, driven by the same Brownian motion.
Suppose that
\[
    \cH(m_0^N\mid m_0^{\otimes N})<\infty.
\]
Then, for every \(0<a\leq1\), almost surely for every \(0\leq s\leq t\leq T\),
\begin{equation}\label{eq:relative-entropy-Fisher-flow}
\begin{aligned}
    \cH(m_t^N\mid m_t^{\otimes N})
    &+(1-a)\int_s^t\cI(m_r^N\mid m_r^{\otimes N})\dd r
    \leq\cH(m_s^N\mid m_s^{\otimes N})
        +\frac1{4a}
        \int_s^t{\langle m_r^N,\lvert\nabla U_r^N\rvert^2\rangle}\dd r.
\end{aligned}
\end{equation}
In particular, almost surely in the weak sense,
\begin{equation}\label{eq:relative-entropy-dissipation}
    \dd\cH(m_t^N\mid m_t^{\otimes N})
    +2(1-a)\rho_0\cH(m_t^N\mid m_t^{\otimes N})\dd t
    \leq\frac1{4a}\langle m_t^N,\lvert\nabla U_t^N\rvert^2\rangle\dd t.
\end{equation}
\end{proposition}

\begin{proof}
We give the proof for $\X=\R^d$.
The same argument applies on the torus with periodic test functions;
compactness replaces the moment estimates below.

\textbf{Step~1.} We remove the common noise. Set
\[
    \Xi_t:=\sqrt{2\sigma}\bigl(W_t-W_0,\dots,W_t-W_0\bigr)\in\R^{dN},
\]
and define the translated measures by
\[
    \langle\shif m_t^N,\varphi\rangle
    :=\langle m_t^N,\varphi(\cdot-\Xi_t)\rangle,\qquad
    \langle\boldsymbol{\nu}_t,\varphi\rangle
    :=\langle m_t^{\otimes N},\varphi(\cdot-\Xi_t)\rangle.
\]
By \eqref{eq:feedback-growth},
both feedbacks have at most linear growth
with a deterministic bound on $[0,T]$.
We apply the It\^o--Wentzell formula
for distribution-valued processes~\cite[Theorem~1.1]{KrylovItoWentzell}
to the two forward equations and obtain, almost surely,
\[
\begin{aligned}
    \partial_t\shif m_t^N
    &=\Delta\shif m_t^N
    +\nabla\cdot\bigl(\shif m_t^N\nabla \shif u_t^N\bigr),\qquad
    \partial_t\boldsymbol{\nu}_t
    =\Delta\boldsymbol{\nu}_t
    +\nabla\cdot\bigl(\boldsymbol{\nu}_t\nabla \shif u_t^{\oplus N}\bigr)
\end{aligned}
\]
in the distributional sense,
with initial conditions $m_0^N$ and $m_0^{\otimes N}$.

\textbf{Step~2.}
We next check the integrability conditions
for the deterministic entropy estimate.
First, fix $0<q<\rho_0/2$.
By tensorization, $m_0^{\otimes N}$ satisfies
the $\rho_0$-logarithmic Sobolev inequality,
and $m_0^{\otimes N}\in\mathcal P_2(\R^{dN})$ almost surely
by Assumption~\ref{ass:reference}.
Thus \eqref{eq:LSI-exponential-moment} gives
$\langle m_0^{\otimes N},e^{qw_2}\rangle<\infty$.
We apply entropy duality to bounded truncations of $qw_2$ and
then use monotone convergence to obtain
\[
    q\langle m_0^N,w_2\rangle
    \leq\cH(m_0^N\mid m_0^{\otimes N})
    +\log\langle m_0^{\otimes N},e^{qw_2}\rangle<\infty.
\]
Hence $m_0^N\in\mathcal P_2(\R^{dN})$.
For the shifted equation, \eqref{eq:feedback-growth} gives
\[
    \Delta w_2(\xN)
    -\nabla \shif u_t^N(\xN)\cdot\nabla w_2(\xN)
    \leq C_{N,T}w_2(\xN)+C_{N,T}\lvert\Xi_t\rvert^2.
\]
We test the equation against bounded, increasing, concave truncations of $w_2$,
apply Gronwall's inequality,
and then let the truncation level tend to infinity.
This gives
\[
    \sup_{t\in[0,T]}{\langle\shif m_t^N,w_2\rangle}
    \leq C_{N,T}\Bigl(\langle m_0^N,w_2\rangle
    +1+\sup_{t\in[0,T]}{\lvert\Xi_t\rvert^2}\Bigr)<\infty
    \qquad\text{a.s.}
\]
Here the last inequality follows from the continuity of the Brownian paths.
Combining this estimate with \eqref{eq:feedback-growth}, we obtain
\[
    \sup_{t\in[0,T]}
    {\bigl\langle\shif m_t^N,
    \lvert\nabla \shif u_t^N\rvert^2
    +\lvert\nabla \shif u_t^{\oplus N}\rvert^2\bigr\rangle}<\infty
    \qquad\text{a.s.}
\]

Fix a sample point for which the properties above hold.
The reference drift $-\nabla \shif u_t^{\oplus N}$ is locally bounded,
as is the drift $-\nabla \shif u_t^N$.
The latter therefore belongs
to $L^p_{\mathrm{loc}}(\dd t \otimes \shif m_t^N(\dd\xN))$ for every finite $p$,
in particular for some $p>dN+2$.
The two quadratic integrability conditions in~\cite[Lemma~3.1]{LLFSharp} follow
from the estimate above.
Thus all the hypotheses of that lemma are satisfied.

\textbf{Step~3.}
We now apply~\cite[Lemma~3.1]{LLFSharp} to the translated equations
with diffusion coefficient $\sqrt2 I_{dN}$.
We obtain
\[
\begin{aligned}
    \cH(\shif m_t^N\mid\boldsymbol{\nu}_t)
    +(1-a)\int_s^t\cI(\shif m_r^N\mid\boldsymbol{\nu}_r)\dd r
    \leq{}&\cH(\shif m_s^N\mid\boldsymbol{\nu}_s)
    +\frac{1}{4a}\int_s^t
    {\bigl\langle\shif m_r^N,
    \lvert\nabla \shif u_r^N-\nabla \shif u_r^{\oplus N}\rvert^2
    \bigr\rangle}\dd r.
\end{aligned}
\]
Relative entropy and relative Fisher information are invariant
under a common spatial translation.
Consequently,
\[
    \cH(\shif m_t^N\mid\boldsymbol{\nu}_t)
    =\cH(m_t^N\mid m_t^{\otimes N}),\qquad
    \cI(\shif m_t^N\mid\boldsymbol{\nu}_t)
    =\cI(m_t^N\mid m_t^{\otimes N}).
\]
Moreover, since $U^N=u^N-u^{\oplus N}$,
\[
    \bigl\langle\shif m_t^N,
    \lvert\nabla \shif u_t^N-\nabla \shif u_t^{\oplus N}\rvert^2
    \bigr\rangle
    =\langle m_t^N,\lvert\nabla U_t^N\rvert^2\rangle.
\]
Substituting these identities,
we obtain \eqref{eq:relative-entropy-Fisher-flow}.
Finally, tensorization of the logarithmic Sobolev inequality
in Assumption~\ref{ass:reference} gives
\[
    2\rho_0\cH(m_t^N\mid m_t^{\otimes N})
    \leq\cI(m_t^N\mid m_t^{\otimes N}).
\]
Thus, for every $0\leq s\leq t\leq T$, almost surely,
\[
    \cH(m_t^N\mid m_t^{\otimes N})-\cH(m_s^N\mid m_s^{\otimes N})
    +2(1-a)\rho_0\int_s^t\cH(m_r^N\mid m_r^{\otimes N})\dd r
    \leq\frac{1}{4a}
    \int_s^t{\langle m_r^N,\lvert\nabla U_r^N\rvert^2\rangle}\dd r,
\]
which implies \eqref{eq:relative-entropy-dissipation}.
\end{proof}

The forward estimate involves the gradient error integrated against \(m^N\),
while the negative-profile estimate bounds the corresponding term
under \(m^{\otimes N}\).
We next estimate their sum using the forward--backward pairing.

\begin{proposition}\label{prop:forward-backward-coupling}
Assume that Assumptions~\ref{ass:reference}, \ref{ass:regularity_on_NC},
and~\ref{ass:energy-bound} hold, and that
\(\E[\cH(m_0^N\mid m_0^{\otimes N})]<\infty\).
For every \(0\leq s\leq t\leq T\),
\begin{equation}\label{eq:main-coupling-identity}
\begin{aligned}
    \E\langle m_r^N-m_r^{\otimes N},U_r^N\rangle\Bigr|_{r=s}^t
    ={}&-\frac12\int_s^t
        \E\langle m_r^N+m_r^{\otimes N},\lvert\nabla U_r^N\rvert^2\rangle\dd r
    -\int_s^t
        \E\langle m_r^N-m_r^{\otimes N},B_F^N(\cdot,m_r)\rangle\dd r.
\end{aligned}
\end{equation}
For every \(\vartheta>0\) satisfying \eqref{eq:main-profile-parameter},
there exists \(C\), depending only on \(\eta_0,\vartheta\), such that
\begin{equation}\label{eq:main-coupling-estimate}
\begin{aligned}
    \frac12\int_s^t
        \E\langle m_r^N+m_r^{\otimes N},\lvert\nabla U_r^N\rvert^2\rangle\dd r
    \leq{}&C\E\bigl[
        \cH(m_s^N\mid m_s^{\otimes N})
        +\Lambda_s^{N,+}(\vartheta)+\Lambda_t^{N,-}
    \bigr]
    +C(\Delta_F^-+\Delta_F^+)(t-s).
\end{aligned}
\end{equation}
Moreover, the functions
\(t\mapsto\E[\cH(m_t^N\mid m_t^{\otimes N})]\),
\(t\mapsto\E[\Lambda_t^{N,+}(\vartheta)]\),
and \(t\mapsto\E[\Lambda_t^{N,-}]\) are continuous on \([0,T]\), and
\[
    \int_0^T
        \E\langle m_t^N+m_t^{\otimes N},\lvert\nabla U_t^N\rvert^2\rangle
        \dd t<\infty.
\]
\end{proposition}

\begin{proof}
First, fix $0<q<\rho_0/2$.
By entropy duality, \eqref{eq:LSI-exponential-moment}
for the tensorized reference law,
the initial entropy assumption, and Assumption~\ref{ass:reference},
we have
\[
    q\E\langle m_0^N,w_2\rangle
    \leq\E[\cH(m_0^N\mid m_0^{\otimes N})]
        +\frac{q\rho_0}{\rho_0-2q}\E\langle m_0^{\otimes N},w_2\rangle
    <\infty.
\]
The moment estimate in the proof
of Proposition~\ref{prop:relative-entropy-flow} has a deterministic
finite-horizon constant by \eqref{eq:feedback-growth}.
Taking expectations, using the Brownian maximal estimate for \(\Xi\)
to undo the translation,
and applying \eqref{eq:particle-profile-reference-moments}
to the reference law give
\[
    \E\Bigl[\sup_{r\in[0,T]}
        \bigl(\langle m_r^N,w_2\rangle
            +\langle m_r^{\otimes N},w_2\rangle\bigr)\Bigr]<\infty.
\]
Together with \eqref{eq:particle-profile-common-growth}, this yields
\[
\begin{aligned}
    &\E\Bigl[\sup_{r\in[0,T]}
        \bigl(\langle m_r^N,\lvert U_r^N\rvert\rangle
            +\langle m_r^{\otimes N},\lvert U_r^N\rvert\rangle\bigr)
        \Bigr]<\infty,\\
    &\int_0^T
        \E\langle m_r^N+m_r^{\otimes N},\lvert\nabla U_r^N\rvert^2\rangle
        \dd r<\infty,
    \qquad
    \sup_{r\in[0,T]}
        \E\langle m_r^{\otimes N},\lvert\nabla U_r^N\rvert^2\rangle<\infty.
\end{aligned}
\]
The pairings with \(\lvert B_F^N\rvert\) satisfy the same bounds,
since the growth condition \eqref{eq:remainder_negative}
in Assumption~\ref{ass:energy-bound} gives \(\lvert B_F^N\rvert\leq C_{N,T}w_2\)
for a deterministic \(C_{N,T}\).

We now apply the stochastic integration-by-parts argument
of~\cite[Lemma~3.13]{YanLongTime} to \(U^N\) and the forward law \(m^N\).
The backward drift is \(\nabla u^{\oplus N}\),
while the forward drift is \(\nabla u^N=\nabla u^{\oplus N}+\nabla U^N\).
The difference between the drifts therefore gives the term
\(-\lvert\nabla U^N\rvert^2\) in the pairing.
The common stochastic transport and the common second-order terms cancel
in the drift, as in the proof of \eqref{eq:particle-profile-mean-pairing}.
Hence we have
\[
\begin{aligned}
    \E\langle m_t^N,U_t^N\rangle-\E\langle m_s^N,U_s^N\rangle
    =-\int_s^t
        \E\biggl\langle m_r^N,
            \frac12\lvert\nabla U_r^N\rvert^2+B_F^N(\cdot,m_r)
        \biggr\rangle\dd r.
\end{aligned}
\]
For weak solutions, we justify this calculation
by localizing the spatial coefficients and mollifying the equations,
as in the cited proof.
By \eqref{eq:feedback-growth}, the feedbacks have at most linear growth,
while \(U^N\), its source term and the resulting pairing terms have
at most quadratic growth.
The moment bounds above control the cutoff errors
and justify passage to expectations.
Lemma~\ref{lem:particle-profile-flow-justification} gives the local square
integrability of the backward martingale coefficient.
We may therefore apply the weak duality argument on every finite subinterval.
Subtracting the expectation of \eqref{eq:particle-profile-mean-pairing} gives
\eqref{eq:main-coupling-identity}.

To prove \eqref{eq:main-coupling-estimate},
first apply \eqref{eq:relative-entropy-Fisher-flow} with \(a=1/2\) to obtain
\[
\begin{aligned}
    &\E\Bigl[\sup_{r\in[0,T]}\cH(m_r^N\mid m_r^{\otimes N})\Bigr]
    +\frac12\int_0^T
        \E[\cI(m_r^N\mid m_r^{\otimes N})]\dd r\\
    &\qquad\leq2\E[\cH(m_0^N\mid m_0^{\otimes N})]
        +\int_0^T
            \E\langle m_r^N,\lvert\nabla U_r^N\rvert^2\rangle\dd r<\infty.
\end{aligned}
\]
For almost every \(r\), apply the lower bound
in \eqref{eq:energy-bound} at \(m_r^N\).
The upper bound at \(m_r^{\otimes N}\) gives
\[\langle m_r^{\otimes N},B_F^N(\cdot,m_r)\rangle\leq\Delta_F^+.\]
Subtracting the particle average from the reference average
and taking expectations yield
\begin{equation}\label{eq:main-coupling-cost-bound}
    -\E\langle m_r^N-m_r^{\otimes N},B_F^N(\cdot,m_r)\rangle
    \leq\frac{1-\eta_0}{2}\E[\cI(m_r^N\mid m_r^{\otimes N})]
        +\Delta_F^-+\Delta_F^+.
\end{equation}
Choosing \(a=(1+\eta_0)/2\) in \eqref{eq:relative-entropy-Fisher-flow} yields
\begin{equation}\label{eq:main-adjusted-entropy}
\begin{aligned}
    \E[\cH(m_t^N\mid m_t^{\otimes N})-\cH(m_s^N\mid m_s^{\otimes N})]
    &+\frac{1-\eta_0}{2}\int_s^t
        \E[\cI(m_r^N\mid m_r^{\otimes N})]\dd r
    \leq\frac1{2(1+\eta_0)}
        \int_s^t\E\langle m_r^N,\lvert\nabla U_r^N\rvert^2\rangle\dd r.
\end{aligned}
\end{equation}
Combining \eqref{eq:main-adjusted-entropy}
with \eqref{eq:main-coupling-identity}
and \eqref{eq:main-coupling-cost-bound} cancels the Fisher-information term
and gives
\[
\begin{aligned}
    &\E\bigl[
        \langle m_r^N-m_r^{\otimes N},U_r^N\rangle
        +\cH(m_r^N\mid m_r^{\otimes N})
    \bigr]\Bigr|_{r=s}^t
    +\frac12\int_s^t
        \E\biggl\langle m_r^{\otimes N}
            +\frac{\eta_0}{1+\eta_0}m_r^N,
            \lvert\nabla U_r^N\rvert^2\biggr\rangle\dd r\\
    &\qquad\leq(\Delta_F^-+\Delta_F^+)(t-s).
\end{aligned}
\]
Finally, entropy duality gives the following bounds at the endpoints:
\[
\begin{aligned}
    -\cH(m_r^N\mid m_r^{\otimes N})-\Lambda_r^{N,-}
    &\leq\langle m_r^N-m_r^{\otimes N},U_r^N\rangle
    \leq\frac1\vartheta
        \bigl(\cH(m_r^N\mid m_r^{\otimes N})
            +\Lambda_r^{N,+}(\vartheta)\bigr).
\end{aligned}
\]
We use the lower bound at \(t\) and the upper bound at \(s\).
Since \(\eta_0>0\), this gives \eqref{eq:main-coupling-estimate}.

It remains to prove the continuity assertions;
the integrability assertion was shown at the beginning of the proof.
The expected profiles are continuous by their flow decompositions
and the integrable time suprema
in Lemma~\ref{lem:particle-profile-flow-justification}.
The parabolic equations obtained after removing the common noise give
continuity of the relative entropy at positive times.
At \(0\), the upper limit bound follows from the entropy inequality,
and the reverse bound follows from lower semicontinuity.
The integrable time supremum then gives continuity of its expectation.
\end{proof}

\subsection{Proof of the Main Results}\label{subsec:main-proofs}

We now prove the main results using the estimates above,
in the same order as in Section~\ref{sec:method}.
We first combine the two backward profile estimates,
and then use the forward entropy estimate and the coupling identity.
The resulting inequalities allow us
to apply Lemma~\ref{lem:two-sided-gronwall}.

\begin{proof}[Proof of Theorem~\ref{thm:main}]
Fix \(N\). To apply Lemma~\ref{lem:two-sided-gronwall}, we set
\[
\begin{aligned}
    \alpha^+(t)&:=\E[\Lambda_t^{N,+}(\vartheta)],
    &\alpha^-(t)&:=\E[\Lambda_t^{N,-}],
    &\gamma(t)&:=\E[\cH(m_t^N\mid m_t^{\otimes N})],\\
    \beta(t)&:=\frac12
        \E\langle m_t^{\otimes N},\lvert\nabla U_t^N\rvert^2\rangle,
    &\delta(t)&:=\frac12\E\langle m_t^N,\lvert\nabla U_t^N\rvert^2\rangle,
    &\varepsilon&:=\Delta_F^-+\Delta_F^+.
\end{aligned}
\]
Proposition~\ref{prop:forward-backward-coupling} gives the
continuity of \(\alpha^\pm,\gamma\) and the integrability of \(\beta,\delta\)
on the fixed horizon.
The constants \(C\) in the estimates below depend only
on the parameters listed in the theorem.

We first verify the two backward inequalities.
Taking expectations in \eqref{eq:negative-profile-contraction}, we have
\[
    \alpha^-(s)+\int_s^t e^{-\kappa_-(r-s)}\beta(r)\dd r
    \leq e^{-\kappa_-(t-s)}\alpha^-(t)
        +\frac{\Delta_F^-+\Delta_F^+}{\kappa_-}
            \bigl(1-e^{-\kappa_-(t-s)}\bigr).
\]
Proposition~\ref{prop:backward-profile-estimates} gives
\[
    \alpha^+(s)
    \leq C e^{-\kappa_-(t-s)}\alpha^+(t)
        +C\int_s^t e^{-\kappa_-(r-s)}\beta(r)\dd r+C\varepsilon.
\]
These two bounds give \eqref{eq:gronwall-negative}
and \eqref{eq:gronwall-positive} with \(\mu=\kappa_-\).
Combining them gives the joint backward estimate
\eqref{eq:joint-backward-profile-decay}.

We next verify the forward entropy inequality and the coupling bound.
Taking expectations in \eqref{eq:relative-entropy-dissipation}
with \(a=1/2\), we obtain
\begin{equation}\label{eq:main-forward-estimate}
    \gamma(t)
    \leq e^{-\rho_0(t-s)}\gamma(s)
        +\int_s^t e^{-\rho_0(t-r)}\delta(r)\dd r.
\end{equation}
This is \eqref{eq:gronwall-forward}, with \(\lambda=\rho_0\).
Proposition~\ref{prop:forward-backward-coupling} gives
\[
    \int_s^t\bigl(\beta(r)+\delta(r)\bigr)\dd r
    \leq C\bigl(\gamma(s)+\alpha^+(s)+\alpha^-(t)\bigr)
        +C\varepsilon(t-s),
\]
which is \eqref{eq:gronwall-coupling}.

We can now apply Lemma~\ref{lem:two-sided-gronwall},
with \(C_0\) the largest of \(1\) and the constants \(C\) above.
It gives, for some \(\lambda_*>0\),
\[
    \alpha^+(t)+\alpha^-(t)+\gamma(t)
    \leq C e^{-\lambda_* t}\gamma(0)
        +C e^{-\kappa_-(T-t)}
            \bigl(\alpha^+(T)+\alpha^-(T)\bigr)+C\varepsilon.
\]
Since \(U_T^N=B_G^N(\cdot,m_T)\),
\[
\begin{aligned}
    \gamma(0)
    &=\E[\cH(m_0^N\mid m_0^{\otimes N})],\\
    \alpha^+(T)+\alpha^-(T)
    &=\E\bigl[
        \varLambda^+(\vartheta B_G^N(\cdot,m_T); m_T^{\otimes N})
        +\varLambda^-(B_G^N(\cdot,m_T); m_T^{\otimes N})
    \bigr].
\end{aligned}
\]
Substituting these expressions
and choosing \(\kappa:=\min\{\kappa_-,\lambda_*\}\),
we obtain \eqref{eq:main-result}.
\end{proof}

\begin{proof}[Proof of Corollary~\ref{cor:uniform-propagation-of-chaos}]
Using the reference logarithmic Sobolev inequality
in Assumption~\ref{ass:reference},
Lemma~\ref{prop:flat-convex-verification} gives
Assumptions~\ref{ass:regularity_on_NC} and~\ref{ass:energy-bound}.
Fix \(\vartheta>0\) satisfying \eqref{eq:main-profile-parameter}
and \(4L_G\vartheta<\rho_0\),
where \(L_G\) is the derivative bound in that lemma.
We first bound the terminal profiles.
Since \(B_G^N\) is bounded,
the Gibbs variational formula expresses
\(\log\langle m_T^{\otimes N},e^{\vartheta B_G^N(\cdot,m_T)}\rangle\)
as a supremum over \(\nu\in\mathcal P_2(\X^N)\).
Estimate \eqref{eq:flat-convex-energy-upper}
with \(K=G\) and \(t=T\) then gives
\[
\begin{aligned}
    \log\langle m_T^{\otimes N},e^{\vartheta B_G^N(\cdot,m_T)}\rangle
    &=\sup_{\nu\in\mathcal P_2(\X^N)}
        \Bigl(\vartheta\langle\nu,B_G^N(\cdot,m_T)\rangle
            -\cH(\nu\mid m_T^{\otimes N})\Bigr)\\
    &\leq\sup_{\nu\in\mathcal P_2(\X^N)}
        \Bigl(\frac{4L_G\vartheta}{\rho_0}-1\Bigr)
        \cH(\nu\mid m_T^{\otimes N})
        +4\vartheta\lVert\delta_{mm}^2G\rVert_\infty
    \leq4\vartheta\lVert\delta_{mm}^2G\rVert_\infty,
\end{aligned}
\]
where the last inequality uses \(4L_G\vartheta<\rho_0\).
Since \(\langle m_T^{\otimes N},B_G^N(\cdot,m_T)\rangle\geq0\), it follows that
\[
    \varLambda^+(\vartheta B_G^N(\cdot,m_T); m_T^{\otimes N})
    =\log\langle m_T^{\otimes N},e^{\vartheta B_G^N(\cdot,m_T)}\rangle
        -\vartheta\langle m_T^{\otimes N},B_G^N(\cdot,m_T)\rangle
    \leq4\vartheta\lVert\delta_{mm}^2G\rVert_\infty.
\]
Since \(B_G^N\geq0\), we have
\(\log\langle m_T^{\otimes N},e^{-B_G^N(\cdot,m_T)}\rangle\leq0\),
and \eqref{eq:flat-convex-remainder-bounds} gives
\[
    \varLambda^-(B_G^N(\cdot,m_T); m_T^{\otimes N})
    =\log\langle m_T^{\otimes N},e^{-B_G^N(\cdot,m_T)}\rangle
        +\langle m_T^{\otimes N},B_G^N(\cdot,m_T)\rangle
    \leq2\lVert\delta_{mm}^2G\rVert_\infty.
\]
Hence
\begin{equation}\label{eq:uniform-terminal-profiles}
\begin{aligned}
    \sup_{N\geq1}\sup_{T>0}
    \E\bigl[
        \varLambda^+(\vartheta B_G^N(\cdot,m_T); m_T^{\otimes N})
        +\varLambda^-(B_G^N(\cdot,m_T); m_T^{\otimes N})
    \bigr]
    \leq(2+4\vartheta)\lVert\delta_{mm}^2G\rVert_\infty.
\end{aligned}
\end{equation}
Since the initial entropy is zero, Theorem~\ref{thm:main} gives
\[
    \sup_{t\in[0,T]}\E[\cH(m_t^N\mid m_t^{\otimes N})]\leq C.
\]
By Talagrand's inequality for the reference product measure, we have
\[
    \mathbf d_2(m_t^N,m_t^{\otimes N})^2
    \leq\frac2{\rho_0}\cH(m_t^N\mid m_t^{\otimes N}).
\]
Matching particles with the same index gives
\(\mathbf d_2(\mu_{\xN},\mu_{\mathbf y})^2
\leq N^{-1}\sum_i d_\X(x_i,y_i)^2\).
We then apply the squared triangle inequality and an optimal coupling
of the configuration laws to obtain
\[
\begin{aligned}
    \E\biggl[\inteN\mathbf d_2(\mu_{\xN},m_t)^2\,m_t^N(\dd\xN)\biggr]
    &\leq\frac2N\E[\mathbf d_2(m_t^N,m_t^{\otimes N})^2]
    +2\E\biggl[\inteN\mathbf d_2(\mu_{\xN},m_t)^2\,
        m_t^{\otimes N}(\dd\xN)\biggr]\\
    &\leq\frac CN
        +2\E\biggl[\inteN\mathbf d_2(\mu_{\xN},m_t)^2\,
            m_t^{\otimes N}(\dd\xN)\biggr].
\end{aligned}
\]
We now estimate the independent sampling error on the right-hand side.
Suppose first that $\X=\R^d$.
By the Poincar\'e inequality,
which follows from Assumption~\ref{ass:reference}, we have
\[
    \bigl\langle m_t,\bigl\lvert x-\langle
    m_t,\mathrm{id}\rangle\bigr\rvert^2\bigr\rangle\leq\frac d{\rho_0}.
\]
The function $z(x):=\lvert x-\langle m_t,\mathrm{id}\rangle\rvert^2$
is $2$-semiconcave, $\lvert\nabla z\rvert^2=4z$,
and $m_t$ satisfies the $\rho_0$-logarithmic Sobolev inequality.
Hence \eqref{eq:semiconcave-variational-bound},
with $N=1$, $\vartheta=\rho_0/4$, and $C_0=2$, gives
\[
    \varLambda^+\Bigl(\frac{\rho_0}{4}z; m_t\Bigr)
    \leq\frac{\rho_0^2/16}{2(\rho_0-\rho_0/2)}\langle m_t,4z\rangle
    =\frac{\rho_0}{4}\langle m_t,z\rangle.
\]
Adding $\rho_0\langle m_t,z\rangle/4$ to both sides, we obtain
\[
    \log\biggl\langle m_t,\exp\biggl(\frac{\rho_0}{4}\bigl\lvert x-\langle
    m_t,\mathrm{id}\rangle\bigr\rvert^2\biggr)\biggr\rangle
    \leq\frac{\rho_0}{2}\bigl\langle m_t,\bigl\lvert x-\langle
    m_t,\mathrm{id}\rangle\bigr\rvert^2\bigr\rangle\leq\frac d2.
\]
In particular, the centered sixth moment of $m_t$ is bounded uniformly in time
by a deterministic constant depending only on $d$ and $\rho_0$.
Since Wasserstein distance is invariant under translations,
we can apply~\cite[Theorem~1]{FournierGuillinConvergenceWasserstein} to the
centered measure
with Wasserstein order $2$ and moment order $6$.
We obtain
\[
    \inteN\mathbf d_2(\mu_{\xN},m_t)^2\,m_t^{\otimes N}(\dd\xN)\leq C
    \begin{cases}
        N^{-1/2}, & d<4,\\
        N^{-1/2}\log(1+N), & d=4,\\
        N^{-2/d}, & d>4.
    \end{cases}
\]
The additional term $N^{-2/3}$ in that theorem is bounded by the rates above.
The constant is independent of $N$, $t$, and $T$.

For $\X=\T^d$, we represent $m_t$ on a bounded fundamental domain.
Its sixth moment is then uniformly bounded,
and the torus distance is bounded
by the Euclidean distance between representatives.
Hence~\cite[Theorem~1]{FournierGuillinConvergenceWasserstein} gives the same
sampling estimate.
This bound holds pathwise with a deterministic constant depending only on $d$
and $\rho_0$ (and on the fixed torus in the periodic case).
It therefore also holds after taking expectations.
Since \(C/N\) is bounded by the rates above,
we obtain \eqref{eq:uniform-empirical-convergence}.
\end{proof}

\begin{proof}[Proof of Corollary~\ref{cor:kuramoto}]
The stationary flow $m_t=\bar m$ with $u=v=0$ solves \eqref{eq:MFG}.
Assumption~\ref{ass:reference} holds with $C_0^-=0$,
since $u=0$ and the uniform measure $\bar m$ on the circle
satisfies a logarithmic Sobolev inequality.
For $K\in\{F,G\}$ and $h\in\R^N$, we have
\[
    K^N(\xN)=-\frac{\kappa_K}{2N}\sum_{i,j=1}^N\cos(x_i-x_j),
    \qquad
    \nabla^2K^N(\xN)[h,h]
    =\frac{\kappa_K}{2N}\sum_{i,j=1}^N\cos(x_i-x_j)(h_i-h_j)^2.
\]
Since $(h_i-h_j)^2\leq2h_i^2+2h_j^2$,
this gives $\lvert\nabla^2K^N(\xN)[h,h]\rvert\leq\kappa_K\lvert h\rvert^2$,
and Assumption~\ref{ass:regularity_on_NC} holds.

We now verify Assumption~\ref{ass:energy-bound}.
Since $F(\bar m)=G(\bar m)=0$
and the flat derivatives $\delta_mF(\bar m,\cdot)$
and $\delta_mG(\bar m,\cdot)$ vanish,
\[
    B_F^N(\xN,\bar m)=F^N(\xN)
    =-\frac{\kappa_F}{2N}\Bigl\lvert\sum_{i=1}^N e^{\mathrm i x_i}\Bigr\rvert^2,
    \qquad
    B_G^N(\xN,\bar m)=G^N(\xN).
\]
In particular, $-\kappa_KN/2\leq B_K^N(\cdot,\bar m)\leq0$
for $K\in\{F,G\}$.
This gives \eqref{eq:remainder_negative} with $p_K=0$,
and the upper bound in \eqref{eq:energy-bound}
with $M_0=\Delta_F^+=0$.
For the lower bound, we use
\[
    \Delta F^N=-2F^N-\kappa_F,
    \qquad \lvert\nabla F^N\rvert^2\leq-2\kappa_F F^N.
\]
Since $\bar m^{\otimes N}$ is the normalized Lebesgue measure,
integration by parts and the Cauchy--Schwarz and Young inequalities give
\[
\begin{aligned}
-2\langle\nu,F^N\rangle-\kappa_F
&=\langle\nu,\Delta F^N\rangle
\leq \sqrt{\langle\nu,\lvert\nabla F^N\rvert^2\rangle\,\mathcal
I(\nu\mid\bar m^{\otimes N})}\\
&\leq \sqrt{-2\kappa_F\langle\nu,F^N\rangle\,\cI(\nu\mid \bar m^{\otimes N})}
\leq -\langle\nu,F^N\rangle+\frac{\kappa_F}{2}\cI(\nu\mid \bar m^{\otimes N}).
\end{aligned}
\]
Thus the lower energy bound in \eqref{eq:energy-bound} holds
with $\eta_0=1-\kappa_F$ and $\Delta_F^-=\kappa_F$.

We now apply Theorem~\ref{thm:main}.
Fix $\vartheta>0$ with $C_0^+\vartheta<\rho_0$,
so that \eqref{eq:main-profile-parameter} holds.
For a bounded function $f$ and a probability measure $\nu$,
we have $\varLambda^\pm(f;\nu)\leq\sup f-\inf f$.
Since $-\kappa_GN/2\leq B_G^N(\cdot,\bar m)\leq0$, this gives
\[
    \varLambda^+(\vartheta B_G^N(\cdot,\bar m); \bar m^{\otimes N})
    +\varLambda^-(B_G^N(\cdot,\bar m); \bar m^{\otimes N})
    \leq\frac{(1+\vartheta)\kappa_GN}{2}.
\]
The initial entropy vanishes since $m_0^N=\bar m^{\otimes N}$,
and $\sigma=0$, so Theorem~\ref{thm:main} gives,
for every $t\in[0,T]$,
\[
    \cH(m_t^N\mid\bar m^{\otimes N})
    \leq\frac{C(1+\vartheta)\kappa_GN}{2}e^{-\kappa(T-t)}+C\kappa_F.
\]
Dividing by $N$ proves \eqref{eq:kuramoto-entropy}.

It remains to prove that $\mathcal{U}_t$ is not flat differentiable at $\bar m$
when the remaining horizon \(T-t\) is sufficiently large.
Translation invariance of the cost functions gives
\[
    \mathcal U_t((\cdot+\theta)_\#m)=\mathcal U_t(m).
\]

Suppose that $\mathcal U_t$ is flat differentiable at $\bar m$
and normalize its derivative to have zero $\bar m$-mean.
The right derivative at $\varepsilon=0$
of $\mathcal U_t((1-\varepsilon)\bar m+\varepsilon\delta_x)$ equals
$\delta_m\mathcal U_t(\bar m,x)$ and is independent of $x$
by rotation invariance.
The normalization gives $\delta_m\mathcal U_t(\bar m,\cdot)\equiv0$.

Completing the square gives $G(m)\leq \varepsilon^2/(2\kappa_G)
-\varepsilon\langle m,\cos\rangle$.
Since $F\leq0$, the single-particle control problem
with terminal cost $-\varepsilon\cos x$ gives an upper bound
for $\mathcal U_t(\bar m)$.
By the Cole--Hopf transform,
\[
\begin{aligned}
    \mathcal U_t(\bar m)
    &\leq \frac{\varepsilon^2}{2\kappa_G}
        -2\int_{\X}\log\bigl[\bigl(e^{(T-t)\Delta}
        e^{(\varepsilon/2)\cos(\cdot)}\bigr)(x)\bigr]\bar m(\dd x)\\
    &=\biggl(\frac{1}{2\kappa_G}-\frac{1-e^{-2(T-t)}}{8}\biggr)\varepsilon^2
    +o(\varepsilon^2).
\end{aligned}
\]
The expansion uses $e^{(T-t)\Delta}\cos x=e^{-(T-t)}\cos x$ and invariance
of $\bar m$ under the heat semigroup.
Hence $\mathcal U_t(\bar m)<0$ under the stated condition.

By~\cite[Proposition~3.1]{BrianiCardaliaguetStable},
take an optimal pair $(m^*,a^*)$ from $\bar m$ and its classical adjoint $u$
with the normalized couplings $\delta_m F$ and $\delta_m G$,
so that $a^*=-\partial_xu$.
For $\nu\in\mathcal P(\X)$, let $m^\nu$ be the flow from $\nu$
under the same feedback.
Since $K(m)=-\kappa_K\lvert\langle m,e^{\mathrm i x}\rangle\rvert^2/2$
for $K\in\{F,G\}$, flat concavity gives
\[
\begin{aligned}
    \mathcal U_t(\nu)-\mathcal U_t(\bar m)
    &\leq \int_t^T{\Bigl\langle m_s^\nu-m_s^*,
    \frac12\lvert a_s^*\rvert^2+\delta_m
    F(m_s^*,\cdot)\Bigr\rangle}\dd s
    +\bigl\langle m_T^\nu-m_T^*,\delta_m G(m_T^*,\cdot)\bigr\rangle
    =\langle\nu-\bar m,u_t\rangle,
\end{aligned}
\]
where the equality follows by testing the difference
of the forward equations against $u$.
Taking the right derivative at $\varepsilon=0$ along
$(1-\varepsilon)\bar m+\varepsilon\delta_x$ gives
$0=\delta_m\mathcal U_t(\bar m,x)\leq u_t(x)-\langle\bar m,u_t\rangle$
for every $x$.
A continuous function that is everywhere at least its $\bar m$-mean
is constant, so $\partial_xu_t=0$.

The pairs $(u,m^*)$ and $(0,\bar m)$ solve the MFG system
with the normalized couplings
and the same initial data $(m_t,\partial_xu_t)=(\bar m,0)$.
By Cauchy uniqueness on the
torus~\cite[Proposition~2.1]{BrianiCardaliaguetStable},
they coincide on $[t,T]$.
The stationary flow has cost $0$, contradicting $\mathcal U_t(\bar m)<0$.
\end{proof}

\appendix

\section{A Two-Sided Gronwall-Type Lemma}\label{app:gronwall}

We record the deterministic lemma used
to combine the two backward profile estimates, the forward entropy estimate,
and the coupling bound in the proof of Theorem~\ref{thm:main}.

\begin{lemma}\label{lem:two-sided-gronwall}
Fix $C_0\ge1$ and $\mu,\lambda>0$.
Let $\alpha^\pm,\gamma\in C([0,T];\R_+)$ and $\beta,\delta\in L^1([0,T];\R_+)$.
Assume that, for some $\varepsilon\ge0$ and every $0\le s\le t\le T$,
\begin{equation}\label{eq:gronwall-negative}
    \alpha^-(s)+\int_s^t e^{-\mu(r-s)}\beta(r)\dd r
    \le e^{-\mu(t-s)}\alpha^-(t)
    +\frac{\varepsilon}{\mu}\bigl(1-e^{-\mu(t-s)}\bigr),
\end{equation}
\begin{equation}\label{eq:gronwall-positive}
    \alpha^+(s)\le C_0e^{-\mu(t-s)}\alpha^+(t)
    +C_0\int_s^t e^{-\mu(r-s)}\beta(r)\dd r+C_0\varepsilon,
\end{equation}
\begin{equation}\label{eq:gronwall-forward}
    \gamma(t)\le C_0e^{-\lambda(t-s)}\gamma(s)
    +C_0\int_s^t e^{-\lambda(t-r)}\delta(r)\dd r,
\end{equation}
and
\begin{equation}\label{eq:gronwall-coupling}
    \int_s^t\bigl(\beta(r)+\delta(r)\bigr)\dd r
    \le C_0\bigl(\gamma(s)+\alpha^+(s)+\alpha^-(t)\bigr)+C_0\varepsilon(t-s).
\end{equation}
Then there exist constants $C\ge1$ and $\lambda_*>0$,
depending only on $C_0,\mu,\lambda$, such that, for every $t\in[0,T]$,
\begin{equation}\label{eq:two-sided-gronwall_backward}
\begin{aligned}
    \alpha^+(t)+\alpha^-(t)
    \le{}&C e^{-\mu(T-t)}\bigl(\alpha^+(T)+\alpha^-(T)\bigr)+C\varepsilon,
\end{aligned}
\end{equation}
and
\begin{equation}\label{eq:two-sided-gronwall_forward}
\begin{aligned}
    \gamma(t)
    \le{}&C e^{-\lambda_* t}\gamma(0)
    +C e^{-\mu(T-t)}\bigl(\alpha^+(T)+\alpha^-(T)\bigr)+C\varepsilon.
\end{aligned}
\end{equation}
In particular,
\begin{equation}\label{eq:two-sided-gronwall}
\begin{aligned}
    \alpha^+(t)+\alpha^-(t) + \gamma(t)
    \le{}&C e^{-\lambda_* t}\gamma(0)
    +C e^{-\mu(T-t)}\bigl(\alpha^+(T)+\alpha^-(T)\bigr)+C\varepsilon.
\end{aligned}
\end{equation}
\end{lemma}

\begin{proof}
Throughout the proof, $C$ denotes constants depending only
on $C_0,\mu,\lambda$, which may increase from one occurrence to the next.
Combining \eqref{eq:gronwall-negative} and \eqref{eq:gronwall-positive},
with right endpoint $T$, gives
\[
    \alpha^+(t)+C_0\alpha^-(t)
    \le C_0e^{-\mu(T-t)}\bigl(\alpha^+(T)+\alpha^-(T)\bigr)
    +C_0(1+\mu^{-1})\varepsilon.
\]
Since $C_0\ge1$, we obtain
\begin{equation}\label{eq:gronwall-profile-decay}
    \alpha^+(t)+\alpha^-(t)
    \le C e^{-\mu(T-t)}\bigl(\alpha^+(T)+\alpha^-(T)\bigr)+C\varepsilon.
\end{equation}

We next estimate $\gamma$.
Integrating \eqref{eq:gronwall-forward} over its right endpoint
and applying Fubini's theorem yields
\[
    \int_s^t\gamma(r)\dd r
    \le\frac{C_0}{\lambda}\gamma(s)
    +\frac{C_0}{\lambda}\int_s^t\delta(r)\dd r.
\]
Using \eqref{eq:gronwall-coupling}
and \eqref{eq:gronwall-profile-decay}, we deduce
\begin{equation}\label{eq:gronwall-integrated-entropy}
    \int_s^t\gamma(r)\dd r
    \le C\gamma(s)+C e^{-\mu(T-t)}\bigl(\alpha^+(T)+\alpha^-(T)\bigr)
    +C\varepsilon(1+t-s).
\end{equation}
Moreover, for every $r\in[s,t]$,
applying \eqref{eq:gronwall-forward} and \eqref{eq:gronwall-coupling}
on $[r,t]$, and then using \eqref{eq:gronwall-profile-decay}, gives
\begin{equation}\label{eq:gronwall-local-entropy}
    \gamma(t)\le C\gamma(r)+C e^{-\mu(T-t)}\bigl(\alpha^+(T)+\alpha^-(T)\bigr)
    +C\varepsilon(1+t-s).
\end{equation}
Averaging this inequality over $r\in[s,t]$
and using \eqref{eq:gronwall-integrated-entropy}, we obtain,
whenever $t-s\ge1$,
\[
    \gamma(t)\le\frac{C}{t-s}\gamma(s)
    +C e^{-\mu(T-t)}\bigl(\alpha^+(T)+\alpha^-(T)\bigr)
    +C\varepsilon(1+t-s).
\]
Choose $L\ge1$, depending only on $C_0,\mu,\lambda$,
sufficiently large that $C/L\le1/2$.
Increasing $C$ to absorb the fixed factor $1+L$, we obtain,
whenever $s+L\le T$,
\[
    \gamma(s+L)\le\frac12\gamma(s)
    +C e^{-\mu(T-s-L)}\bigl(\alpha^+(T)+\alpha^-(T)\bigr)+C\varepsilon.
\]
Iteration, together with $\sum_{k\ge0}2^{-k}e^{-\mu kL}\le2$, therefore gives
\[
    \gamma(jL)\le2^{-j}\gamma(0)
    +C e^{-\mu(T-jL)}\bigl(\alpha^+(T)+\alpha^-(T)\bigr)+C\varepsilon
\]
for every integer $j\ge0$ such that $jL\le T$.
For an arbitrary $t\in[0,T]$,
take $j=\lfloor t/L\rfloor$ and apply \eqref{eq:gronwall-local-entropy}
on $[jL,t]$, with $r=jL$.
Since this interval has length less than $L$, and
\[
    2^{-j}\le2e^{-\lambda_* t},\qquad \lambda_*:=\frac{\log2}{L},
\]
we conclude that
\[
    \gamma(t)\le C e^{-\lambda_* t}\gamma(0)
    +C e^{-\mu(T-t)}\bigl(\alpha^+(T)+\alpha^-(T)\bigr)+C\varepsilon.
\]
Combining this estimate with \eqref{eq:gronwall-profile-decay} proves
\eqref{eq:two-sided-gronwall}.
\end{proof}

\section{Technical Proofs}\label{appendix:b}

\subsection{Proofs for Section~\ref{sec:notation}}

\subsubsection{Proof of Lemma~\ref{prop:reference-whole-space}}%
\label{appendix:b1}

\begin{proof}

\textbf{Step~1.}
The bound on the positive parts of the Hessians
in \textnormal{(Hfg-3)} gives uniform semiconcavity
by~\cite[Remark~4.7]{YanLongTime};
condition~\textnormal{(4.48)} then permits the application
of~\cite[Theorem~4.6]{YanLongTime}.
Together with~\cite[Theorems~4.4 and~4.5]{YanLongTime},
this yields deterministic constants $L\geq1$ and $\lambda>0$,
independent of $T$, such that, almost surely,
\begin{equation}\label{eq:reference-u-bounds}
\begin{gathered}
    \lvert\nabla u_t(0)\rvert+\lVert\nabla^2u_t\rVert_\infty\leq L,\qquad
    x\cdot\nabla u_t(x)\geq\lambda\lvert x\rvert^2-L,\\
    (x-y)\cdot(\nabla u_t(x)-\nabla u_t(y))
    \geq\lambda\lvert x-y\rvert^2-L
\end{gathered}
\end{equation}
for every $t\in[0,T]$ and $x,y\in\R^d$.
These estimates apply to \eqref{eq:MFG}
because spatial differentiation removes the additional terms
$F(m_t)$ and $G(m_T)$.
Throughout the proof, $C$ denotes a deterministic constant depending only
on the parameters in the statement.

\textbf{Step~2.}
Set
\begin{equation}\label{eq:reference-translation}
    \nu_t=(x\mapsto x-\sqrt{2\cwn}(W_t-W_0))_\#m_t,
    \qquad
    b_t(x)=\nabla u_t(x+\sqrt{2\cwn}(W_t-W_0)).
\end{equation}
By the distributional It\^o--Wentzell formula~\cite{KrylovItoWentzell},
outside a single null set,
\begin{equation}\label{eq:reference-translated-forward}
    \langle\nu_t,\varphi\rangle-\langle m_0,\varphi\rangle
    =\int_0^t
      {\langle\nu_s,\Delta\varphi-b_s\cdot\nabla\varphi\rangle}\dd s,
    \qquad \varphi\in C_c^\infty(\R^d).
\end{equation}
In particular, $\nu_0=m_0$.
We fix such a path until the end of the proof.
By \eqref{eq:reference-u-bounds},
\begin{equation}\label{eq:reference-drift-bounds}
    \lvert b_t(x)-b_t(y)\rvert\leq L\lvert x-y\rvert,\qquad
    (x-y)\cdot(b_t(x)-b_t(y))\geq\lambda\lvert x-y\rvert^2-L.
\end{equation}
Moreover, $\lvert b_t(0)\rvert\leq L(1+\sqrt{2\cwn}\lvert W_t-W_0\rvert)$
is bounded
on the fixed finite interval.
Taking $y=0$ in \eqref{eq:reference-drift-bounds}
and applying Young's inequality gives
\begin{equation}\label{eq:reference-shifted-confinement}
    x\cdot b_t(x)\geq\frac\lambda2\lvert x\rvert^2-L
    -\frac{1}{2\lambda}\sup_{r\in[0,T]}{\lvert b_r(0)\rvert^2}.
\end{equation}
By \eqref{eq:reference-drift-bounds}
and \eqref{eq:reference-shifted-confinement},
the deterministic case of~\cite[Proposition~3.2]{YanLongTime},
with common-noise coefficient zero,
gives a unique evolution kernel $P_{s,t}$ associated
with $\Delta-b_t\cdot\nabla$.
Uniqueness with initial datum $\nu_s$ gives $\nu_t=\nu_sP_{s,t}$.

Write $C_{\mathrm{LS}}(\nu)$ for the optimal constant in
\begin{equation}\label{eq:reference-LSI-normalization}
    2\cH(\mu\mid\nu)
    \leq C_{\mathrm{LS}}(\nu)\cI(\mu\mid\nu),
\end{equation}
equivalently in $\Ent_\nu(f^2)
\leq2C_{\mathrm{LS}}(\nu)\langle\nu,\lvert\nabla f\rvert^2\rangle$,
where $\Ent_\nu(g)
=\langle\nu,g\log g\rangle-\langle\nu,g\rangle\log\langle\nu,g\rangle$.
For the operator $\Delta-b_t\cdot\nabla$,
\eqref{eq:reference-drift-bounds} gives
\begin{equation}\label{eq:reference-curvature}
    \lVert\nabla^2f\rVert_{\HS}^2
    +\nabla f\cdot Db_t\,\nabla f\geq-L\lvert\nabla f\rvert^2.
\end{equation}
Since the diffusion matrix is independent of time,
\eqref{eq:reference-curvature} verifies condition~\textnormal{(9)}
of~\cite{ColletMalrieuLSI} with curvature lower bound $-L$.
Consequently, \cite[Corollary~3.11 and Theorem~4.1]{ColletMalrieuLSI},
in the normalization \eqref{eq:reference-LSI-normalization}, give
\begin{align}
    \sup_x C_{\mathrm{LS}}(P_{s,t}(x,\cdot))
    &\leq2\int_s^t e^{2L(t-r)}\dd r
    =\frac{e^{2L(t-s)}-1}{L},
    \label{eq:reference-kernel-LSI}\\
    C_{\mathrm{LS}}(\nu_t)
    &\leq\frac{e^{2Lt}}{\rho_*}
    +\frac{e^{2Lt}-1}{L}.
    \label{eq:reference-initial-LSI}
\end{align}
The results of~\cite{ColletMalrieuLSI} are formulated
for smooth coefficients.
They apply here because the coefficient time derivatives occurring
in the proof of~\cite[Lemma~3.8]{ColletMalrieuLSI}
concern only the diffusion matrix,
so the time derivative of the drift is not needed.

\textbf{Step~3.}
Choose $0<a<\min(\lambda,\rho_*)/8$ and set for $\beta\in\{a,2a\}$
\[
    M_\beta(t)=\iint e^{\beta\lvert x-y\rvert^2}
    \nu_t(\dd x)\nu_t(\dd y).
\]
Since $\nu_0=m_0$, tensorization of \eqref{eq:whole-space-initial-LSI}
and the Herbst argument~\cite[Proposition~5.4.1]{BGLMarkov},
applied to $(x,y)\mapsto\ell\cdot(x-y)$, give
\begin{equation}\label{eq:reference-herbst}
    \iint e^{\ell\cdot(x-y)}
    \nu_0(\dd x)\nu_0(\dd y)
    \leq e^{\lvert\ell\rvert^2/\rho_*},
    \qquad \ell\in\R^d.
\end{equation}
Indeed, this linear function has zero mean under $\nu_0\otimes\nu_0$
and squared gradient $2\lvert\ell\rvert^2$.
Using \eqref{eq:reference-herbst},
the Gaussian integral formula and Tonelli's theorem, we obtain
\begin{equation}\label{eq:reference-initial-pair-moment}
\begin{aligned}
    M_\beta(0)
    &=\frac{1}{(2\pi)^{d/2}}\int_{\R^d}e^{-\lvert z\rvert^2/2}
      \biggl(\iint e^{\sqrt{2\beta}\,z\cdot(x-y)}
      \nu_0(\dd x)\nu_0(\dd y)\biggr)\dd z\\
    &\leq\frac{1}{(2\pi)^{d/2}}\int_{\R^d}
      e^{-(1-4\beta/\rho_*)\lvert z\rvert^2/2}\dd z
    =(1-4\beta/\rho_*)^{-d/2}.
\end{aligned}
\end{equation}
Our choice of $a$ ensures that the right-hand side
of \eqref{eq:reference-initial-pair-moment} is finite
for both $\beta=a$ and $\beta=2a$.
Let
\[
    \mathcal L_t:=\Delta_x+\Delta_y-b_t(x)\cdot\nabla_x-b_t(y)\cdot\nabla_y
\]
be the generator of the product of two copies
of \eqref{eq:reference-translated-forward}.
By \eqref{eq:reference-drift-bounds},
\begin{equation}\label{eq:reference-pair-generator}
\begin{aligned}
    \mathcal L_t e^{\beta\lvert x-y\rvert^2}
    &=\bigl(4\beta d+8\beta^2\lvert x-y\rvert^2
      -2\beta(x-y)\cdot(b_t(x)-b_t(y))\bigr)
      e^{\beta\lvert x-y\rvert^2}\\
    &\leq(4\beta d+2\beta L)e^{\beta\lvert x-y\rvert^2}
      -(2\lambda-8\beta)\beta\lvert x-y\rvert^2e^{\beta\lvert x-y\rvert^2}.
\end{aligned}
\end{equation}
We first justify testing against $e^{\beta\lvert x-y\rvert^2}$.
For $R\geq1$, let $\theta_R(s)=Rs/(R+s)$, $s\geq0$.
Then $\theta_R(s)\uparrow s$, $0\leq\theta_R'\leq1$, $\theta_R''\leq0$,
and $s\theta_R'(s)\leq\theta_R(s)$.
The chain rule gives
\begin{equation}\label{eq:reference-truncated-pair-generator}
\begin{aligned}
    \mathcal L_t\bigl[\theta_R(e^{\beta\lvert x-y\rvert^2})\bigr]
    &=\theta_R'(e^{\beta\lvert x-y\rvert^2})
      \mathcal L_t e^{\beta\lvert x-y\rvert^2}
    +8\beta^2\lvert x-y\rvert^2e^{2\beta\lvert x-y\rvert^2}
      \theta_R''(e^{\beta\lvert x-y\rvert^2}).
\end{aligned}
\end{equation}
For $\beta=2a$, we have $2\lambda-16a>0$,
so \eqref{eq:reference-pair-generator}
and \eqref{eq:reference-truncated-pair-generator} imply
\begin{equation}\label{eq:reference-truncated-pair-growth}
    \mathcal L_t[\theta_R(e^{2a\lvert x-y\rvert^2})]
    \leq(8ad+4aL)\theta_R(e^{2a\lvert x-y\rvert^2}).
\end{equation}
These bounded tests are admissible by spatial cutoff,
using the linear growth of $b_t$ and the finite second moments of $\nu_t$.
Testing the product equation
and using \eqref{eq:reference-truncated-pair-growth},
applying Gronwall's inequality,
and then letting $R\to\infty$ by monotone convergence yields
\begin{equation}\label{eq:reference-double-pair-moment}
    M_{2a}(t)\leq e^{(8ad+4aL)t}M_{2a}(0),
    \qquad t\in[0,T].
\end{equation}
In particular, \eqref{eq:reference-double-pair-moment} gives
$\int_0^T M_{2a}(t)\dd t<\infty$.
To pass to the limit at exponent $a$,
note that $s^2\lvert\theta_R''(s)\rvert\leq2s$
and $\lvert b_t(x)-b_t(y)\rvert\leq L\lvert x-y\rvert$.
Using \eqref{eq:reference-truncated-pair-generator},
we obtain, uniformly in $R$,
\begin{equation}\label{eq:reference-pair-domination}
    \bigl\lvert\mathcal L_t
      \bigl[\theta_R(e^{a\lvert x-y\rvert^2})\bigr]\bigr\rvert
    \leq C(1+\lvert x-y\rvert^2)e^{a\lvert x-y\rvert^2}
    \leq Ce^{2a\lvert x-y\rvert^2}.
\end{equation}
By \eqref{eq:reference-double-pair-moment}
and \eqref{eq:reference-pair-domination},
dominated convergence in the time-integrated weak equation shows
that $M_a$ is absolutely continuous.
Applying \eqref{eq:reference-pair-generator} with $\beta=a$, we obtain,
for almost every $t$,
\begin{equation}\label{eq:reference-pair-moment-derivative}
\begin{aligned}
    M_a'(t)
    &=\iint\mathcal L_t e^{a\lvert x-y\rvert^2}
      \nu_t(\dd x)\nu_t(\dd y)\\
    &\leq(4ad+2aL)M_a(t)
      -(2\lambda-8a)\iint a\lvert x-y\rvert^2e^{a\lvert x-y\rvert^2}
      \nu_t(\dd x)\nu_t(\dd y).
\end{aligned}
\end{equation}
Since $\nu_t\otimes\nu_t$ is a probability measure,
Jensen's inequality for the convex function $s\mapsto s\log s$ gives
\begin{equation}\label{eq:reference-pair-jensen}
\begin{aligned}
    \iint a\lvert x-y\rvert^2e^{a\lvert x-y\rvert^2}\nu_t(\dd x)\nu_t(\dd y)
    &=\iint e^{a\lvert x-y\rvert^2}\log(e^{a\lvert x-y\rvert^2})
      \nu_t(\dd x)\nu_t(\dd y)
    \geq M_a(t)\log M_a(t).
\end{aligned}
\end{equation}
Combining \eqref{eq:reference-pair-moment-derivative}
with \eqref{eq:reference-pair-jensen} and dividing by $M_a(t)\geq1$, we obtain
\begin{equation}\label{eq:reference-pair-log-ode}
    \frac{\dd}{\dd t}\log M_a(t)
    +(2\lambda-8a)\log M_a(t)\leq4ad+2aL.
\end{equation}
Multiplying \eqref{eq:reference-pair-log-ode} by $e^{(2\lambda-8a)t}$
and integrating give
\begin{equation}\label{eq:reference-pair-log-bound}
    \log M_a(t)\leq
    e^{-(2\lambda-8a)t}\log M_a(0)
    +\frac{4ad+2aL}{2\lambda-8a}
      \bigl(1-e^{-(2\lambda-8a)t}\bigr).
\end{equation}
Combining \eqref{eq:reference-pair-log-bound}
with \eqref{eq:reference-initial-pair-moment}, we conclude that
\begin{equation}\label{eq:reference-uniform-pair-moment}
    \sup_{t\in[0,T]}M_a(t)
    \leq\max\biggl\{(1-4a/\rho_*)^{-d/2},
    \exp\biggl(\frac{4ad+2aL}{2\lambda-8a}\biggr)\biggr\},
\end{equation}
which is deterministic and independent of $T$ and the realization.

\textbf{Step~4.}
By \eqref{eq:reference-drift-bounds},
the assumptions \textnormal{(A1)--(A4)} in~\cite{WangHarnack} hold,
since the diffusion coefficient is constant,
its spatial difference vanishes and the power $p=2$ is admissible.
Applying~\cite[Theorem~1.1(2)]{WangHarnack}
on $[r,r+1]$ gives a constant $c=c(L)>0$ such that
\begin{equation}\label{eq:reference-unit-harnack}
    (P_{r,r+1}f(\xi))^2
    \leq e^{c\lvert\xi-\eta\rvert^2}P_{r,r+1}(f^2)(\eta)
\end{equation}
for bounded nonnegative Borel $f$.
The constant does not involve $b_t(0)$ and hence does not depend
on the fixed common-noise path.
Now fix $s$ and $\tau>1$ with $s+\tau\leq T$, and put $r=s+\tau-1$.
We extend \eqref{eq:reference-unit-harnack} by the maximum principle
for the logarithmically transformed backward equations.
First let $f\in C_b^\infty(\R^d)$ with $\inf f>0$, and set,
for $0\leq\theta\leq\tau-1$,
\[
    F_\theta=\log P_{r-\theta,s+\tau}f,
    \qquad G_\theta=\log P_{r-\theta,s+\tau}(f^2).
\]
These functions are bounded classical solutions of the HJB equations
\begin{equation}\label{eq:reference-kernel-hjb}
\begin{aligned}
    \partial_\theta F_\theta
    &=\Delta F_\theta-b_{r-\theta}\cdot\nabla F_\theta
      +\lvert\nabla F_\theta\rvert^2,\\
    \partial_\theta G_\theta
    &=\Delta G_\theta-b_{r-\theta}\cdot\nabla G_\theta
      +\lvert\nabla G_\theta\rvert^2.
\end{aligned}
\end{equation}
Define
\begin{equation}\label{eq:reference-harnack-barrier}
    \Phi_\theta(x,y)=c e^{-2\lambda\theta}\lvert x-y\rvert^2
    +\frac{cL}{\lambda}(1-e^{-2\lambda\theta}).
\end{equation}
By \eqref{eq:reference-unit-harnack}, $2F_0(x)-G_0(y)\leq\Phi_0(x,y)$.
We claim that
\begin{equation}\label{eq:reference-hjb-comparison}
    2F_\theta(x)-G_\theta(y)\leq\Phi_\theta(x,y),
    \qquad 0\leq\theta\leq\tau-1.
\end{equation}
To justify the maximum principle on the whole space, choose
\begin{equation}\label{eq:reference-localization-constant}
    K>4d+2L+10+2\sup_{q\in[s,r]}{\lvert b_q(0)\rvert^2}
\end{equation}
and, for $0<\varepsilon<e^{-K(\tau-1)}$, consider
\[
    \Psi_\varepsilon(\theta,x,y)
    =2F_\theta(x)-G_\theta(y)-\Phi_\theta(x,y)
     -\varepsilon e^{K\theta}(1+\lvert x\rvert^2+\lvert y\rvert^2).
\]
Since $F$ and $G$ are bounded,
$\Psi_\varepsilon$ tends to $-\infty$
as $\lvert x\rvert+\lvert y\rvert\to\infty$,
uniformly in $\theta$, and it is strictly negative at $\theta=0$.
If it were positive somewhere,
it would attain a positive maximum at a point with $\theta>0$.
At this point, write $q=r-\theta$, $\delta=\varepsilon e^{K\theta}\leq1$,
and $p=c e^{-2\lambda\theta}(x-y)$.
The first and second derivative conditions give
\begin{equation}\label{eq:reference-maximum-derivatives}
    \nabla F_\theta(x)=p+\delta x,\qquad
    \nabla G_\theta(y)=2p-2\delta y,\qquad
    2\Delta F_\theta(x)-\Delta G_\theta(y)\leq4d\delta.
\end{equation}
Using \eqref{eq:reference-drift-bounds}
and \eqref{eq:reference-harnack-barrier}, we obtain
\begin{equation}\label{eq:reference-maximum-drift}
    -2(b_q(x)-b_q(y))\cdot p
    \leq-2\lambda c e^{-2\lambda\theta}\lvert x-y\rvert^2
         +2Lc e^{-2\lambda\theta}
    =\partial_\theta\Phi_\theta(x,y),
\end{equation}
while the quadratic terms satisfy
\begin{equation}\label{eq:reference-maximum-quadratic}
\begin{aligned}
    2\lvert p+\delta x\rvert^2-\lvert2p-2\delta y\rvert^2
    &=-2\lvert p-\delta(x+2y)\rvert^2+4\delta^2\lvert x+y\rvert^2
    \leq8\delta^2(\lvert x\rvert^2+\lvert y\rvert^2).
\end{aligned}
\end{equation}
Combining \eqref{eq:reference-kernel-hjb}
with \eqref{eq:reference-maximum-derivatives},
\eqref{eq:reference-maximum-drift} and \eqref{eq:reference-maximum-quadratic},
the time derivative condition at the maximum yields
\begin{equation}\label{eq:reference-maximum-contradiction}
\begin{aligned}
    0\leq\partial_\theta\Psi_\varepsilon
    &\leq4d\delta
       -2\delta\bigl(x\cdot b_q(x)+y\cdot b_q(y)\bigr)
       +8\delta^2(\lvert x\rvert^2+\lvert y\rvert^2)
       -K\delta(1+\lvert x\rvert^2+\lvert y\rvert^2)\\
    &\leq\delta\bigl[4d+2\lvert b_q(0)\rvert^2
       +(2L+9)(\lvert x\rvert^2+\lvert y\rvert^2)
       -K(1+\lvert x\rvert^2+\lvert y\rvert^2)\bigr]<0.
\end{aligned}
\end{equation}
Here we used $-2x\cdot b_q(x)\leq(2L+1)\lvert x\rvert^2+\lvert b_q(0)\rvert^2$,
which follows from \eqref{eq:reference-drift-bounds},
together with $\delta\leq1$ and \eqref{eq:reference-localization-constant}.
The contradiction in \eqref{eq:reference-maximum-contradiction} proves
$\Psi_\varepsilon\leq0$.
Letting $\varepsilon\downarrow0$ proves \eqref{eq:reference-hjb-comparison}.
Although $K$ may depend on the fixed common-noise path,
it disappears in this limit.
Taking $\theta=\tau-1$ in \eqref{eq:reference-hjb-comparison}
and using \eqref{eq:reference-harnack-barrier}, we obtain
\begin{equation}\label{eq:reference-long-harnack}
\begin{aligned}
    (P_{s,s+\tau}f(x))^2
    &\leq e^{\Phi_{\tau-1}(x,y)}P_{s,s+\tau}(f^2)(y)
    \leq\exp\bigl(
       c e^{-2\lambda(\tau-1)}\lvert x-y\rvert^2+cL/\lambda
       \bigr)P_{s,s+\tau}(f^2)(y).
\end{aligned}
\end{equation}
For the duality argument, it suffices to use compactly supported smooth tests.
Applying \eqref{eq:reference-long-harnack} to $(f^2+\varepsilon^2)^{1/2}$,
using positivity of $P_{s,s+\tau}$ and letting $\varepsilon\downarrow0$, gives
\begin{equation}\label{eq:reference-smooth-harnack}
    \lvert P_{s,s+\tau}f(x)\rvert^2
    \leq e^{\Phi_{\tau-1}(x,y)}P_{s,s+\tau}(f^2)(y),
    \qquad f\in C_c^\infty(\R^d).
\end{equation}
For $\tau=1$, \eqref{eq:reference-smooth-harnack} follows directly
from \eqref{eq:reference-unit-harnack}.
For fixed $x,y$, \eqref{eq:reference-smooth-harnack} and density
of $C_c^\infty(\R^d)$ in $L^2(P_{s,s+\tau}(y,\cdot))$ show
that $f\mapsto P_{s,s+\tau}f(x)$ extends to a bounded linear functional
on this space, with norm at most $e^{\Phi_{\tau-1}(x,y)/2}$.
By the Riesz representation theorem,
there is $g\in L^2(P_{s,s+\tau}(y,\cdot))$ such that
\begin{equation}\label{eq:reference-riesz}
    P_{s,s+\tau}f(x)=\int f(z)g(z)P_{s,s+\tau}(y,\dd z),
    \qquad f\in C_c^\infty(\R^d).
\end{equation}
Since $g\in L^1(P_{s,s+\tau}(y,\cdot))$
and compactly supported smooth tests determine finite Radon measures,
\eqref{eq:reference-riesz} gives
$P_{s,s+\tau}(x,\dd z)=g(z)P_{s,s+\tau}(y,\dd z)$.
In particular, $P_{s,s+\tau}(x,\cdot)\ll P_{s,s+\tau}(y,\cdot)$
and $g$ is its Radon--Nikodym derivative.
The $L^2$ dual norm identity,
density of $C_c^\infty(\R^d)$
and \eqref{eq:reference-smooth-harnack} therefore yield
\begin{equation}\label{eq:reference-kernel-chi-square}
\begin{aligned}
    1+\chi^2(P_{s,s+\tau}(x,\cdot)\mid P_{s,s+\tau}(y,\cdot))
    &=\int g(z)^2P_{s,s+\tau}(y,\dd z)\\
    &=\sup_{\substack{f\in C_c^\infty(\R^d)\\
                     P_{s,s+\tau}(f^2)(y)>0}}
      \frac{\lvert P_{s,s+\tau}f(x)\rvert^2}{P_{s,s+\tau}(f^2)(y)}
    \leq e^{\Phi_{\tau-1}(x,y)}\\
    &\leq\exp\bigl(
       c e^{-2\lambda(\tau-1)}\lvert x-y\rvert^2+cL/\lambda
       \bigr),
\end{aligned}
\end{equation}
where $1+\chi^2(\nu\mid\nu')=\int(\dd\nu/\dd\nu')^2\dd\nu'$.

\textbf{Step~5.}
Choose $\tau\geq1$, depending only on $a,c,\lambda$,
such that $2c e^{-2\lambda(\tau-1)}\leq a$.
Squaring and integrating \eqref{eq:reference-kernel-chi-square},
and using \eqref{eq:reference-uniform-pair-moment}, gives,
whenever $0\leq s\leq T-\tau$,
\begin{equation}\label{eq:reference-averaged-chi-square}
    \iint\bigl(1+\chi^2(P_{s,s+\tau}(x,\cdot)
    \mid P_{s,s+\tau}(y,\cdot))\bigr)^2
    \nu_s(\dd x)\nu_s(\dd y)
    \leq e^{2cL/\lambda}M_a(s)\leq C.
\end{equation}
Moreover, \eqref{eq:reference-kernel-LSI} gives
\begin{equation}\label{eq:reference-fixed-interval-LSI}
    \sup_x C_{\mathrm{LS}}(P_{s,s+\tau}(x,\cdot))
    \leq\frac{e^{2L\tau}-1}{L}\leq C.
\end{equation}
Apply~\cite[Theorem~1(2)]{CCNMixtures} with mixing measure $\nu_s$,
kernel $P_{s,s+\tau}$, squared gradient $\lvert\nabla f\rvert^2$, and $p=2$.
The bounds \eqref{eq:reference-averaged-chi-square}
and \eqref{eq:reference-fixed-interval-LSI} verify its hypotheses
with constants independent of $s,T$ and the common-noise path.
Since $\nu_sP_{s,s+\tau}=\nu_{s+\tau}$, we obtain
\begin{equation}\label{eq:reference-mixture-LSI}
    C_{\mathrm{LS}}(\nu_{s+\tau})\leq C.
\end{equation}
For $t\leq\tau$, use \eqref{eq:reference-initial-LSI}, while for $t\geq\tau$,
take $s=t-\tau$ in \eqref{eq:reference-mixture-LSI}.
Thus there is a deterministic $C\geq1$,
independent of $T$ and the common-noise path, such that
\begin{equation}\label{eq:reference-uniform-LSI}
    \sup_{t\in[0,T]}C_{\mathrm{LS}}(\nu_t)\leq C.
\end{equation}
Set $\rho_0=C^{-1}$, with $C$ as in \eqref{eq:reference-uniform-LSI}.
Translation preserves entropy and Fisher information,
so \eqref{eq:reference-translation} transfers \eqref{eq:reference-uniform-LSI}
to $m_t$.

Estimate \eqref{eq:reference-u-bounds} gives the finite-horizon gradient
and Hessian bounds and the uniform lower Hessian bound with $C_0^-=L$.
The logarithmic Sobolev inequality \eqref{eq:reference-uniform-LSI}
gives the remaining uniform condition,
and the moment condition is \eqref{eq:whole-space-initial-moment}.
Thus Assumption~\ref{ass:reference} holds
with deterministic $\rho_0$ and $C_0^-$ independent of $N$ and $T$.
\end{proof}

\subsubsection{Proof of Lemma~\ref{prop:flat-convex-verification}}%
\label{appendix:b11}

\begin{proof}
Fix $K\in\{F,G\}$.
Since $K$ is bounded from below,
$K^N(\xN)=NK(\mu_{\xN})$ is bounded from below for each $N$.
The regularity in Assumption~\ref{ass:flat-convex-regularity}
and the empirical-measure chain rule give $K^N\in C^2(\X^N)$ and
\[
    \nabla_{ij}^2K^N(\xN)=\mathbf1_{\{i=j\}}D_xD_mK(\mu_{\xN},x_i)
    +\frac1N D_{mm}^2K(\mu_{\xN},x_i,x_j).
\]
For $h=(h_1,\dots,h_N)\in\R^{dN}$,
the Cauchy--Schwarz inequality
$(\sum_i{\lvert h_i\rvert})^2\leq N\lvert h\rvert^2$ gives
\[
    \bigl\lvert\nabla^2K^N(\xN)[h,h]\bigr\rvert
    \leq\sup_{m,x}{\lvert D_xD_mK(m,x)\rvert}\,\lvert h\rvert^2
    +\frac1N\sup_{m,x,y}{\lvert D_{mm}^2K(m,x,y)\rvert}
    \Bigl(\sum_{i=1}^N{\lvert h_i\rvert}\Bigr)^{\!2}
    \leq L_K\lvert h\rvert^2.
\]
Hence $\lVert\nabla^2K^N\rVert_{\op}\leq L_K$, uniformly in $N$.
Thus Assumption~\ref{ass:regularity_on_NC} holds with the stated $C_0^+$.

Flat convexity gives $B_K^N(\xN,m)\geq0$.
The second-order flat Taylor formula yields
\[
    B_K^N(\xN,m)
    =N\int_0^1(1-s)\iint_{\X\times\X}\delta_{mm}^2K((1-s)m+s\mu_{\xN},x,y)
    (\mu_{\xN}-m)(\dd x)(\mu_{\xN}-m)(\dd y)\dd s.
\]
Since the total variation mass of $\mu_{\xN}-m$ is at most $2$, we obtain
\[
    0\leq B_K^N(\xN,m)\leq2N\lVert\delta_{mm}^2K\rVert_\infty.
\]
This bound is uniform in $m$,
so the growth condition \eqref{eq:remainder_negative}
in Assumption~\ref{ass:energy-bound} holds with $p_K(N,T)=0$
for any reference flow.
Since $B_F^N\geq0$, the lower energy bound in \eqref{eq:energy-bound} holds
with $\eta_0=1$ and $\Delta_F^-=0$.

We next establish the uniform mean bound.
Fix $m\in\mathcal P_2(\X)$.
Since the centered linear term integrates to zero,
flat convexity at $\mu_{\xN}$ and symmetry of the product measure give
\[
\begin{aligned}
    0\leq\bigl\langle m^{\otimes N},B_K^N(\cdot,m)\bigr\rangle
    &=N\biggl(\inteN K(\mu_{\xN})\,m^{\otimes N}(\dd\xN)-K(m)\biggr)\\
    &\leq N\int_{\X^{N+1}}
    \bigl[\delta_mK(\mu_{\xN},x_1)-\delta_mK(\mu_{\xN},y)\bigr]
    m^{\otimes N}(\dd\xN)m(\dd y).
\end{aligned}
\]
Exchanging $x_1$ and $y$ and averaging, we can rewrite the last expression as
\[
    \frac N2\int_{\X^{N+1}}
    {\bigl\langle\delta_{x_1}-\delta_y,
    \delta_mK(\mu_{\xN},\cdot)
    -\delta_mK(\mu_{(y,x_2,\dots,x_N)},\cdot)\bigr\rangle}
    m^{\otimes N}(\dd\xN)m(\dd y).
\]
The two empirical measures differ by $N^{-1}(\delta_{x_1}-\delta_y)$.
Hence the bound on the second flat derivative implies
\[
    \bigl\lvert\bigl\langle\delta_{x_1}-\delta_y,
    \delta_mK(\mu_{\xN},\cdot)
    -\delta_mK(\mu_{(y,x_2,\dots,x_N)},\cdot)\bigr\rangle\bigr\rvert
    \leq\frac4N\lVert\delta_{mm}^2K\rVert_\infty.
\]
Consequently, for every $m\in\mathcal P_2(\X)$,
\begin{equation}\label{eq:flat-convex-remainder-bounds}
    0\leq\langle m^{\otimes N},B_K^N(\cdot,m)\rangle
        \leq2\lVert\delta_{mm}^2K\rVert_\infty.
\end{equation}

We next prove the upper energy bound. The spatial derivative bounds give
\[
    \nabla^2B_K^N(\xN,m)=\nabla^2K^N(\xN)
    -\diag\bigl(D_xD_mK(m,x_1),\dots,D_xD_mK(m,x_N)\bigr)
    \leq2L_KI_{dN}.
\]
Applying this semiconcavity inequality at $\xN-\nabla B_K^N(\xN,m)/(2L_K)$
and using $B_K^N\geq0$ gives
\[
    \lvert\nabla B_K^N(\xN,m)\rvert^2\leq4L_KB_K^N(\xN,m).
\]
On the torus, apply this argument to the periodic lift.
The gradient bound makes $\sqrt{B_K^N(\cdot,m_t)}$ $\sqrt{L_K}$-Lipschitz.
For $\nu\in\mathcal P_2(\X^N)$,
integrating against an optimal coupling
and applying Minkowski's inequality gives
\[
\begin{aligned}
    \sqrt{\langle\nu,B_K^N(\cdot,m_t)\rangle}
    &\leq\sqrt{\langle m_t^{\otimes N},B_K^N(\cdot,m_t)\rangle}
        +\sqrt{L_K}\,\mathbf d_2(\nu,m_t^{\otimes N}).
\end{aligned}
\]
Squaring and applying Talagrand's inequality yields
\begin{equation}\label{eq:flat-convex-energy-upper}
\begin{aligned}
    \langle\nu,B_K^N(\cdot,m_t)\rangle
    &\leq2\langle m_t^{\otimes N},B_K^N(\cdot,m_t)\rangle
        +2L_K\mathbf d_2(\nu,m_t^{\otimes N})^2\\
    &\leq\frac{4L_K}{\rho_0}\cH(\nu\mid m_t^{\otimes N})
        +4\lVert\delta_{mm}^2K\rVert_\infty.
\end{aligned}
\end{equation}
Taking $K=F$ proves \eqref{eq:energy-bound}
with the stated $M_0$ and $\Delta_F^+$.

\end{proof}

\subsection{Proofs for Section~\ref{sec:preliminaries}}

\subsubsection{Proof of Lemma~\ref{lem.growth_speed}}%
\label{appendix:b2}

\begin{proof}
We first consider $\X=\R^d$.
The lower bounds and semiconcavity assumptions on the costs imply that,
for some $C_N\geq1$,
\[
    -C_N\leq F^N(\xN)\leq C_Nw_2(\xN),\qquad
    -C_N\leq G^N(\xN)\leq C_Nw_2(\xN).
\]
Indeed, applying the semiconcavity inequality at the origin bounds each cost
from above by an affine function plus a quadratic term,
which is bounded by a constant times $w_2$.

The particle HJB equation in \eqref{eq:particle-HJB} reads
\[
    -\partial_tu_t^N-\Delta u_t^N
    -\sigma\sum_{i,j\in[N]}\Trace\nabla_{ij}^2u_t^N
    +\frac12\lvert\nabla u_t^N\rvert^2=F^N,\qquad u_T^N=G^N.
\]
Consider the barriers
\[
\begin{aligned}
    \underline u_t(\xN)&:=-C_N(1+T-t),\\
    \overline u_t(\xN)&:=C_N\bigl[(1+T-t)w_2(\xN)
    +dN(1+\sigma)\bigl(2(T-t)+(T-t)^2\bigr)\bigr].
\end{aligned}
\]
The lower barrier is spatially constant
and satisfies $-\partial_t\underline u_t=-C_N\leq F^N$.
Since
\[
    \Delta w_2+\sigma\sum_{i,j\in[N]}\Trace\nabla_{ij}^2w_2=2dN(1+\sigma),
\]
a direct calculation gives
\[
    -\partial_t\overline u_t-\Delta\overline u_t
    -\sigma\sum_{i,j\in[N]}\Trace\nabla_{ij}^2\overline u_t
    =C_Nw_2\geq F^N.
\]
The Hamiltonian term is nonnegative, so $\overline u$ is a supersolution.
Moreover,
\[
    \underline u_T=-C_N\leq G^N\leq C_Nw_2=\overline u_T.
\]
The comparison argument for polynomially growing costs in the proof
of~\cite[Proposition~4.3]{YanLongTime} therefore yields
$\underline u\leq u^N\leq\overline u$.
The additional common-noise operator is a constant-coefficient nonnegative
second-order operator, and the calculation above accounts for its contribution
to the upper barrier.
Consequently,
\[
    -C_N(1+T-t)\leq u_t^N(\xN)
    \leq C_N\bigl[(1+T-t)w_2(\xN)
    +dN(1+\sigma)\bigl(2(T-t)+(T-t)^2\bigr)\bigr],
\]
which proves \eqref{eq:value-function-growth} on $\R^{dN}$.
On $\T^{dN}$, the costs are bounded.
Choosing $C_N$ such that $\lvert F^N\rvert+\lvert G^N\rvert\leq C_N$,
comparison with the spatially constant barriers $\pm C_N(1+T-t)$
gives \eqref{eq:value-function-growth}, since $w_2=1$ on the torus.

Finally, Lemma~\ref{lem:uniform-semiconcavity} gives
$\nabla^2u_t^N\leq C_0^+ I_{dN}$.
Applying the semiconcavity inequality with constant $1+C_0^+$
and using the lower bound in \eqref{eq:value-function-growth}, we obtain
\[
    -C_{N,T}
    \leq u_t^N\biggl(\xN-\frac{\nabla u_t^N(\xN)}{1+C_0^+}\biggr)
    \leq u_t^N(\xN)-\frac{\lvert\nabla u_t^N(\xN)\rvert^2}{2(1+C_0^+)}.
\]
On the torus, this calculation is applied to the periodic lift.
Hence, increasing $C_{N,T}$ if necessary,
\[
    \lvert\nabla u_t^N(\xN)\rvert^2
    \leq2(1+C_0^+)\bigl(u_t^N(\xN)+C_{N,T}\bigr)
    \leq C_{N,T}w_2(\xN).
\]
Since $w_1^2=w_2$, this proves \eqref{eq:value-function-gradient-growth}.
\end{proof}

\subsubsection{Proof of Lemma~\ref{lem:log-laplace-flow}}%
\label{appendix:b21}

\begin{proof}
Write $\Lambda_t:=\varLambda(z_t; \nu_t)$.
We prove the result for $\X=\R^d$, with $n=dN$
and $w_p(x)=(1+\lvert x\rvert^2)^{p/2}$.
On the torus, the cutoff and spatial tail arguments can be omitted.

\textbf{Step~1.} For
\(j\geq1\), define
\[
    z^j:=z*\rho_{1/j},\qquad
    \zeta^j:=\zeta*\rho_{1/j},
    \qquad
    F^j
    :=
    A*\rho_{1/j}
    +(V\cdot\nabla z)*\rho_{1/j}
    -V\cdot\nabla z^j.
\]
By~\cite[Definition~3.5]{YanLongTime}, the convolution of
\eqref{eq:backward_equation} gives
\begin{equation}\label{eq:mollified-backward-equation}
\begin{aligned}
    \dd z_t^j
    ={}&
    \biggl[
        -\Delta z_t^j
        +V_t\cdot\nabla z_t^j
        +F_t^j
        -\frac12\sum_{i=1}^d(S_t^i\cdot\nabla )^2z_t^j
        -\sum_{i=1}^dS_t^i\cdot\nabla \zeta_t^{j,i}
    \biggr]\dd t
    +\zeta_t^j\cdot \dd W_t.
\end{aligned}
\end{equation}
Moreover, almost surely,
\[
    z^j\longrightarrow z
    \quad\text{in }\;
    C\bigl([0,T];C^1_{\mathrm{loc}}(\R^n)\bigr),
    \qquad
    F^j\longrightarrow A
    \quad\text{locally uniformly}.
\]
Fix \(a\in(\alpha,q)\). The growth assumptions and the standard
estimates for convolution with polynomial weights imply, uniformly in
\(j\),
\begin{equation}\label{eq:mollified-growth-log-laplace}
    (z_t^j(x))_+\leq C_a+a w_p(x) ,
    \qquad
    \lvert F_t^j(x)\rvert+\lvert\nabla z_t^j(x)\rvert^2+\lvert V_t(x)\rvert^2
    \leq C_a w_p(x) .
\end{equation}

Choose \(\eta\in C_c^\infty(\R^n)\) such that
\[
    0\leq\eta\leq1,\qquad
    \eta=1\ \text{on }B_1,\qquad
    \eta=0\ \text{on }\R^n\setminus B_2,
\]
and set
\[
    \eta_j(x):=\eta(x/j),\qquad
    \chi_j:=\eta_j^2.
\]
Define
\[
    H_t^{j,i}:=\zeta_t^{j,i}+S_t^i\cdot\nabla z_t^j,
    \qquad i=1,\dots,d.
\]
On \(\{\chi_j>0\}\), set
\[
    G_t^{j,i}
    :=
    H_t^{j,i}+\frac{S_t^i\cdot\nabla \chi_j}{\chi_j}.
\]
The products involving \(G^j\) are extended to \(\{\chi_j=0\}\) by
\[
    \chi_jG_t^{j,i}
    :=
    \chi_jH_t^{j,i}+S_t^i\cdot\nabla \chi_j
\]
and
\[
    \chi_j\lvert G_t^j\rvert^2
    :=
    \chi_j\lvert H_t^j\rvert^2
    +2\sum_{i=1}^dH_t^{j,i}S_t^i\cdot\nabla \chi_j
    +\sum_{i=1}^d\frac{\lvert S_t^i\cdot\nabla \chi_j\rvert^2}{\chi_j},
\]
where the last quotient is set equal to zero on \(\{\chi_j=0\}\).
This convention is well defined since
\[
    \frac{\lvert S_t^i\cdot\nabla \chi_j\rvert^2}{\chi_j}
    =
    4\lvert S_t^i\cdot\nabla \eta_j\rvert^2
    \quad\text{on }\{\chi_j>0\}.
\]
Finally, set
\[
\begin{aligned}
    r_t^j
    :={}&
    \Delta\chi_j
    +(2\nabla z_t^j-V_t)\cdot\nabla\chi_j  +
    \frac12\sum_{i=1}^d
    \biggl(
        (S_t^i\cdot\nabla )^2\chi_j
        -\frac{\lvert S_t^i\cdot\nabla \chi_j\rvert^2}{\chi_j}
    \biggr).
\end{aligned}
\]

For each fixed \(x\), Itô's formula applied to
\(e^{z_t^j(x)}\) yields
\[
\begin{aligned}
    \dd(e^{z_t^j})
    ={}&
    e^{z_t^j}
    \biggl[
        -\Delta z_t^j
        +V_t\cdot\nabla z_t^j
        +F_t^j
        -\frac12\sum_{i=1}^d(S_t^i\cdot\nabla )^2z_t^j
        -\sum_{i=1}^dS_t^i\cdot\nabla \zeta_t^{j,i}
        +\frac12\lvert\zeta_t^j\rvert^2
    \biggr]\dd t  +e^{z_t^j}\zeta_t^j\cdot \dd W_t.
\end{aligned}
\]
Applying the stochastic integration-by-parts formula
in~\cite[Lemma~3.13]{YanLongTime}, we obtain
\begin{equation}\label{eq:cutoff-exponential-flow}
\begin{aligned}
\dd\bigl\langle \nu_t,\chi_je^{z_t^j}\bigr\rangle
={}&
\biggl\langle
    \nu_t,
    \chi_je^{z_t^j}
    \bigl(F_t^j+\lvert\nabla z_t^j\rvert^2\bigr)
    + e^{z_t^j}r_t^j
    + \frac12 \chi_je^{z_t^j}\lvert G_t^j\rvert^2
\biggr\rangle \dd t
+\bigl\langle
    \nu_t,\chi_je^{z_t^j}G_t^j
\bigr\rangle\cdot \dd W_t.
\end{aligned}
\end{equation}
Indeed, the common-noise terms produced by the forward and backward
equations combine according to
\[
\begin{aligned}
&\frac12\chi_j\lvert H_t^j\rvert^2
+\sum_{i=1}^d(S_t^i\cdot\nabla \chi_j)H_t^{j,i}
+\frac12\sum_{i=1}^d(S_t^i\cdot\nabla )^2\chi_j
 =
\frac12\chi_j\lvert G_t^j\rvert^2
+\frac12\sum_{i=1}^d
\biggl(
    (S_t^i\cdot\nabla )^2\chi_j
    -\frac{\lvert S_t^i\cdot\nabla \chi_j\rvert^2}{\chi_j}
\biggr).
\end{aligned}
\]

Define
\[
    Z_t^j
    :=
    \frac1j+\bigl\langle \nu_t,\chi_je^{z_t^j}\bigr\rangle,
    \qquad
    L_t^j:=\log Z_t^j.
\]
Itô's formula and \eqref{eq:cutoff-exponential-flow} give
\begin{equation}\label{eq:mollified-log-flow}
    \dd L_t^j=b_t^j\dd t+\dd K_t^j+\dd M_t^j,
\end{equation}
where
\[
    b_t^j
    :=
        (Z_t^j)^{-1}
        \bigl\langle
            \nu_t,\chi_je^{z_t^j}
            (F_t^j+\lvert\nabla z_t^j\rvert^2)
        \bigr\rangle
        +
        (Z_t^j)^{-1}
        \bigl\langle \nu_t,e^{z_t^j}r_t^j\bigr\rangle
    ,
    \qquad
    M_t^j
    :=
    \int_0^t
        (Z_s^j)^{-1}
        \bigl\langle
            \nu_s,\chi_je^{z_s^j}G_s^j
        \bigr\rangle
    \cdot \dd W_s,
\]
and
\[
\begin{aligned}
    K_t^j
    :=
    \frac12\int_0^t
    \biggl[
        (Z_s^j)^{-1}
            \bigl\langle
                \nu_s,\chi_je^{z_s^j}\lvert G_s^j\rvert^2
            \bigr\rangle
        -
        (Z_s^j)^{-2}
        \bigl\lvert
                \bigl\langle
                    \nu_s,\chi_je^{z_s^j}G_s^j
                \bigr\rangle
        \bigr\rvert^2
    \biggr]\dd s.
\end{aligned}
\]
Moreover,
\[
    \bigl\lvert
        \bigl\langle
            \nu_t,\chi_je^{z_t^j}G_t^j
        \bigr\rangle
    \bigr\rvert^2
    \leq
    Z_t^j
    \bigl\langle
        \nu_t,\chi_je^{z_t^j}\lvert G_t^j\rvert^2
    \bigr\rangle.
\]
Thus \(K^j\) is nondecreasing, \(M^j\) is a continuous local
martingale, and
\[
    Y_t^j
    :=
    L_t^j-L_0^j-\int_0^tb_s^j\dd s
    =
    K_t^j+M_t^j
\]
is a continuous local submartingale starting from zero.

\textbf{Step~2.} We now pass to the limit. Set
\[
    \mathcal Q
    :=
    \sup_{t\in[0,T]}
    {\bigl\langle \nu_t,e^{qw_p}\bigr\rangle}.
\]
By the second assumption, $\mathcal Q<\infty$ almost surely.
In particular, for \(a\in(\alpha,q)\),
\begin{equation}\label{eq:exponential-tail-log-laplace}
\begin{aligned}
&\sup_{t\in[0,T]}
{\bigl\langle
    \nu_t,
    \mathbf 1_{\{\lvert x\rvert>R\}}e^{aw_p}(1+w_p)
\bigr\rangle}
\leq
\mathcal Q
\sup_{\lvert x\rvert>R}
(1+ w_p(x) )e^{-(q-a) w_p(x) }
\longrightarrow0
\qquad\text{a.s.}
\end{aligned}
\end{equation}
The local convergence of \(z^j\) and the bounds
\eqref{eq:mollified-growth-log-laplace} and
\eqref{eq:exponential-tail-log-laplace} therefore imply
\[
    \sup_{t\in[0,T]}
    {\bigl\lvert
        Z_t^j-\bigl\langle \nu_t,e^{z_t}\bigr\rangle
    \bigr\rvert}
    \longrightarrow0
    \qquad\text{a.s.}
\]
Consequently,
\(t\longmapsto\langle \nu_t,e^{z_t}\rangle\)
is continuous.
Since \(\langle \nu_t,e^{z_t}\rangle>0\),
compactness of \([0,T]\) gives
\[
    \inf_{t\in[0,T]}{\bigl\langle \nu_t,e^{z_t}\bigr\rangle}>0
    \qquad\text{a.s.},
\]
and hence
\begin{equation}\label{eq:log-partition-convergence}
    \sup_{t\in[0,T]}
    {\lvert L_t^j-\Lambda_t\rvert}
    \longrightarrow0
    \qquad\text{a.s.}
\end{equation}

The derivatives of the cut-off satisfy
\[
    \lvert\nabla\chi_j\rvert\leq\frac{C}{j},\qquad
    \lvert\Delta\chi_j\rvert
    +\sum_{i=1}^d
    \biggl(
        \lvert(S_t^i\cdot\nabla )^2\chi_j\rvert
        +\frac{\lvert S_t^i\cdot\nabla \chi_j\rvert^2}{\chi_j}
    \biggr)
    \leq\frac{C}{j^2},
\]
and are supported in \(\{j\leq\lvert x\rvert\leq2j\}\). Therefore,
\[
    \lvert e^{z_t^j(x)}r_t^j(x)\rvert
    \leq
    C_a\mathbf 1_{\{j\leq\lvert x\rvert\leq2j\}}
    e^{a w_p(x) }(1+ w_p(x) ).
\]
Combining this estimate with
\eqref{eq:exponential-tail-log-laplace}, the local convergence
\(F^j\to A\), and \(\nabla z^j\to\nabla z\), we obtain
\[
    \int_0^T
    {\bigl\lvert
        b_t^j-
        \bigl\langle
            \widehat \nu_t,
            A_t+\lvert\nabla z_t\rvert^2
        \bigr\rangle
    \bigr\rvert}\dd t
    \longrightarrow0
    \qquad\text{a.s.}
\]
It follows from \eqref{eq:log-partition-convergence} that \(Y^j\)
converges uniformly on \([0,T]\), almost surely, to
\[
    Y_t
    :=
    \Lambda_t-\Lambda_0
    -\int_0^t
        {\bigl\langle
            \widehat \nu_s,
            A_s+\lvert\nabla z_s\rvert^2
        \bigr\rangle} \dd s.
\]

To show that \(Y\) is a local submartingale, define
\[
    \Gamma_t
    :=
    \sup_{j\geq1}\sup_{u\in[0,t]}{\lvert Y_u^j\rvert},
    \qquad
    \tau_\ell
    :=
    \inf\{t\in[0,T]:\Gamma_t\geq\ell\}\wedge T.
\]
The almost sure uniform convergence \(Y^j\to Y\) implies that the
family \(\{Y^j:j\geq1\}\) is pathwise uniformly bounded and
equicontinuous on \([0,T]\). Consequently,
\(\Gamma_t\)
is finite, adapted, and continuous, and $\tau_\ell\uparrow T$ almost surely.
Since
\(\Gamma_0=0\) and \(\Gamma\) is continuous, we have
\[
    \lvert Y_{t\wedge\tau_\ell}^j\rvert\leq\ell
    \qquad
    \text{for every \(j\geq1\) and \(t\in[0,T]\)}.
\]
Hence \(Y^j_{\cdot\wedge\tau_\ell}\) is a bounded local
submartingale and therefore a submartingale.
Indeed, if \((\sigma_n^j)_n\) is a localizing sequence for \(Y^j\),
then, for \(0\leq s\leq t\leq T\),
\[
    \E\bigl[
        Y^j_{t\wedge\tau_\ell\wedge\sigma_n^j}
        \bigm|\mathcal F_s
    \bigr]
    \geq
    Y^j_{s\wedge\tau_\ell\wedge\sigma_n^j}.
\]
Since all the stopped variables are bounded in absolute value by
\(\ell\), an application of
conditional dominated convergence,
first as $n\to\infty$ and then as $j\to\infty$, yields
\[
    \E\bigl[
        Y_{t\wedge\tau_\ell}
        \bigm|\mathcal F_s
    \bigr]
    \geq
    Y_{s\wedge\tau_\ell}.
\]
Thus \(Y_{\cdot\wedge\tau_\ell}\) is a submartingale for every
\(\ell\), and \(Y\) is a continuous local submartingale.

\textbf{Step~3.}
It remains to remove the localization.
By the growth bound and the third assumption,
\[
\begin{aligned}
    \E\Bigl[\sup_{t\in[0,T]}{\lvert Y_t\rvert}\Bigr]
    &\leq2\E\Bigl[\sup_{t\in[0,T]}{\lvert\Lambda_t\rvert}\Bigr]
    +\E\biggl[\int_0^T
    {\bigl\lvert\bigl\langle\widehat\nu_t,A_t+\lvert\nabla
    z_t\rvert^2\bigr\rangle\bigr\rvert}\dd t\biggr]\\
    &\leq2\E\Bigl[\sup_{t\in[0,T]}{\lvert\Lambda_t\rvert}\Bigr]
    +C\E\biggl[\int_0^T{\langle\widehat\nu_t,w_p\rangle}\dd t\biggr]<\infty.
\end{aligned}
\]
Thus $Y$ is of class $D$.
Letting $\ell\to\infty$ in the submartingale inequality
for $Y_{\cdot\wedge\tau_\ell}$
and using conditional dominated convergence shows that $Y$ is a submartingale.
The Doob--Meyer decomposition therefore gives
\[
    Y_t=K_t+M_t,
\]
where $M$ is a uniformly integrable martingale
and $K$ is a predictable nondecreasing process, both starting from zero,
with $\E[K_T]<\infty$.
Since $Y$ is continuous, both $M$ and $K$ are continuous.
Substituting the definition of $Y$ proves \eqref{eq:log-laplace-flow}.
\end{proof}

\subsubsection{Proof of Lemma~\ref{lem:particle-profile-flow-justification}}%
\label{appendix:b22}

\begin{proof}
We give the proof for \(\X=\R^d\),
and explain the simplifications on the torus at the end.
Throughout the proof, \(N\) and \([0,T]\) are fixed.
The deterministic constants \(C_{N,T}\) may depend on \(N\), \(T\), \(\sigma\),
the finite-horizon reference and remainder bounds,
and the constants in the assumptions.
Dependence on \(\vartheta\) is indicated when needed.

\textbf{Step~1.}
The bound on the lifted reference gradient and Hessian
in \eqref{eq:feedback-growth} gives \eqref{es:S_and_V},
since \(V_t=\nabla u_t^{\oplus N}\) and the vectors \(S^i\) are constant.
Combining the linear growth estimate in \eqref{eq:feedback-growth}
with the remainder growth condition \eqref{eq:remainder_negative} gives
\[
    \lvert\nabla U_t^N\rvert^2+\lvert V_t\rvert^2+\lvert A_t\rvert
    \leq C_{N,T,\vartheta}w_2.
\]
Set \(p:=\max\{p_F(N,T),p_G(N,T)\}<2\) using the exponents
in \eqref{eq:remainder_negative}.
Since \(w_{p_K(N,T)}\leq w_p\), the same condition gives
\[
    -C_{N,T}w_p\leq B_K^N(\cdot,m_t)\leq C_{N,T}w_2,\qquad K\in\{F,G\}.
\]
To transfer the subquadratic lower bound to \(U^N\),
we include the quadratic term in \eqref{eq:W-equation} in the drift by writing
\[
    \nabla u_t^{\oplus N}+\frac12\nabla U_t^N
    =\frac12\bigl(\nabla u_t^{\oplus N}+\nabla u_t^N\bigr).
\]
This drift has at most linear growth by \eqref{eq:feedback-growth}.
On the fixed horizon, \eqref{eq:feedback-growth}
and Lemma~\ref{lem:uniform-semiconcavity} give a deterministic upper bound
on its divergence.
For \(r\in\{p,2\}\), differentiation of \(w_r\) gives
\[
    \biggl\lvert
        \Delta w_r+\frac12\sum_{i=1}^d(S^i\cdot\nabla)^2w_r
        -\biggl(V_t+\frac12\nabla U_t^N\biggr)\cdot\nabla w_r
    \biggr\rvert
    \leq C_{N,T}w_r.
\]
Choose deterministic \(C,\lambda>0\) sufficiently large.
The preceding inequality and the remainder bounds show that
\[
    \bigl(-Ce^{\lambda(T-t)}w_p,0\bigr),
    \qquad
    \bigl(Ce^{\lambda(T-t)}w_2,0\bigr)
\]
are, respectively, a subsolution and a supersolution
of this linear backward equation,
and bound its terminal value \(B_G^N(\cdot,m_T)\).
The whole-space comparison argument of~\cite[Proposition~4.3]{YanLongTime},
applied with the given drift
and constant common-noise vectors \(S^i\),
therefore gives \eqref{eq:particle-profile-common-growth}.
The localization required in that comparison is justified
by the pathwise quadratic growth of \(U^N\):
the particle part has this growth by Lemma~\ref{lem.growth_speed},
and the reference part has bounded Hessian and a continuous value at the origin
on the fixed time interval.

The usual local regularity of the uniformly parabolic particle HJB equation,
together with the terminal regularity
and Lemmas~\ref{lem:uniform-semiconcavity} and~\ref{lem.growth_speed}, gives
\[
    u^N\in C([0,T];C^1_{\mathrm{loc}})\quad\text{a.s.};
\]
see~\cite[Chapter~IV, Sections~4 and~9]{FlemingSoner}.
By the solution class in Assumption~\ref{ass:reference},
\[
    u\in C([0,T];C^1_{\mathrm{loc}}),\qquad
    m\in C([0,T];\mathcal P_2),\qquad
    v\in L^2(0,T;H^1_{\mathrm{loc}})
    \quad\text{a.s.}
\]
Tensorization and additive lifting consequently give
\[
    \nu\in C([0,T];\mathcal P_2),\qquad
    z\in C([0,T];C^1_{\mathrm{loc}}),\qquad
    \zeta\in L^2(0,T;L^2_{\mathrm{loc}})
    \quad\text{a.s.}
\]
The fields \(V\) and \(A\) are jointly continuous,
since the costs and their flat derivatives are continuous
and \(m\) is continuous in \(\mathcal P_2\).
All these fields are progressively measurable.
Applying Itô's product rule to the forward equation
in \eqref{eq:MFG} gives \eqref{eq:forward_equation}
for \(\nu_t=m_t^{\otimes N}\),
and multiplying \eqref{eq:W-equation}
by \(\vartheta\) gives \eqref{eq:backward_equation},
with the coefficients in part~(ii).
In identifying the common-noise terms,
we use that the particle HJB equation has no martingale term and
that \(v^{\langle N\rangle}\) is additive across particles.
This verifies \eqref{es:A} and the first additional assumption
of Lemma~\ref{lem:log-laplace-flow}.
Fix \(0<q<\rho_0/2\).
By tensorization, \(\nu_t\) satisfies
the \(\rho_0\)-logarithmic Sobolev inequality,
and \(\langle\nu_t,w_2\rangle\leq N\langle m_t,w_2\rangle\).
Lemma~\ref{lem:reference-moments} therefore implies
\eqref{eq:particle-profile-reference-moments}.
In particular,
\eqref{eq:particle-profile-common-growth} proves the integrability of the mean
in \eqref{eq:particle-profile-finite-horizon-integrability}.

\textbf{Step~2.}
We treat \(\vartheta=-1\).
Choose \(0<\alpha<q<\rho_0/2\).
Since \(p<2\), \eqref{eq:particle-profile-common-growth} implies
\[
    -U_t^N(\xN)\leq C_{N,T}w_p(\xN)
    \leq C_{\alpha,N,T}+\alpha w_2(\xN).
\]
Consequently, almost surely for every \(t\),
\[
    0<\langle\nu_t,e^{-U_t^N}\rangle<\infty,\qquad
    \langle\nu_t,w_2e^{-U_t^N}\rangle<\infty.
\]
Thus \(\widehat\nu_t^-\in\mathcal P_2\).
The quadratic bound on \(\lvert U_t^N\rvert\) makes \(U_t^N\) integrable
under both \(\nu_t\) and \(\widehat\nu_t^-\),
so both relative entropies are finite.
Entropy duality and Jensen's inequality give
\[
\begin{aligned}
    q\langle\widehat\nu_t^-,w_2\rangle
    &\leq\cH(\widehat\nu_t^-\mid\nu_t)
        +\log\langle\nu_t,e^{qw_2}\rangle
    =\langle\widehat\nu_t^-,-U_t^N\rangle
        -\log\langle\nu_t,e^{-U_t^N}\rangle
        +\log\langle\nu_t,e^{qw_2}\rangle\\
    &\leq C_{\alpha,N,T}
        +\alpha\langle\widehat\nu_t^-,w_2\rangle
        +\langle\nu_t,U_t^N\rangle
        +\log\langle\nu_t,e^{qw_2}\rangle.
\end{aligned}
\]
Since \(\lvert\langle\nu_t,U_t^N\rangle\rvert
\leq C_{N,T}\langle\nu_t,w_2\rangle\),
\eqref{eq:particle-profile-reference-moments} implies
\[
    \E\Bigl[\sup_{t\in[0,T]}
        {\langle\widehat\nu_t^-,w_2\rangle}\Bigr]<\infty.
\]
Moreover, Jensen's and H\"older's inequalities yield
\[
    -C_{N,T}\langle\nu_t,w_2\rangle
    \leq\log\langle\nu_t,e^{-U_t^N}\rangle
    \leq C_{\alpha,N,T}
        +\frac{\alpha}{q}\log\langle\nu_t,e^{qw_2}\rangle.
\]
This proves \eqref{eq:particle-profile-finite-horizon-integrability}
in the negative case.
The same bounds, together with the coefficient growth estimates in Step~1,
verify the second and third additional assumptions
of Lemma~\ref{lem:log-laplace-flow}, with weight \(w_2\).

\textbf{Step~3.}
We treat \(\vartheta>0\).
By Assumption~\ref{ass:reference}, Lemma~\ref{lem:uniform-semiconcavity},
and tensorization,
\[
    \nabla^2U_t^N\leq
        (C_0^-+C_0^+)I_{dN},
    \qquad
    2\rho_0\cH(\mu\mid\nu_t)\leq\cI(\mu\mid\nu_t).
\]
Lemma~\ref{lem:semiconcave-log-laplace} therefore shows
that \(\widehat\nu_t^\vartheta\) is well defined,
belongs to \(\mathcal P_2\), and satisfies
\[
    \langle\widehat\nu_t^\vartheta,w_2\rangle
    \leq2\langle\nu_t,w_2\rangle
    +\frac{8\vartheta^2}
        {[\rho_0-\vartheta(C_0^-+C_0^+)]^2}
        \langle\nu_t,\lvert\nabla U_t^N\rvert^2\rangle.
\]
Its time supremum is integrable by \eqref{eq:particle-profile-common-growth}
and \eqref{eq:particle-profile-reference-moments}.

Moreover, \eqref{eq:semiconcave-variational-bound},
applied with \(z=U_t^N\) and \(C_0=C_0^-+C_0^+\), gives
\begin{equation}\label{eq:particle-profile-positive-variational-bound}
    0\leq\varLambda^+(\vartheta U_t^N; \nu_t)
    \leq
    \frac{\vartheta^2}
        {2[\rho_0-\vartheta(C_0^-+C_0^+)]}
    \langle\nu_t,\lvert\nabla U_t^N\rvert^2\rangle.
\end{equation}
Since
\[
    \log\langle\nu_t,e^{\vartheta U_t^N}\rangle
    =\varLambda^+(\vartheta U_t^N; \nu_t)
        +\vartheta\langle\nu_t,U_t^N\rangle,
\]
the preceding estimates prove
\eqref{eq:particle-profile-finite-horizon-integrability}
in the positive case as well.
To verify the second additional assumption
of Lemma~\ref{lem:log-laplace-flow}, choose
\[
    \frac{\vartheta(C_0^-+C_0^+)}{2}
    <\alpha<q<\frac{\rho_0}{2}.
\]
Semiconcavity and the bounds at the origin
from \eqref{eq:particle-profile-common-growth} give
\[
    \vartheta U_t^N(\xN)
    \leq\vartheta U_t^N(0)+\vartheta\nabla U_t^N(0)\cdot\xN
        +\frac{\vartheta(C_0^-+C_0^+)}{2}\lvert\xN\rvert^2
    \leq C_{\alpha,N,T,\vartheta}+\alpha w_2(\xN).
\]
By \eqref{eq:particle-profile-reference-moments},
the time supremum of \(\log\langle\nu_t,e^{qw_2}\rangle\)
is finite almost surely.
Together with Step~1, this verifies the second additional assumption
with weight \(w_2\); the third follows
from \eqref{eq:particle-profile-finite-horizon-integrability}.

For either sign, the gradient
of the logarithmic density ratio is \(\vartheta\nabla U_t^N\).
Thus
\[
    \cI(\widehat\nu_t^\vartheta\mid\nu_t)
    =\vartheta^2
    \langle\widehat\nu_t^\vartheta,\lvert\nabla U_t^N\rvert^2\rangle,
    \qquad
    \cI(\nu_t\mid\widehat\nu_t^\vartheta)
    =\vartheta^2\langle\nu_t,\lvert\nabla U_t^N\rvert^2\rangle.
\]
Both are finite by \eqref{eq:particle-profile-common-growth}.
The same quadratic growth bound gives integrability of \(U_t^N\)
under both measures, proving finiteness of the relative entropies also
in the positive case.
This completes parts~(i) and~(ii), and part~(iv) was proved in Step~1.

\textbf{Step~4.}
We prove the mean pairing identity.
The quadratic bound in \eqref{eq:particle-profile-common-growth}
and the second estimate in \eqref{eq:particle-profile-reference-moments} give
\[
    \E\Bigl[\sup_{t\in[0,T]}{\lvert\langle\nu_t,U_t^N\rangle\rvert}\Bigr]
    +\E\biggl[\int_0^T
        {\biggl\langle\nu_t,
            \frac12\lvert\nabla U_t^N\rvert^2+\lvert B_F^N(\cdot,m_t)\rvert
        \biggr\rangle}\dd t\biggr]<\infty.
\]
We apply the finite-horizon stochastic integration-by-parts argument
of~\cite[Lemma~3.13]{YanLongTime} to \eqref{eq:W-equation}
and the forward equation for \(\nu\).
The backward source is \(\lvert\nabla U_t^N\rvert^2/2-B_F^N(\cdot,m_t)\),
and the drift is \(V=\nabla u^{\oplus N}\),
which is globally Lipschitz with at most linear growth.
The source and terminal value have quadratic growth with deterministic bounds.
The same argument applies to the constant common-noise vectors \(S^i\):
the common-noise second-order terms and the spatial derivatives
of \(\zeta\) cancel against the corresponding quadratic covariations
in the drift of the pairing.

More precisely, fix \(0\leq s\leq t\leq T\) and an event \(E\in\mathcal F_s\).
On \([s,t]\), the forward solution starting
from \(\mathbf1_E\nu_s\) is \(\mathbf1_E\nu_r\), by linearity.
Applying weak duality with this initial measure gives
\[
    \E\biggl[\mathbf1_E
        \biggl(
            \langle\nu_t,U_t^N\rangle-\langle\nu_s,U_s^N\rangle
            -\int_s^t
                {\biggl\langle\nu_r,
                    \frac12\lvert\nabla U_r^N\rvert^2-B_F^N(\cdot,m_r)
                \biggr\rangle}\dd r
        \biggr)\biggr]=0.
\]
All pairings in this identity are integrable by the preceding bounds.
To justify the duality argument, we first mollify in space
and introduce a spatial cutoff.
The growth bounds and the pathwise exponential moment estimate
of Step~2 allow us to remove the cutoff.
Since \(\E[\sup_{0\leq t\leq T}\langle\nu_t,w_2\rangle]<\infty\),
we may pass to the limit under the expectation.
For the martingale term, we use only the weak formulation
and the local square integrability of \(\zeta\) without integrating \(\zeta_t\) against \(\nu_t\).

Define \(M_t\) by subtracting the initial pairing and the time integral
in \eqref{eq:particle-profile-mean-pairing} from \(\langle\nu_t,U_t^N\rangle\).
The conditional identity above shows that \(M\) is a martingale.
The pairing is continuous: \(U^N\) is locally uniformly continuous in time
with a uniform quadratic envelope,
and the compact image of the continuous \(\mathcal P_2\)-valued path \(\nu\)
has uniformly integrable second moments.
Thus \(M\) is continuous.
Finally, the integrability estimate at the start of this step gives
\[
    \E\Bigl[\sup_{t\in[0,T]}{\lvert M_t\rvert}\Bigr]<\infty,
\]
so \(M\) is uniformly integrable. This proves part~(iii).

On \(\T^{dN}\), the same local regularity and duality arguments hold
with periodic test functions.
By compactness,
the growth condition \eqref{eq:remainder_negative} gives deterministic bounds
on the remainders on \([0,T]\).
Comparison with spatially constant barriers
then gives a deterministic bound on \(U^N\).
The gradient bounds follow from \eqref{eq:feedback-growth}.
All spatial moments are automatic by compactness,
and the spatial cutoffs and tail limits above are unnecessary.
The same conclusions follow.
\end{proof}

\nocite{ArneseLackerSharp,CJRNonAsymptotic,CarmonaDelarueMFG2,
  CirantRedaelliAPriori,HMCLargePopulation,LasryLionsMFG,
  MischlerMouhotKacProgram}
\printbibliography

\end{document}